\documentclass[11pt]{article}
\usepackage{amsmath,amssymb,amsthm,mathtools}
\usepackage{booktabs,tabularx,array}
\usepackage{enumitem}
\usepackage[a4paper,margin=2cm]{geometry}
\usepackage{booktabs}
\usepackage{longtable}
\usepackage{amsmath}
\usepackage{array}
\usepackage{algorithm}
\usepackage{algpseudocode}
\usepackage{graphicx}
\usepackage{caption}
\usepackage{subcaption}
\usepackage{microtype}
\usepackage{xcolor}

\setlist{topsep=3pt,itemsep=1pt,parsep=0pt,partopsep=0pt}

\usepackage{etoolbox}
\usepackage{titlesec}
\titlespacing*{\section}{0pt}{10pt plus 3pt minus 2pt}{5pt plus 1pt minus 1pt}
\titlespacing*{\subsection}{0pt}{8pt plus 2pt minus 2pt}{4pt plus 1pt minus 1pt}
\titlespacing*{\subsubsection}{0pt}{6pt plus 2pt minus 2pt}{3pt plus 1pt minus 1pt}
\titlespacing*{\paragraph}{0pt}{4pt plus 1pt minus 1pt}{0.8em}
\newcommand{\compactdisplayskips}{%
  \setlength{\abovedisplayskip}{5pt plus 2pt minus 2pt}%
  \setlength{\belowdisplayskip}{5pt plus 2pt minus 2pt}%
  \setlength{\abovedisplayshortskip}{2pt plus 2pt minus 1pt}%
  \setlength{\belowdisplayshortskip}{3pt plus 2pt minus 1pt}}
\appto\normalsize{\compactdisplayskips}
\appto\small{\compactdisplayskips}
\appto\footnotesize{\compactdisplayskips}
\allowdisplaybreaks[1]

\usepackage[
    hypertexnames=false,
    colorlinks=true,
    linkcolor=blue,   % \ref, \eqref, sections
    citecolor=red,    % \cite
    urlcolor=black
]{hyperref}

\newtheoremstyle{cplain}{4pt plus 1pt minus 1pt}{4pt plus 1pt minus 1pt}{\itshape}{}{\bfseries}{.}{.5em}{}
\newtheoremstyle{cdefinition}{4pt plus 1pt minus 1pt}{4pt plus 1pt minus 1pt}{\normalfont}{}{\bfseries}{.}{.5em}{}
\theoremstyle{cplain}
\newtheorem{theorem}{Theorem}[section]
\newtheorem{lemma}[theorem]{Lemma}
\newtheorem{proposition}[theorem]{Proposition}
\newtheorem{corollary}[theorem]{Corollary}
\newtheorem{assumption}[theorem]{Assumption}

\theoremstyle{cdefinition}
\newtheorem{definition}[theorem]{Definition}
\newtheorem{remark}[theorem]{Remark}

\makeatletter
\renewenvironment{proof}[1][\proofname]{\par\pushQED{\qed}\normalfont
  \topsep2pt plus 1pt\relax\trivlist\item[\hskip\labelsep\itshape #1\@addpunct{.}]\ignorespaces}
  {\popQED\endtrivlist\@endpefalse}
\makeatother

\title{Wolfe-Type Non-linear Conjugate Gradient Methods for Robust Multiobjective Optimization}
\author{%
Shubham Kumar\textsuperscript{1}~and~%
Prem Dagar\textsuperscript{2,*}%
}
\date{}
\begin{document} 
\setlength{\abovedisplayskip}{6pt plus 2pt minus 2pt}
\setlength{\belowdisplayskip}{6pt plus 2pt minus 2pt}
\setlength{\abovedisplayshortskip}{4pt plus 2pt minus 1pt}
\setlength{\belowdisplayshortskip}{4pt plus 2pt minus 1pt}
\maketitle
\footnotetext[1]{\noindent
Department of Mathematics, Indian Institute of Technology Delhi, India.
Email: \href{mailto:kumarshubham3394@gmail.com}{\mbox{kumarshubham3394@gmail.com}}.}
\footnotetext[2]{\noindent
Department of Mathematics, Indian Institute of Science Education and Research Tirupati, India.
Email: \href{mailto:dagarprem5@gmail.com}{\mbox{dagarprem5@gmail.com}}.
\par\textsuperscript{*}Corresponding author.}
\begin{abstract}
In this paper, we propose non-linear conjugate gradient methods for solving unconstrained uncertain multiobjective optimization problems with a finite uncertainty set. We consider the worst-case value of each objective function, which may make the resulting problem non-smooth even when the original functions are smooth. We introduce a continuous affine-gap model to obtain a unique robust steepest-descent direction and a measure of stationarity. We extend the standard and strong Wolfe conditions to robust multiobjective optimization and prove the existence of suitable step sizes. We develop non-linear conjugate gradient methods using the Fletcher–Reeves, conjugate descent, Dai–Yuan, Polak–Ribière–Polyak, and Hestenes–Stiefel formulas. Under suitable assumptions, we establish a robust Zoutendijk condition and prove that the stationarity measure has zero limit inferior. We also show that the generated sequence has at least one robust critical accumulation point when the robust lower level set is compact. For convex problems, every such point is a globally weakly robust efficient solution. The proposed methods allow non-quadratic objective functions and changes in the worst-case uncertainty values. Numerical experiments are conducted on 33 uncertain multiobjective test problems, including five new problems with uncertainty sets of 200 to 500 elements. We compare the proposed methods with standard and strong Wolfe line searches with the non-linear conjugate gradient methods for vector optimization of Lucambio P\'erez and Prudente, applied directly to the robust counterpart, using Dolan–Moré performance profiles and Pareto-front comparisons. The proposed methods with standard Wolfe line searches converge in about 98\% of the runs, compared with 88\%--92\% for the existing methods, and require far fewer function evaluations and less CPU time. They also give better approximations of the Pareto front. The Polak–Ribière–Polyak and Hestenes–Stiefel parameters are the most efficient. The advantage of the proposed methods is largest when the robust critical points are non-smooth points of the worst-case objectives.
\end{abstract} 
\section{Introduction}
\label{sec:introduction}
Multiobjective optimization deals with problems in which several objectives need to be considered at the same time. These objectives may include cost, quality, safety, energy consumption, and environmental impact. Since these objectives often conflict, it is usually not possible to improve all of them at once. Therefore, the main goal is to find Pareto-efficient solutions, where improving one objective leads to a worse value for at least one other objective. Several descent-based methods have been developed to find such solutions without combining the objectives into a single function \cite{FliegeSvaiter2000,DrummondSvaiter2005,LucambioPrudente2018}.
In many practical problems, the objective functions also depend on uncertain parameters, such as demand, prices, measurements, material properties, and operating conditions. A solution that performs well for one set of data may not perform well when these parameters change. Different approaches have been developed to deal with such uncertainty. Stochastic programming uses probability models to describe uncertain parameters \cite{BirgeLouveaux2011}, whereas robust optimization considers possible values within a given uncertainty set. The idea of robust optimization was introduced through early uncertainty-based models \cite{Soyster1973} and was later developed for more general convex and non-linear optimization problems \cite{BenTalElGhaouiNemirovski2009,BenTalNemirovski1998}. When several objectives are involved, handling uncertainty becomes more difficult because different objectives may have different worst-case values. Various approaches have been proposed to study robust solutions in multiobjective optimization \cite{IdeSchoebel2016,KuroiwaLee2012,WittingOberBloebaumDellnitz2013}. One commonly used approach is objective-wise worst-case robustness, where each uncertain objective is replaced by its maximum value over the uncertainty set. This approach leads to a min--max optimization problem and has been studied in both theoretical and numerical settings, including applications to robust portfolio optimization \cite{EhrgottIdeSchoebel2014,FliegeWerner2014}.

In this paper, we consider an uncertain multiobjective optimization problem with a finite uncertainty set $\mathcal{U}=\{\xi_1,\ldots,\xi_p\}\subset\mathbb{R}^q$. Here, $\xi$ represents a possible realization of the uncertain parameters, and $\xi_i$ denotes the $i$th uncertainty scenario. Let $H_j(x,\xi)$ denote the value of the $j$th objective function at a decision $x\in\mathbb{R}^n$ under the scenario $\xi$. The corresponding robust objective function is defined by
\begin{equation}
\label{eq:robust-counterpart-intro}
F_j(x):=\max_{\xi\in\mathcal{U}}H_j(x,\xi)
=\max_{i\in[p]}H_j(x,\xi_i),
\qquad j=1,\ldots,m,
\end{equation}
where $[p]=\{1,\ldots,p\}$. Thus, each objective is evaluated using its own worst-case scenario, and the resulting vector-valued function $F=(F_1,\ldots,F_m)^\top$ is minimized with respect to the component-wise order. Although this formulation is simple, solving the resulting problem can be difficult. Even when all the original scenario functions are continuously differentiable, their maximum may be non-smooth. This can happen when two or more scenarios give the same worst-case value. Moreover, the scenario producing the worst value may change during the optimization process. Such difficulties are well known in finite minimax optimization \cite{Clarke1990,DemyanovMalozemov}. In multiobjective optimization, they become more challenging because several robust objectives must be handled together.
To solve multiobjective optimization problems, different direct optimization methods have been studied in the literature. These include projected-gradient, Newton, quasi-Newton, and proximal methods \cite{AnsaryPanda2015,BonnelIusemSvaiter2005,FliegeDrummondSvaiter2009,DrummondIusem2004}. Such methods use information from the objective functions to construct suitable search directions and improve the objective values. However, when uncertainty is present, the search direction must also account for the different scenarios and their changing worst-case values. This creates additional difficulties in developing suitable descent directions and line-search strategies for robust multiobjective optimization.

Among first-order optimization methods, non-linear conjugate gradient (NCG) methods are useful because they require relatively little memory and use information from the current and previous iterations to construct search directions. The conjugate gradient method was originally developed by Hestenes and Stiefel \cite{HestenesStiefel1952}, while Fletcher and Reeves introduced its non-linear version \cite{FletcherReeves1964}. Other important conjugate gradient formulas include the Polak--Ribi\`ere--Polyak and Dai--Yuan methods \cite{DaiYuan1999,PolakRibiere1969,Polyak1969}. The convergence of these methods depends on the choice of the conjugate gradient parameter, the descent property of the search direction, and the line-search conditions. Several studies have examined these issues and developed suitable convergence results \cite{GilbertNocedal1992,HagerZhang2005,HagerZhang2006}. Wolfe-type line searches are particularly useful because they control both the decrease in the objective function and the curvature along the search direction. Practical Wolfe line-search procedures have been studied in \cite{MoreThuente1994}, and a detailed discussion of non-linear optimization methods can be found in \cite{NocedalWright2006}.
The extension of NCG methods to vector optimization was studied by Lucambio P\'erez and Prudente \cite{LucambioPrudente2018}. They developed non-linear conjugate gradient methods based on the Fletcher--Reeves, conjugate-descent, Dai--Yuan, Polak--Ribi\`ere--Polyak, and Hestenes--Stiefel formulas. They also extended the standard and strong Wolfe conditions to vector optimization and established convergence results using a vector version of the Zoutendijk condition. Further developments include the Hager--Zhang extension and other conjugate gradient directions for vector optimization \cite{GoncalvesPrudente2020,HeLiChen2026}. Wolfe-type NCG methods have also been studied for finite set-valued optimization problems \cite{GhoshEtAl2025}. These studies provide an important theoretical foundation for non-linear conjugate gradient methods. However, their smooth vector optimization frameworks do not directly handle the non-smooth robust objective functions arising from the worst-case formulation in \eqref{eq:robust-counterpart-intro}.

For uncertain multiobjective optimization problems with finite uncertainty sets, several optimization methods have recently been developed. These include robust steepest-descent, Newton, and modified quasi-Newton methods \cite{KumarEtAlNewton,KumarEtAlSteepest,KumarEtAlQuasiNewton}. A robust non-linear conjugate gradient method was also proposed in \cite{KumarEtAlNCG}, where classical conjugate gradient formulas were extended to uncertain multiobjective optimization. That method maintains sufficient descent and uses an Armijo-type line search to determine suitable step sizes. Wolfe-type line searches have also been considered in robust steepest-descent and Newton methods for quadratic problems \cite{KumarDeep2026,KumarZengZhao2026}, as well as in a BFGS-based robust quasi-Newton method \cite{KumarDagarYao2026}. Although these methods provide useful results, a unified Wolfe-type non-linear conjugate gradient framework for general smooth scenario functions remains to be developed. In particular, suitable line-search conditions and convergence results are needed when the worst-case scenarios change during the iterations.
Motivated by these developments, this paper proposes robust non-linear conjugate gradient methods based on standard and strong Wolfe-type line searches for uncertain multiobjective optimization problems with finite uncertainty sets. We use a continuous affine-gap model that combines the differences between scenario values with their first-order information. By adding a strongly convex regularization term, we obtain a unique robust steepest-descent direction and a measure of stationarity. The same model is used to define the curvature condition in the Wolfe-type line search. We also introduce suitable restrictions on the conjugate gradient parameters to maintain sufficient descent and control the search directions. The proposed framework includes several classical conjugate gradient formulas and reduces to the usual scalar non-linear conjugate gradient setting when there is only one objective and one uncertainty scenario.

The main contributions of this paper are summarized as follows.
\begin{enumerate}
    \item We develop a first-order framework for uncertain multiobjective optimization problems with a finite uncertainty set. We use a continuous affine-gap model to handle changes in the worst-case scenarios and define a robust steepest-descent direction.

    \item We introduce robust standard and strong Wolfe line-search conditions. We prove the existence of suitable step sizes and establish a robust Zoutendijk-type condition.

    \item We develop robust non-linear conjugate gradient methods using the Fletcher--Reeves, conjugate-descent, Dai--Yuan, modified Dai--Yuan, Polak--Ribi\`ere--Polyak, and Hestenes--Stiefel parameters. We introduce suitable restrictions on these parameters to ensure sufficient descent.

    \item We establish convergence results showing that the norm of the robust steepest-descent direction has zero limit inferior. We also prove the existence of a robust critical accumulation point when the robust level set is compact. For convex problems, every robust critical point is a globally weakly robust efficient solution.

    \item We test the proposed methods on convex and non-convex uncertain multiobjective problems. We compare standard and strong Wolfe line searches with an Armijo-type line search using iteration counts, function and gradient evaluations, CPU time, and measures of the computed Pareto fronts.
\end{enumerate}

% The main contributions of this paper are summarized as follows.
% \begin{enumerate}
%     \item We develop a first-order framework for finite-scenario uncertain multiobjective optimization that explicitly accounts for changes in the active worst-case scenarios.

%     \item We introduce robust standard and strong Wolfe-type line-search conditions and prove the existence of acceptable step sizes along model-descent directions. We also establish a robust Zoutendijk-type condition.

%     \item We develop robust non-linear conjugate gradient methods using the Fletcher--Reeves, conjugate-descent, Dai--Yuan, modified Dai--Yuan, Polak--Ribi\`ere--Polyak, and Hestenes--Stiefel formulas. Suitable bounds on the conjugate gradient parameters are introduced to maintain sufficient descent and control the search directions.

%     \item We establish convergence results showing that the stationarity measure has zero limit inferior. Under the compactness of the robust lower level set, we prove the existence of at least one robust critical accumulation point. For convex problems, every robust critical point is a globally weakly robust efficient solution.

%     \item We conduct numerical experiments on convex and non-convex uncertain multiobjective test problems with finite uncertainty sets. We compare the proposed methods using computational measures such as scenario evaluations, line-search effort, stationarity, and conjugate gradient parameter reductions.
% \end{enumerate}

The rest of the paper is organized as follows.
The rest of the paper is organized as follows.
Section~\ref{sec:preliminaries} introduces the basic notation,
robust efficiency, and criticality.
Section~\ref{sec:conjugate-gradient-method} develops the affine-gap
model, robust steepest-descent direction, Wolfe-type line searches,
and Zoutendijk-type conditions.
Section~\ref{sec:general-ncg} presents the general robust nonlinear
conjugate gradient algorithm and its convergence analysis.
Section~\ref{sec:specific-beta-umop} studies the individual
conjugate gradient parameters.
Section~\ref{subsec:impl} describes the numerical implementation and test problems along with performance profile comparisons, and Section~\ref{sec:conclusions} concludes the paper.

\section{Preliminaries}
\label{sec:preliminaries}

This section introduces the basic notation, component-wise order, and scalarization function used throughout the paper.

\noindent\textbf{Basic notation:}
The standard inner product and Euclidean norm are denoted by $\langle\cdot,\cdot\rangle$ and $\|\cdot\|$, respectively. We write $\mathbb{R}_{+}:=\{r\in\mathbb{R}:r\geq0\}$ and $\mathbb{R}_{++}:=\{r\in\mathbb{R}:r>0\}$. For any positive integer $q$, we use $[q]:=\{1,\ldots,q\}$. The vector of all ones in $\mathbb{R}^m$ is denoted by $\boldsymbol{e}:=(1,\ldots,1)^\top$.

\noindent\textbf{Ordering cone:}
We consider the non-negative orthant $\mathcal{K}:=\mathbb{R}^m_+$ as the ordering cone. This cone is closed, convex, and pointed, with non-empty interior $\operatorname{int}(\mathcal{K})=\mathbb{R}^m_{++}$. It is also self-dual, meaning that
\begin{equation*}
\mathcal{K}^{*}
:=
\left\{
w\in\mathbb{R}^{m}:
\langle w,y\rangle\geq0
\text{ for every }y\in\mathcal{K}
\right\}
=\mathcal{K}.
\end{equation*}

\noindent\textbf{Component-wise order:}
For any $y,z\in\mathbb{R}^m$, we define the following order relations:
\begin{align*}
y\preceq z
&\quad\Longleftrightarrow\quad
z-y\in\mathcal{K}
\quad\Longleftrightarrow\quad
y_j\leq z_j
\quad\text{for every }j\in[m],\\
y\prec z
&\quad\Longleftrightarrow\quad
z-y\in\operatorname{int}(\mathcal{K})
\quad\Longleftrightarrow\quad
y_j<z_j
\quad\text{for every }j\in[m],\\
y\preceq_{\neq}z
&\quad\Longleftrightarrow\quad
y\preceq z
\quad\text{and}\quad
y\neq z.
\end{align*}
Thus, $y\preceq z$ means that every component of $y$ is less than or equal to the corresponding component of $z$, while $y\prec z$ means that every component is strictly smaller. Similarly, $y\preceq_{\neq}z$ means that no component of $y$ is larger than the corresponding component of $z$, and at least one component is strictly smaller.
We define the scalarization function $\phi:\mathbb{R}^m\to\mathbb{R}$ by $\phi(y):=\max_{j\in[m]}y_j$. 
%Equivalently, if $e_1,\ldots,e_m$ denote the standard basis vectors of $\mathbb{R}^m$, then $\phi(y)=\max_{j\in[m]}\langle y,e_j\rangle$.
The following lemma states some elementary properties of the scalarization function, and hence its proof is omitted~\cite[Lemma~2.1]{LucambioPrudente2018}.

\begin{lemma}\label{lem:phi-properties}
For all $y,z\in\mathbb{R}^m$, the following statements hold:
\begin{enumerate}[ref=(\arabic*)]
    \item[\upshape(1)]\refstepcounter{enumi}\label{item:lem:phi-properties:1}  $\phi(y+z)\leq\phi(y)+\phi(z)$ and $\phi(y)-\phi(z)\leq\phi(y-z)$.

    \item[\upshape(2)]\refstepcounter{enumi}\label{item:lem:phi-properties:2}  If $y\preceq z$, then $\phi(y)\leq\phi(z)$. If $y\prec z$, then $\phi(y)<\phi(z)$.

    \item[\upshape(3)]\refstepcounter{enumi}\label{item:lem:phi-properties:3}  $-\mathbb{R}^m_+=\{y\in\mathbb{R}^m:\phi(y)\leq0\}$ and $-\mathbb{R}^m_{++}=\{y\in\mathbb{R}^m:\phi(y)<0\}$.

    \item[\upshape(4)]\refstepcounter{enumi}\label{item:lem:phi-properties:4}  The function $\phi$ is convex and globally Lipschitz continuous with Lipschitz constant one, that is, $|\phi(y)-\phi(z)|\leq\|y-z\|$.
\end{enumerate}
\end{lemma}

% \begin{proof}
% \emph{(a)} For every $j\in[m]$,
% $y_j+z_j\leq\max_{\ell\in[m]}y_\ell+\max_{\ell\in[m]}z_\ell$.
% Taking the maximum over $j$ gives
% $\phi(y+z)\leq\phi(y)+\phi(z).$
% Applying this inequality to $y=(y-z)+z$, we obtain
% $\phi(y) \leq \phi(y-z)+\phi(z),$
% which proves
% $\phi(y)-\phi(z)\leq\phi(y-z)$.

% \emph{(b)} If $y\preceq z$, then $y_j\leq z_j$ for every $j$,
% so $\phi(y)\leq\phi(z)$. If $y\prec z$, define
% $\delta:=\min_{j\in[m]}(z_j-y_j)$.
% Since the number of components is finite, $\delta>0$. Hence
% $y_j\leq z_j-\delta$ for every $j$, and consequently
% $\phi(y)\leq\phi(z)-\delta<\phi(z)$.

% \emph{(c)} The function $\phi$ is the pointwise maximum of finitely
% many linear functions and is therefore convex. Moreover,
% \begin{equation*}
%     \phi(y)-\phi(z)
%     \leq
%     \phi(y-z)
%     \leq
%     \max_{j\in[m]}|y_{j}-z_{j}|
%     \leq
%     \|y-z\|.
% \end{equation*}
% Interchanging $y$ and $z$ gives
% $\phi(z)-\phi(y)\leq\|y-z\|,$
% and therefore
% $|\phi(y)-\phi(z)|\leq\|y-z\|$.
% \emph{(d)} Finally, $\phi(y)\leq0$ holds if and only if
% $y_{j}\leq0$ for every $j$, while $\phi(y)<0$ holds if and only if
% $y_{j}<0$ for every $j$.
% \end{proof}

\subsection{Robust Multiobjective Optimization Problems}
\label{subsec:robust-counterpart}

Let $\mathcal{U}:=\{\xi_1,\ldots,\xi_p\}\subset\mathbb{R}^q$ be a non-empty finite uncertainty set, where each $\xi_i$ represents a possible realization of the uncertain parameters. For any $x\in\mathbb{R}^n$ and $\xi\in\mathcal{U}$, let $H(x,\xi):=(H_1(x,\xi),\ldots,H_m(x,\xi))^\top$ denote the vector of objective functions. For each fixed $\xi\in\mathcal{U}$, we consider the deterministic multiobjective optimization problem
\begin{equation}\notag
\mathcal{P}(\xi):
\quad
\operatorname{min}_{\mathbb{R}^m_+} H(x,\xi),
\qquad x\in\mathbb{R}^n.
\end{equation}
The corresponding uncertain multiobjective optimization problem is given by
\begin{equation}
\label{umop}
\mathcal{P}(\mathcal{U})
:=
\{\mathcal{P}(\xi):\xi\in\mathcal{U}\}.
\tag{$\mathcal{UMOP}$}
\end{equation}

Throughout the paper, we make the following assumption on the objective functions.

\begin{assumption}
\label{ass:scenario-C1}
For each $j\in[m]$, let $H_j:\mathbb{R}^n\times\mathcal{U}\to\mathbb{R}$. For every $\xi\in\mathcal{U}$, the function $H_j(\cdot,\xi):\mathbb{R}^n\to\mathbb{R}$ is continuously differentiable.
\end{assumption}

To handle uncertainty, we consider the objective-wise worst-case approach, in which each objective is replaced by its maximum value over the uncertainty set. Thus, for every $j\in[m]$, we define
\begin{equation*}
F_j(x)
:=
\max_{\xi\in\mathcal{U}}H_j(x,\xi)
=
\max_{i\in[p]}H_j(x,\xi_i).
\end{equation*}
The resulting robust objective vector is $F(x):=(F_1(x),\ldots,F_m(x))^\top$. The robust counterpart of the uncertain multiobjective optimization problem \eqref{umop} is then given by
\begin{equation}
\label{eq:RMOP-section2}
\operatorname{min}_{\mathbb{R}^m_+} F(x),
\qquad x\in\mathbb{R}^n.
\tag{$\mathcal{RMOP}$}
\end{equation}
Here, the uncertainty set $\mathcal{U}$ remains fixed throughout the analysis, while $\xi$ represents an arbitrary in $\mathcal{U}$. The dependence of the robust objective functions and the algorithmic quantities $v$, $\alpha_k$, and $\beta_k$ on uncertainty comes through the entire uncertainty set rather than a single scenario.

We now recall the notions of robust efficiency used in this paper.

\begin{definition}
\label{def:robust-efficiency}
A point $\bar{x}\in\mathbb{R}^n$ is called
\begin{enumerate}[ref=(\alph*)]
    \item[(a)]\refstepcounter{enumi}\label{item:def:robust-efficiency:a} a \emph{robust efficient solution} of \eqref{eq:RMOP-section2} if there is no $x\in\mathbb{R}^n$ such that $F(x)\preceq_{\neq}F(\bar{x})$;

    \item[(b)]\refstepcounter{enumi}\label{item:def:robust-efficiency:b} a \emph{weakly robust efficient solution} of \eqref{eq:RMOP-section2} if there is no $x\in\mathbb{R}^n$ such that $F(x)\prec F(\bar{x})$.
\end{enumerate}
A point is called locally robust efficient or locally weakly robust efficient if the corresponding condition holds in some neighborhood of $\bar{x}$.
\end{definition}
Every robust efficient solution is also weakly robust efficient, but the converse need not hold. The corresponding objective vectors $F(\bar{x})$ are called robust non-dominated and weakly robust non-dominated objective vectors, respectively. Since each robust objective is defined as the maximum over a finite uncertainty set, we identify the uncertain parameter values at which this maximum is attained. For each objective $j\in[m]$, we define the active uncertainty set at $x$ by
\begin{equation*}
\mathcal{U}_j(x)
:=
\left\{
\xi\in\mathcal{U}:
H_j(x,\xi)=F_j(x)
\right\},
\end{equation*}
and the corresponding active index set by
\begin{equation*}
I_j(x)
:=
\left\{
i\in[p]:
H_j(x,\xi_i)=F_j(x)
\right\}.
\end{equation*}
Thus, $\mathcal{U}_j(x)=\{\xi_i:i\in I_j(x)\}$. Since $\mathcal{U}$ is finite and non-empty, both sets are non-empty for every $x\in\mathbb{R}^n$ and $j\in[m]$. We also define the complete active set by
\begin{equation*}
\mathcal{A}(x)
:=
\left\{
(j,\xi):
j\in[m],\;
\xi\in\mathcal{U}_j(x)
\right\}.
\end{equation*}

We now recall some basic concepts needed to study the first-order properties of the robust objective functions. For a continuously differentiable vector-valued function $G:\mathbb{R}^n\to\mathbb{R}^s$, the Jacobian matrix at $x$ is denoted by $JG(x)\in\mathbb{R}^{s\times n}$ and is defined by
\begin{equation*}
[JG(x)]_{r\ell}
:=
\frac{\partial G_r(x)}{\partial x_\ell},
\qquad r\in[s],\quad \ell\in[n].
\end{equation*}

For a convex function $g:\mathbb{R}^n\to\mathbb{R}$, a vector $z\in\mathbb{R}^n$ is called a sub-gradient of $g$ at $x$ if $g(y)\geq g(x)+\langle z,y-x\rangle$ for every $y\in\mathbb{R}^n$. The set of all such vectors is called the convex sub-differential of $g$ at $x$ and is denoted by $\partial g(x)$.

\subsection{Directional Derivatives of the Worst-Case Objectives}
\label{subsec:directional-derivatives}

For a real-valued function $g:\mathbb{R}^n\to\mathbb{R}$, its one-sided directional derivative at $x$ in the direction $d$, whenever it exists, is defined by
\begin{equation*}
g'(x;d)
:=
\lim_{t\downarrow 0}
\frac{g(x+td)-g(x)}{t}.
\end{equation*}
The following theorem gives the directional derivative and sub-differential properties of the worst-case objective functions.

\begin{theorem}
\label{thm:finite-max-directional}
Suppose that Assumption~\ref{ass:scenario-C1} holds. Then, for every $j\in[m]$, the robust objective function $F_j$ is continuous, locally Lipschitz continuous, and directionally differentiable. Moreover, for every $x,d\in\mathbb{R}^n$, we have
\begin{equation}
\label{eq:Fj-directional-formula}
(F_j)'(x;d)
=
\max_{\xi\in\mathcal{U}_j(x)}
\left\langle
\nabla_x H_j(x,\xi),d
\right\rangle.
\end{equation}
If, in addition, each function $H_j(\cdot,\xi_i)$ is convex, then $F_j$ is convex and
\begin{equation}
\label{eq:Fj-subdifferential}
\partial F_j(x)
=
\operatorname{conv}
\left\{
\nabla_x H_j(x,\xi):
\xi\in\mathcal{U}_j(x)
\right\}.
\end{equation}
\end{theorem}

\begin{proof}
Fix $j\in[m]$. Since $F_j$ is the maximum of finitely many continuous functions, it is continuous. We first show that $F_j$ is locally Lipschitz continuous. Let $B\subset\mathbb{R}^n$ be a compact convex neighborhood of a given point. Since the gradients $\nabla_x H_j(\cdot,\xi_i)$ are continuous and the uncertainty set is finite, there exists a constant
\begin{equation*}
M_B
:=
\max_{i\in[p]}
\max_{z\in B}
\|\nabla_x H_j(z,\xi_i)\|
<\infty.
\end{equation*}
By the mean-value inequality, for every $x,y\in B$ and $i\in[p]$, we have
$|H_j(x,\xi_i)-H_j(y,\xi_i)|
\leq M_B\|x-y\|$.
Using the inequality
$\left|\max_i a_i-\max_i b_i\right|
\leq\max_i|a_i-b_i|$,
we obtain
\begin{equation*}
|F_j(x)-F_j(y)|
\leq M_B\|x-y\|.
\end{equation*}
Hence, $F_j$ is locally Lipschitz continuous.
We next prove the directional derivative formula \eqref{eq:Fj-directional-formula}~\cite[Theorem~2.1]{KumarEtAlNCG}. Fix $x,d\in\mathbb{R}^n$ and let $I:=I_j(x)$ be the active index set. If $I\neq[p]$, define
\begin{equation*}
\delta
:=
\min_{i\notin I}
\left(F_j(x)-H_j(x,\xi_i)\right)>0.
\end{equation*}
Since the functions are continuous and the uncertainty set is finite, there exists $\varepsilon>0$ such that no index outside $I$ attains the maximum at $x+td$ for $0<t<\varepsilon$. Therefore, for all sufficiently small $t>0$,
\begin{equation*}
F_j(x+td)
=
\max_{i\in I}H_j(x+td,\xi_i).
\end{equation*}
The same equality clearly holds when $I=[p]$.
Now, for every $i\in I$, the continuous differentiability of $H_j(\cdot,\xi_i)$ gives
\begin{equation*}
H_j(x+td,\xi_i)
=
F_j(x)
+
t\left\langle
\nabla_x H_j(x,\xi_i),d
\right\rangle
+
o_i(t),
\end{equation*}
where $o_i(t)/t\to0$ as $t\downarrow0$. It follows that
\begin{equation*}
\frac{F_j(x+td)-F_j(x)}{t}
=
\max_{i\in I}
\left\{
\left\langle
\nabla_x H_j(x,\xi_i),d
\right\rangle
+
\frac{o_i(t)}{t}
\right\}.
\end{equation*}
Since $I$ is finite, taking the limit as $t\downarrow0$ gives
\begin{equation*}
(F_j)'(x;d)
=
\max_{i\in I_j(x)}
\left\langle
\nabla_x H_j(x,\xi_i),d
\right\rangle,
\end{equation*}
which proves \eqref{eq:Fj-directional-formula}.
Finally, suppose that each function $H_j(\cdot,\xi_i)$ is convex. Since the maximum of finitely many convex functions is convex, $F_j$ is also convex. For any $i\in I_j(x)$ and $y\in\mathbb{R}^n$, convexity gives
\begin{equation*}
\begin{aligned}
F_j(y)
\geq H_j(y,\xi_i)\geq H_j(x,\xi_i)
+\left\langle
\nabla_x H_j(x,\xi_i),y-x
\right\rangle=F_j(x)
+\left\langle
\nabla_x H_j(x,\xi_i),y-x
\right\rangle.
\end{aligned}
\end{equation*}
Thus, every active gradient is a sub-gradient of $F_j$ at $x$. Since the sub-differential is convex, we obtain
\begin{equation*}
\operatorname{conv}
\left\{
\nabla_x H_j(x,\xi_i):
i\in I_j(x)
\right\}
\subseteq
\partial F_j(x).
\end{equation*}
To prove the reverse inclusion, let
$
Q
:=
\operatorname{conv}
\left\{
\nabla_x H_j(x,\xi_i):
i\in I_j(x)
\right\}.
$
Suppose that $z\in\partial F_j(x)$ but $z\notin Q$. Since $Q$ is a compact convex set, the strict separation theorem gives a direction $d\in\mathbb{R}^n$ such that
$
\langle z,d\rangle
>
\max_{q\in Q}\langle q,d\rangle
=
(F_j)'(x;d),
$
where the last equality follows from \eqref{eq:Fj-directional-formula}.
On the other hand, since $z\in\partial F_j(x)$, the sub-gradient inequality gives
$F_j(x+td)\geq F_j(x)+t\langle z,d\rangle$
for every $t>0$. Dividing by $t$ and letting $t\downarrow0$, we obtain
$
(F_j)'(x;d)\geq\langle z,d\rangle,
$
which is a contradiction. Therefore, $z\in Q$, and hence
$\partial F_j(x)\subseteq Q$.
This proves \eqref{eq:Fj-subdifferential}.
\end{proof}

Define the vector directional derivative of the robust objective by
\begin{equation*}
    F'(x;d)
    :=
    \bigl(
        F_1'(x;d),\ldots,F_m'(x;d)
    \bigr)^{\top}.
\end{equation*}
The exact first-order robust descent function is defined by
\begin{equation}
\label{eq:Phi-definition}
    \Phi(x,d)
    :=
    \phi\bigl(F'(x;d)\bigr)
    =
    \max_{j\in[m]}
    \max_{\xi\in\mathcal U_j(x)}
    \left\langle
        \nabla_{x}H_{j}(x,\xi),d
    \right\rangle.
\end{equation}

We next define robust descent and robust criticality for
$F$.

\begin{definition}
\label{def:robust-descent-criticality}
A vector $d\in\mathbb{R}^{n}$ is called
\begin{enumerate}[ref=(\alph*)]
    \item[(a)]\refstepcounter{enumi}\label{item:def:robust-descent-criticality:a} a \emph{robust first-order descent direction} at $x$ if
    $F'(x;d)
       \in-\mathbb{R}^{m}_{++},$
    or equivalently,
    $\Phi(x,d)<0.$
    
    \item[(b)]\refstepcounter{enumi}\label{item:def:robust-descent-criticality:b} a \emph{robust descent direction} for
    $F$ at $x$ if
    there exists $\varepsilon>0$ such that
    $F(x+td)\prec F(x), ~ \text{for every }t\in(0,\varepsilon);$
\end{enumerate}
A point $x$ is called \emph{robust critical} if there is no robust first-order descent direction at $x$, that is,
\begin{equation*}
    \Phi(x,d)\geq0,~~
    \text{for every }d\in\mathbb{R}^{n}.
\end{equation*}
\end{definition}

The following proposition gives the relationship between robust descent directions, robust efficiency, and robust criticality.

\begin{proposition}
\label{prop:descent-and-necessary}
Suppose that Assumption~\ref{ass:scenario-C1} holds. Then the following statements hold:
\begin{enumerate}[ref=(\alph*)]
    \item[\upshape(a)]\refstepcounter{enumi}\label{item:prop:descent-and-necessary:a} Every robust first-order descent direction is a robust descent direction.

    \item[\upshape(b)]\refstepcounter{enumi}\label{item:prop:descent-and-necessary:b} Every locally weakly robust efficient solution of \eqref{eq:RMOP-section2} is robust critical. Consequently, every locally robust efficient solution is also robust critical.

    \item[\upshape(c)]\refstepcounter{enumi}\label{item:prop:descent-and-necessary:c} A point $x$ is robust critical if and only if~
    $
        0\in\operatorname{conv}
        \left\{
            \nabla_x H_j(x,\xi):
            (j,\xi)\in\mathcal{A}(x)
        \right\}.
    $
\end{enumerate}
\end{proposition}

\begin{proof}
\noindent\ref{item:prop:descent-and-necessary:a} Let $d$ be a robust first-order descent direction at $x$. Then $(F_j)'(x;d)<0$ for every $j\in[m]$. By the definition of the directional derivative, for each $j\in[m]$, there exists $\varepsilon_j>0$ such that
$$\frac{F_j(x+td)-F_j(x)}{t}<0$$
for all $t\in(0,\varepsilon_j)$. Since $m$ is finite, we can choose $\varepsilon:=\min_{j\in[m]}\varepsilon_j>0$. Thus, $F_j(x+td)<F_j(x)$ for every $j\in[m]$ and $t\in(0,\varepsilon)$. Hence, $F(x+td)\prec F(x)$ for all $t\in(0,\varepsilon)$, which shows that $d$ is a robust descent direction.

\noindent\ref{item:prop:descent-and-necessary:b} Let $\bar{x}$ be a locally weakly robust efficient solution. Suppose, on the contrary, that $\bar{x}$ is not robust critical. Then there exists a direction $d\in\mathbb{R}^n$ such that $\Phi(\bar{x},d)<0$. By part~\ref{item:prop:descent-and-necessary:a}, $d$ is a robust descent direction, and hence $F(\bar{x}+td)\prec F(\bar{x})$ for all sufficiently small $t>0$. This contradicts the local weak robust efficiency of $\bar{x}$. Therefore, $\bar{x}$ is robust critical. Since every locally robust efficient solution is also locally weakly robust efficient, the second statement follows.

\noindent\ref{item:prop:descent-and-necessary:c} Let
$
Q(x):=
\operatorname{conv}
\left\{
\nabla_x H_j(x,\xi):
(j,\xi)\in\mathcal{A}(x)
\right\}.
$
First, suppose that $0\in Q(x)$. Then, for every $d\in\mathbb{R}^n$, we have
\begin{equation*}
\Phi(x,d)
=
\max_{q\in Q(x)}\langle q,d\rangle
\geq \langle 0,d\rangle
=0.
\end{equation*}
Thus, $\Phi(x,d)\geq0$ for every $d\in\mathbb{R}^n$, which implies that $x$ is robust critical.
Conversely, suppose that $0\notin Q(x)$. Since $Q(x)$ is a compact convex set, the strict separation theorem implies that there exist a direction $d\in\mathbb{R}^n$ and a constant $\gamma>0$ such that
$
\langle q,d\rangle\leq-\gamma
~\text{for every }q\in Q(x).
$
Therefore,
\begin{equation*}
\Phi(x,d)
=
\max_{q\in Q(x)}\langle q,d\rangle
\leq-\gamma<0.
\end{equation*}
This shows that $d$ is a robust first-order descent direction, and hence $x$ is not robust critical. Therefore, $x$ is robust critical if and only if $0\in Q(x)$, which completes the proof.
\end{proof}
The following proposition shows that every robust critical point is a globally weakly robust efficient solution when the objective functions are convex.

\begin{proposition}
\label{prop:critical-sufficient-convex}
Suppose that every function $H_j(\cdot,\xi_i)$ is convex. Then every robust critical point is a globally weakly robust efficient solution of \eqref{eq:RMOP-section2}.
\end{proposition}

\begin{proof}
Since $F_j(x)=\max_{\xi\in\mathcal U}H_j(x,\xi)$, Theorem~\ref{thm:finite-max-directional} implies that each $F_j$ is convex. Let $x$ be a robust critical point. Suppose, on the contrary, that $x$ is not globally weakly robust efficient. Then there exists $y\in\mathbb{R}^n$ such that $F(y)\prec F(x)$, that is, $F_j(y)<F_j(x)$ for every $j\in[m]$.
By the convexity of $F_j$, for every $t\in(0,1)$, we have
\begin{equation*}
F_j(x+t(y-x))
\leq (1-t)F_j(x)+tF_j(y).
\end{equation*}
Subtracting $F_j(x)$ from both sides and dividing by $t>0$, we obtain
\begin{equation*}
\frac{F_j(x+t(y-x))-F_j(x)}{t}
\leq F_j(y)-F_j(x).
\end{equation*}
Taking the limit as $t\downarrow0$ gives
\begin{equation*}
(F_j)'(x;y-x)
\leq F_j(y)-F_j(x)<0
\end{equation*}
for every $j\in[m]$. Therefore,
\begin{equation*}
\Phi(x,y-x)
=
\max_{j\in[m]}(F_j)'(x;y-x)
<0.
\end{equation*}
This contradicts the robust criticality of $x$, which requires $\Phi(x,d)\geq0$ for every $d\in\mathbb{R}^n$. Hence, $x$ is a globally weakly robust efficient solution of \eqref{eq:RMOP-section2}.
\end{proof}

\section{Theoretical Development of Wolfe-Type Robust Non-linear Conjugate Gradient Methods}
\label{sec:conjugate-gradient-method}

\noindent\textbf{Continuous affine-gap model:}
The function $\Phi$ defined in \eqref{eq:Phi-definition} uses the active uncertainty sets $\mathcal U_j(x)$. It gives the exact first-order information of the robust objectives, but it may not be continuous in $x$ when the active uncertain parameter values change. To avoid this difficulty, we use a continuous model that takes all the values in the finite uncertainty set into account. Following the auxiliary model used in \cite[Eq.~(4.1)]{KumarEtAlNCG}, for every $j\in[m]$ and $\xi\in\mathcal U$, define the objective gap by
\begin{equation*}
\delta_j(x,\xi):=H_j(x,\xi)-F_j(x)\leq0.
\end{equation*}
The gap is zero when $\xi\in\mathcal U_j(x)$ and is negative otherwise. For a fixed $\xi\in\mathcal U$, we define
\begin{equation*}
\psi(x,d;\xi):=\max_{j\in[m]}\left\{\delta_j(x,\xi)+\left\langle\nabla_x H_j(x,\xi),d\right\rangle\right\}.
\end{equation*}
Taking the maximum over the uncertainty set gives the robust affine-gap model
\begin{equation}
\label{eq:Psi-section2}
\Psi(x,d):=\max_{\xi\in\mathcal U}\psi(x,d;\xi)
=\max_{\substack{j\in[m]\\i\in[p]}}\left\{\delta_j(x,\xi_i)+\left\langle\nabla_x H_j(x,\xi_i),d\right\rangle\right\}.
\end{equation}
Thus, $\Psi$ uses the objective gaps and gradients for all uncertain parameter values, including those that are not active at $x$. We first establish the properties needed in the subsequent analysis.

\begin{lemma}
\label{lem:Psi-properties}
Suppose that Assumption~\ref{ass:scenario-C1} holds. Then the following statements hold:
\begin{enumerate}[ref=(\alph*)]
\item[\upshape(a)]\refstepcounter{enumi}\label{item:lem:Psi-properties:a} The function $\Psi$ is continuous on $\mathbb R^n\times\mathbb R^n$. For every fixed $x$, the function $\Psi(x,\cdot)$ is finite and convex.
\item[\upshape(b)]\refstepcounter{enumi}\label{item:lem:Psi-properties:b} For all $x,d\in\mathbb R^n$, we have $\Phi(x,d)\leq\Psi(x,d)$ and $\Psi(x,0)=0$.
\item[\upshape(c)]\refstepcounter{enumi}\label{item:lem:Psi-properties:c} If $\Psi(x,d)<0$, then $d$ is a robust first-order descent direction and hence a robust descent direction at $x$.
\item[\upshape(d)]\refstepcounter{enumi}\label{item:lem:Psi-properties:d} There exists a direction $d$ such that $\Phi(x,d)<0$ if and only if there exists a direction $s$ such that $\Psi(x,s)<0$. Consequently,
\begin{equation}
\label{eq:critical-Psi-equivalence}
x\text{ is robust critical}\quad\Longleftrightarrow\quad
\Psi(x,d)\geq0\quad\text{for every }d\in\mathbb R^n.
\end{equation}
\end{enumerate}
\end{lemma}

\begin{proof}
\ref{item:lem:Psi-properties:a} For each $j\in[m]$ and $\xi\in\mathcal U$, consider the function
\begin{equation*}
(x,d)\longmapsto\delta_j(x,\xi)+\left\langle\nabla_x H_j(x,\xi),d\right\rangle.
\end{equation*}
This function is continuous because $H_j(\cdot,\xi)$ is continuously differentiable and $F_j$ is continuous. Since $\mathcal U$ is finite, $\Psi$ is the maximum of finitely many continuous functions and is therefore continuous. For fixed $x$, every term is affine in $d$. Hence, $\Psi(x,\cdot)$ is finite and convex.

\noindent\ref{item:lem:Psi-properties:b} If $\xi\in\mathcal U_j(x)$, then $\delta_j(x,\xi)=0$. Since the maximum defining $\Psi$ includes all active pairs, we have
\begin{equation*}
\Psi(x,d)\geq\max_{j\in[m]}\max_{\xi\in\mathcal U_j(x)}\left\langle\nabla_x H_j(x,\xi),d\right\rangle=\Phi(x,d).
\end{equation*}
Also, every objective gap is non-positive, and for each objective at least one gap is zero. Therefore, $\Psi(x,0)=0$.

\noindent\ref{item:lem:Psi-properties:c} Suppose that $\Psi(x,d)<0$. By part~\ref{item:lem:Psi-properties:b}, $\Phi(x,d)\leq\Psi(x,d)<0$. Thus, $d$ is a robust first-order descent direction. Proposition~\ref{prop:descent-and-necessary} then shows that it is also a robust descent direction.

\noindent\ref{item:lem:Psi-properties:d} If $\Psi(x,s)<0$ for some $s$, then part~\ref{item:lem:Psi-properties:b} gives $\Phi(x,s)<0$. Conversely, suppose that $\Phi(x,d)<0$ for some $d$, and let $\eta:=-\Phi(x,d)>0$. For every active pair $(j,\xi)\in\mathcal A(x)$, we have $\delta_j(x,\xi)=0$ and
\begin{equation*}
\delta_j(x,\xi)+\left\langle\nabla_x H_j(x,\xi),td\right\rangle\leq-t\eta
\qquad\text{for every }t>0.
\end{equation*}
For every inactive pair, $\delta_j(x,\xi)<0$. Since there are only finitely many such pairs, we can choose $\bar t>0$ small enough that
\begin{equation*}
\delta_j(x,\xi)+t\left\langle\nabla_x H_j(x,\xi),d\right\rangle\leq-t\eta
\end{equation*}
for all inactive pairs and $t\in(0,\bar t)$. Combining the active and inactive cases gives $\Psi(x,td)\leq-t\eta<0$ for every $t\in(0,\bar t)$. Taking $s=td$ proves the converse. The characterization of robust criticality now follows.
\end{proof}

\subsection{Robust Descent Direction and Robust Criticality Measure}
\label{subsec:robust-steepest}

Using the affine-gap model~\cite[Eqs.~(4.2)--(4.3)]{KumarEtAlNCG}, we define the robust steepest-descent direction by
\begin{equation}
\label{eq:v-definition-section2}
v(x):=\operatorname*{argmin}_{d\in\mathbb R^n}\left\{\Psi(x,d)+\frac12\|d\|^2\right\}.
\end{equation}
The corresponding robust-criticality measure is
\begin{equation}
\label{eq:theta-definition-section2}
\theta(x):=\Psi\bigl(x,v(x)\bigr)+\frac12\|v(x)\|^2.
\end{equation}
The next theorem shows that the direction is uniquely defined and that both $v$ and $\theta$ characterize robust critical points~\cite[Theorem~4.1]{KumarEtAlNCG}.

\begin{theorem}
\label{thm:v-theta-properties}
Suppose that Assumption~\ref{ass:scenario-C1} holds. Then the following statements hold:
\begin{enumerate}[ref=(\alph*)]
\item[\upshape(a)]\refstepcounter{enumi}\label{item:thm:v-theta-properties:a} For every $x\in\mathbb R^n$, problem \eqref{eq:v-definition-section2} has a unique solution.
\item[\upshape(b)]\refstepcounter{enumi}\label{item:thm:v-theta-properties:b} The following conditions are equivalent:
\begin{enumerate}[ref=(\roman*)]
\item[(i)]\refstepcounter{enumii}\label{item:thm:v-theta-properties:b:i} $x$ is robust critical;
\item[(ii)]\refstepcounter{enumii}\label{item:thm:v-theta-properties:b:ii} $v(x)=0$;
\item[(iii)]\refstepcounter{enumii}\label{item:thm:v-theta-properties:b:iii} $\theta(x)=0$.
\end{enumerate}
\item[\upshape(c)]\refstepcounter{enumi}\label{item:thm:v-theta-properties:c} If $x$ is not robust critical, then $v(x)\neq0$ and
\begin{equation*}
\Psi\bigl(x,v(x)\bigr)\leq-\|v(x)\|^2<0,
\qquad
\theta(x)\leq-\frac12\|v(x)\|^2<0.
\end{equation*}
In particular, $v(x)$ is a robust first-order descent direction and a robust descent direction.
\item[\upshape(d)]\refstepcounter{enumi}\label{item:thm:v-theta-properties:d} The mappings $v:\mathbb R^n\to\mathbb R^n$ and $\theta:\mathbb R^n\to\mathbb R$ are continuous.
\end{enumerate}
\end{theorem}

\begin{proof}
\ref{item:thm:v-theta-properties:a} Fix $x\in\mathbb R^n$ and define $q_x(d):=\Psi(x,d)+\frac12\|d\|^2$. By Lemma~\ref{lem:Psi-properties}, the function $\Psi(x,\cdot)$ is convex. Therefore, $q_x$ is strongly convex and has at most one minimizer. To show that a minimizer exists, choose any active pair $(j,\xi)\in\mathcal A(x)$. Since $\delta_j(x,\xi)=0$, we obtain
\begin{equation*}
\Psi(x,d)\geq\left\langle\nabla_x H_j(x,\xi),d\right\rangle
\geq-\|\nabla_x H_j(x,\xi)\|\,\|d\|.
\end{equation*}
Hence,
\begin{equation*}
q_x(d)\geq\frac12\|d\|^2-\|\nabla_x H_j(x,\xi)\|\,\|d\|.
\end{equation*}
The right-hand side tends to $+\infty$ as $\|d\|\to\infty$. Thus, $q_x$ is continuous and coercive, so it attains its minimum. Strong convexity ensures that the minimizer is unique.

\noindent\ref{item:thm:v-theta-properties:b} First, suppose that $x$ is robust critical. By \eqref{eq:critical-Psi-equivalence}, $\Psi(x,d)\geq0$ for every $d\in\mathbb R^n$. Consequently,
\begin{equation*}
q_x(d)\geq\frac12\|d\|^2\geq0=q_x(0).
\end{equation*}
It follows that $v(x)=0$ and $\theta(x)=0$.
Conversely, suppose that $x$ is not robust critical. Then $\Phi(x,d)<0$ for some direction $d$. By Lemma~\ref{lem:Psi-properties}, there are constants $\eta>0$ and $\bar t>0$ such that $\Psi(x,td)\leq-t\eta$ for all $t\in(0,\bar t)$. For sufficiently small $t>0$, we have
\begin{equation*}
q_x(td)\leq-t\eta+\frac{t^2}{2}\|d\|^2<0=q_x(0).
\end{equation*}
Therefore, $v(x)\neq0$ and $\theta(x)<0$. These two implications establish the equivalence of \ref{item:thm:v-theta-properties:b:i}, \ref{item:thm:v-theta-properties:b:ii}, and \ref{item:thm:v-theta-properties:b:iii}.

\noindent\ref{item:thm:v-theta-properties:c} We now prove the stated bounds. Let $\mathcal M(x)$ be the set of pairs that attain the maximum in $\Psi\bigl(x,v(x)\bigr)$, that is,
\begin{equation*}
\mathcal M(x):=\left\{(j,\xi):j\in[m],\ \xi\in\mathcal U,\ 
\delta_j(x,\xi)+\left\langle\nabla_x H_j(x,\xi),v(x)\right\rangle
=\Psi\bigl(x,v(x)\bigr)\right\}.
\end{equation*}
Since $\Psi(x,\cdot)$ is the maximum of finitely many affine functions, its sub-differential with respect to $d$ is
\begin{equation*}
\partial_d\Psi\bigl(x,v(x)\bigr)
=\operatorname{conv}\left\{\nabla_x H_j(x,\xi):(j,\xi)\in\mathcal M(x)\right\}.
\end{equation*}
The first-order optimality condition for \eqref{eq:v-definition-section2} gives $0\in\partial_d\Psi\bigl(x,v(x)\bigr)+v(x)$. Hence, there are coefficients $\lambda_{j,\xi}\geq0$, indexed by $\mathcal M(x)$, such that $\sum_{(j,\xi)\in\mathcal M(x)}\lambda_{j,\xi}=1$ and
\begin{equation*}
-v(x)=\sum_{(j,\xi)\in\mathcal M(x)}\lambda_{j,\xi}\nabla_x H_j(x,\xi).
\end{equation*}
For each pair in $\mathcal M(x)$, the corresponding affine expression equals $\Psi\bigl(x,v(x)\bigr)$. Multiplying these expressions by $\lambda_{j,\xi}$ and adding gives
\begin{equation*}
\begin{aligned}
\Psi\bigl(x,v(x)\bigr)
&=\sum_{(j,\xi)\in\mathcal M(x)}\lambda_{j,\xi}
\left[\delta_j(x,\xi)+\left\langle\nabla_x H_j(x,\xi),v(x)\right\rangle\right]\\
&=\sum_{(j,\xi)\in\mathcal M(x)}\lambda_{j,\xi}\delta_j(x,\xi)-\|v(x)\|^2\leq-\|v(x)\|^2,
\end{aligned}
\end{equation*}
because every objective gap is non-positive. It follows that
\begin{equation*}
\theta(x)=\Psi\bigl(x,v(x)\bigr)+\frac12\|v(x)\|^2
\leq-\frac12\|v(x)\|^2.
\end{equation*}
If $x$ is not robust critical, part~\ref{item:thm:v-theta-properties:b} gives $v(x)\neq0$. Thus, $\Psi\bigl(x,v(x)\bigr)<0$, and Lemma~\ref{lem:Psi-properties} shows that $v(x)$ is both a robust first-order descent direction and a robust descent direction.

\noindent\ref{item:thm:v-theta-properties:d} Finally, we prove continuity. Let $x_\nu\to x$ and write $v_\nu:=v(x_\nu)$. Since the gradients are continuous and the uncertainty set is finite, there are a neighborhood $V$ of $x$ and a constant $M>0$ such that
\begin{equation*}
\|\nabla_x H_j(z,\xi)\|\leq M
\qquad\text{for all }z\in V,\ j\in[m],\ \xi\in\mathcal U.
\end{equation*}
For all sufficiently large $\nu$, choose an active pair $(j_\nu,\xi_\nu)\in\mathcal A(x_\nu)$. By the optimality of $v_\nu$ and the equality $\Psi(x_\nu,0)=0$, we have
\begin{equation*}
0\geq\Psi(x_\nu,v_\nu)+\frac12\|v_\nu\|^2
\geq-M\|v_\nu\|+\frac12\|v_\nu\|^2.
\end{equation*}
Therefore, $\|v_\nu\|\leq2M$, so the sequence $\{v_\nu\}$ is bounded.
Take any convergent sub-sequence $v_{\nu_r}\to\bar v$. For every fixed $d\in\mathbb R^n$, the optimality of $v_{\nu_r}$ gives
\begin{equation*}
\Psi(x_{\nu_r},v_{\nu_r})+\frac12\|v_{\nu_r}\|^2
\leq\Psi(x_{\nu_r},d)+\frac12\|d\|^2.
\end{equation*}
Passing to the limit and using the continuity of $\Psi$, we obtain
\begin{equation*}
\Psi(x,\bar v)+\frac12\|\bar v\|^2
\leq\Psi(x,d)+\frac12\|d\|^2
\qquad\text{for every }d\in\mathbb R^n.
\end{equation*}
Thus, $\bar v$ minimizes $q_x$. By uniqueness, $\bar v=v(x)$. Since every convergent subsequence has the same limit and $\{v_\nu\}$ is bounded, we conclude that $v(x_\nu)\to v(x)$. Hence, $v$ is continuous. The continuity of $\theta$ now follows from \eqref{eq:theta-definition-section2} and the continuity of $\Psi$.
\end{proof}

The direction $v(x)$ can also be computed by solving a quadratic program, as shown next.

\begin{corollary}
\label{cor:QP-v}
For a fixed $x$, the pair $\bigl(v(x),\alpha(x)\bigr)$, where $\alpha(x)=\Psi\bigl(x,v(x)\bigr)$, is obtained by solving
\begin{equation}
\label{eq:QP-v}
\begin{aligned}
\underset{d\in\mathbb R^n,\,\alpha\in\mathbb R}{\operatorname{min}}\quad&
\alpha+\frac12\|d\|^2\\
\text{subject to}\quad&
H_j(x,\xi_i)-F_j(x)+\left\langle\nabla_x H_j(x,\xi_i),d\right\rangle\leq\alpha,\\
&j\in[m],\qquad i\in[p].
\end{aligned}
\end{equation}
This quadratic program has $n+1$ variables and $mp$ affine inequality constraints.
\end{corollary}

\begin{proof}
For any fixed $d$, the smallest feasible value of $\alpha$ is
\begin{equation*}
\alpha=\max_{\substack{j\in[m]\\i\in[p]}}
\left\{H_j(x,\xi_i)-F_j(x)+\left\langle\nabla_x H_j(x,\xi_i),d\right\rangle\right\}
=\Psi(x,d).
\end{equation*}
Substituting this value into the objective of \eqref{eq:QP-v} gives exactly the minimization problem \eqref{eq:v-definition-section2}. The result follows from the uniqueness of $v(x)$.
\end{proof}

The following remark describes two special cases of the model.

\begin{remark}
\label{rem:special-cases-v}
If $p=1$, then the uncertainty set contains only $\xi_1$, and every objective gap is zero. Therefore,
\begin{equation*}
\Psi(x,d)=\max_{j\in[m]}\left\langle\nabla_x H_j(x,\xi_1),d\right\rangle.
\end{equation*}
In this case, \eqref{eq:v-definition-section2} is the usual multiobjective steepest-descent subproblem. If $m=p=1$, then $\Psi(x,d)=\langle\nabla_x H_1(x,\xi_1),d\rangle$, and hence
\begin{equation*}
v(x)=-\nabla_x H_1(x,\xi_1),\qquad
\theta(x)=-\frac12\|\nabla_x H_1(x,\xi_1)\|^2.
\end{equation*}
Thus, for one objective and one uncertain parameter value, the direction reduces to the classical negative-gradient direction.
\end{remark}

\subsubsection{Lipschitz Estimates}
\label{subsec:lipschitz-estimates}

For the line-search and convergence analysis, we need bounds on the changes in the gradients and the affine-gap model. The following lemma provides these bounds.

\begin{lemma}
\label{lem:Psi-Lipschitz}
Let $\Omega\subset\mathbb R^n$ be convex. Suppose that, for every $j\in[m]$, $i\in[p]$, and $x,y\in\Omega$,
\begin{equation}
\label{eq:gradient-Lipschitz-assumption}
\|\nabla_x H_j(x,\xi_i)-\nabla_x H_j(y,\xi_i)\|\leq L\|x-y\|,
\end{equation}
and
\begin{equation}
\label{eq:gradient-bound-assumption}
\|\nabla_x H_j(x,\xi_i)\|\leq M.
\end{equation}
Then, for every $d\in\mathbb R^n$,
\begin{equation*}
\left|\left\langle\nabla_x H_j(x,\xi_i)-\nabla_x H_j(y,\xi_i),d\right\rangle\right|
\leq L\|x-y\|\,\|d\|,
\end{equation*}
and
\begin{equation}
\label{eq:Psi-Lipschitz-bound}
|\Psi(x,d)-\Psi(y,d)|\leq\bigl(2M+L\|d\|\bigr)\|x-y\|.
\end{equation}
\end{lemma}

\begin{proof}
By the Cauchy--Schwarz inequality and \eqref{eq:gradient-Lipschitz-assumption}, we have
\begin{equation*}
\begin{aligned}
\left|\left\langle\nabla_x H_j(x,\xi_i)-\nabla_x H_j(y,\xi_i),d\right\rangle\right|\leq\|\nabla_x H_j(x,\xi_i)-\nabla_x H_j(y,\xi_i)\|\,\|d\|\leq L\|x-y\|\,\|d\|.
\end{aligned}
\end{equation*}
Next, since $\Omega$ is convex, the mean-value inequality and \eqref{eq:gradient-bound-assumption} give
$|H_j(x,\xi_i)-H_j(y,\xi_i)|\leq M\|x-y\|$.
Taking the maximum over $i\in[p]$ also gives
$|F_j(x)-F_j(y)|\leq M\|x-y\|$.
Hence, for every $j\in[m]$ and $i\in[p]$,
\begin{equation*}
\begin{aligned}
&\left|\delta_j(x,\xi_i)+\left\langle\nabla_x H_j(x,\xi_i),d\right\rangle
-\delta_j(y,\xi_i)-\left\langle\nabla_x H_j(y,\xi_i),d\right\rangle\right|\\
&\qquad\leq|H_j(x,\xi_i)-H_j(y,\xi_i)|+|F_j(x)-F_j(y)|\\
&\qquad\quad+\left|\left\langle\nabla_x H_j(x,\xi_i)-\nabla_x H_j(y,\xi_i),d\right\rangle\right|\leq\bigl(2M+L\|d\|\bigr)\|x-y\|.
\end{aligned}
\end{equation*}
Finally, for any two finite families of real numbers $\{a_{ji}\}$ and $\{b_{ji}\}$, we have
\begin{equation*}
\left|\max_{j,i}a_{ji}-\max_{j,i}b_{ji}\right|\leq\max_{j,i}|a_{ji}-b_{ji}|.
\end{equation*}
Applying this inequality to the terms defining $\Psi(x,d)$ and $\Psi(y,d)$ proves \eqref{eq:Psi-Lipschitz-bound}.
\end{proof}

\subsubsection{Elementary Inequalities}
\label{subsec:elementary-inequalities}

We end this section with a few elementary inequalities that will be used in the convergence analysis. Since these inequalities are straightforward, we omit their proofs~\cite[Lemma~2.4]{LucambioPrudente2018}.

\begin{lemma}
\label{lem:elementary-inequalities}
For all $a,b\in\mathbb R$ and $\tau>0$, the following inequalities hold:
\begin{align}
ab&\leq\frac12a^2+\frac12b^2,\notag\\
2ab&\leq2\tau^2a^2+\frac{1}{2\tau^2}b^2,\notag\\
(a+b)^2&\leq2a^2+2b^2,\notag\\
(a+b)^2&\leq(1+2\tau^2)a^2+\left(1+\frac{1}{2\tau^2}\right)b^2.\notag
\end{align}
\end{lemma}

% \begin{proof}
% Since $(a-b)^2\geq0$, we have $2ab\leq a^2+b^2$, which proves \eqref{eq:young-basic}. Applying this inequality to $2\tau a$ and $b/\tau$ gives
% \begin{equation*}
% 2ab\leq2\tau^2a^2+\frac{1}{2\tau^2}b^2,
% \end{equation*}
% which proves \eqref{eq:young-scaled}. Next, using $(a+b)^2=a^2+2ab+b^2$ together with \eqref{eq:young-basic}, we obtain $(a+b)^2\leq2a^2+2b^2$. Finally, applying \eqref{eq:young-scaled} to the cross term $2ab$ gives
% \begin{equation*}
% \begin{aligned}
% (a+b)^2
% \leq a^2+2\tau^2a^2+\frac{1}{2\tau^2}b^2+b^2=(1+2\tau^2)a^2+\left(1+\frac{1}{2\tau^2}\right)b^2.
% \end{aligned}
% \end{equation*}
% This completes the proof.
% \end{proof}

The results above will be used to develop robust standard and strong Wolfe line searches in Section~\ref{sec:wolfe-zoutendijk}. In particular, $\Psi$ provides a continuous first-order model, $v(x)$ gives the steepest-descent part of the non-linear conjugate gradient direction, and $\|v(x)\|$ and $-\theta(x)$ measure how close a point is to robust criticality.

\subsection{Robust Wolfe Line Searches and Zoutendijk-Type Conditions}
\label{sec:wolfe-zoutendijk}

After choosing a search direction, a line search determines the step size along that direction. Very small steps may lead to slow progress, while large steps may fail to decrease the objective values. In scalar optimization, Armijo and Wolfe conditions are commonly used to choose suitable steps. In this section, we extend these ideas to the robust multiobjective problem \eqref{eq:RMOP-section2} with a finite uncertainty set. Recall that
\begin{equation*}
    F(x)=\bigl(F_1(x),\ldots,F_m(x)\bigr)^\top,
    \qquad
    F_j(x)=\max_{\xi\in\mathcal U}H_j(x,\xi).
\end{equation*}
The functions $F_j$ may be non-smooth even though each $H_j(\cdot,\xi)$ is continuously differentiable. Therefore, we cannot generally use a Jacobian of $F$ in the classical Wolfe conditions. Instead, we use the continuous affine-gap model $\Psi$ defined in \eqref{eq:Psi-section2}.

\subsubsection{Robust Armijo and Wolfe Conditions}
\label{subsec:robust-wolfe-conditions}

Let $x,d\in\mathbb{R}^{n}$ satisfy
\begin{equation}
\notag
    \Psi(x,d)
    =\max_{\xi\in\mathcal U}\psi(x,d;\xi)<0.
\end{equation}
By Lemma~\ref{lem:Psi-properties}, this condition ensures that $d$ is a robust first-order descent direction and hence a robust descent direction. Recall that $\boldsymbol{e}:=(1,\ldots,1)^\top\in\mathbb{R}^{m}$.
We first define the robust Armijo condition, which requires sufficient decrease in every objective.

\begin{definition}
\label{def:robust-armijo}
Let $0<\rho<1$. A step size $\alpha>0$ satisfies the robust Armijo
condition at $x$ along $d$ if
\begin{equation}
\label{eq:robust-armijo-section3}
    F(x+\alpha d)
    \preceq
    F(x)
    +
    \rho\alpha\Psi(x,d)\boldsymbol{e}.
\end{equation}
Equivalently,
\begin{equation*}
    \max_{\xi\in\mathcal U}H_j(x+\alpha d,\xi)
    \leq
    \max_{\xi\in\mathcal U}H_j(x,\xi)
    +\rho\alpha\max_{\xi\in\mathcal U}\psi(x,d;\xi),
    \qquad
    \text{for every }j\in[m].
\end{equation*}
\end{definition}
Since $\Psi(x,d)<0$, condition \eqref{eq:robust-armijo-section3} gives $F(x+\alpha d)\prec F(x)$. Thus, an accepted Armijo step decreases every robust objective.
We next add curvature conditions to obtain the standard and strong robust Wolfe conditions~\cite[Definition~3.1]{LucambioPrudente2018}.
\begin{definition}
\label{def:robust-wolfe}
Let $d$ satisfy $\Psi(x,d)<0$, and let
$0<\rho<\sigma<1.$
A step size $\alpha>0$ satisfies the \emph{robust standard Wolfe
conditions} if
\begin{align}
    F(x+\alpha d)
    &\preceq
    F(x)+\rho\alpha\Psi(x,d)\boldsymbol{e},
    \label{eq:RW1}
    \\
    \Psi(x+\alpha d,d)
    &\geq
    \sigma\Psi(x,d).
    \label{eq:RW2}
\end{align}
It satisfies the \emph{robust strong Wolfe conditions} if
\begin{align}
    F(x+\alpha d)
    &\preceq
    F(x)+\rho\alpha\Psi(x,d)\boldsymbol{e},
    \label{eq:RSW1}
    \\
    \bigl|\Psi(x+\alpha d,d)\bigr|
    &\leq
    \sigma\bigl|\Psi(x,d)\bigr|.
    \label{eq:RSW2}
\end{align}
\end{definition}
In both definitions, the first inequality ensures sufficient decrease and helps exclude overly large steps. The curvature condition requires the descent rate to change sufficiently, helping to avoid unnecessarily small steps.
The following remark shows that these conditions reduce to the classical Wolfe conditions when there is only one objective and one uncertain parameter value.
\begin{remark}
\label{rem:scalar-wolfe-reduction}
If $m=p=1$, then
$\Psi(x,d)
 =\langle\nabla_x H_1(x,\xi_1),d\rangle.$
Consequently, \eqref{eq:RW1}--\eqref{eq:RW2} become
\begin{align*}
    H_1(x+\alpha d,\xi_1)
    &\leq
    H_1(x,\xi_1)+\rho\alpha
    \langle\nabla_x H_1(x,\xi_1),d\rangle,
    \\
    \langle\nabla_x H_1(x+\alpha d,\xi_1),d\rangle
    &\geq
    \sigma\langle\nabla_x H_1(x,\xi_1),d\rangle,
    \end{align*}
which are precisely the classical Wolfe conditions. Likewise,
\eqref{eq:RSW2} reduces to the classical strong Wolfe curvature condition.
\end{remark}

The use of a common model value for all objective functions is important.

\begin{remark}
\label{rem:common-scalar-model}
One might replace $\Psi(x,d)\boldsymbol{e}$ in \eqref{eq:RW1} by the vector directional derivative $F'(x;d)$. However, this does not work in general. Different objectives may then have different intervals of acceptable Armijo steps, and there may be no common step satisfying the curvature condition. This difficulty occurs even in deterministic multiobjective optimization, where $p=1$; see \cite[Section~3]{LucambioPrudente2018}. By using $\Psi(x,d)$, we obtain a common descent bound for all robust objectives.
\end{remark}

A step size $\alpha>0$ is called \emph{model-exact} if $\Psi(x+\alpha d,d)=0$. When $m=p=1$, this becomes the usual first-order condition for an exact line search. The methods considered here do not require model-exact steps.

\subsubsection{Robust objectives along a search line}
\label{subsec:line-restrictions}

We now examine how the robust objectives change along a search direction. Since $F_j$ may be non-smooth, we use directional derivatives to estimate these changes.

\begin{lemma}
\label{lem:line-derivative-bound}
Suppose that Assumption~\ref{ass:scenario-C1} holds. Fix
$x,d\in\mathbb{R}^{n}$, and define
$g_j(t):=F_j(x+td)$ for $t\geq0$ and $j\in[m]$. Then each
$g_j$ is locally Lipschitz continuous and hence absolutely continuous
on every compact interval. At every point where $g_j$ is differentiable,
\begin{equation}
\label{eq:line-derivative-Psi-bound}
    g_j'(t)=\bigl(F_j\bigr)'(x+td;d)
    \leq\Phi(x+td,d)\leq\Psi(x+td,d).
\end{equation}
\end{lemma}

\begin{proof}
For every $t\geq0$, we have $g_j(t)=\max_{\xi\in\mathcal U}H_j(x+td,\xi)$. By Theorem~\ref{thm:finite-max-directional}, $F_j$ is locally Lipschitz continuous. Since $t\mapsto x+td$ is affine, $g_j$ is also locally Lipschitz continuous. Hence, it is absolutely continuous on every compact interval and differentiable almost everywhere.
At a point where $g_j$ is differentiable, its derivative equals the one-sided directional derivative of $F_j$ along $d$. Using Theorem~\ref{thm:finite-max-directional}, the definition of $\Phi$, and Lemma~\ref{lem:Psi-properties}, we obtain
\begin{equation*}
    \bigl(F_j\bigr)'(x+td;d)
    \leq\max_{\ell\in[m]}
    \bigl(F_\ell\bigr)'(x+td;d)
    =\Phi(x+td,d)\leq\Psi(x+td,d),
\end{equation*}
which proves \eqref{eq:line-derivative-Psi-bound}.
\end{proof}

Before proving the existence of Wolfe steps, we show that every model-descent direction admits sufficiently small Armijo steps.

\begin{lemma}
\label{lem:small-armijo}
Suppose that Assumption~\ref{ass:scenario-C1} holds. Fix
$x,d\in\mathbb{R}^{n}$ such that $\Psi(x,d)<0$, and let
$0<\rho<1$. Then there exists $\varepsilon>0$ such that every
$\alpha\in(0,\varepsilon)$ satisfies the robust Armijo condition
\eqref{eq:robust-armijo-section3}.
\end{lemma}

\begin{proof}
Let $c:=\Psi(x,d)=\max_{\xi\in\mathcal U}\psi(x,d;\xi)<0$. By Theorem~\ref{thm:finite-max-directional} and Lemma~\ref{lem:Psi-properties}, for every $j\in[m]$ we have $\bigl(F_j\bigr)'(x;d)\leq\Phi(x,d)\leq c<\rho c$, where the last inequality follows from $0<\rho<1$ and $c<0$. Hence, by the definition of the directional derivative, there exists $\varepsilon_j>0$ such that
\begin{equation*}
    \frac{F_j(x+\alpha d)-F_j(x)}{\alpha}<\rho c
    \qquad (0<\alpha<\varepsilon_j).
\end{equation*}
Since there are only finitely many objectives, $\varepsilon:=\min_{j\in[m]}\varepsilon_j>0$. It follows that $F_j(x+\alpha d)<F_j(x)+\rho\alpha c$ for all $j\in[m]$ and $\alpha\in(0,\varepsilon)$. Thus, the robust Armijo condition holds.
\end{proof}

\subsubsection{Existence of robust Wolfe step sizes}
\label{subsec:existence-wolfe}

We next prove that the robust standard and strong Wolfe conditions admit suitable step sizes~\cite[cf.~Proposition~3.2]{LucambioPrudente2018}. The proof uses the absolute continuity of $F_j$ along a line and the continuity of $\Psi$.

\begin{theorem}
\label{thm:existence-robust-wolfe}
Suppose that Assumption~\ref{ass:scenario-C1} holds. Let
$x,d\in\mathbb{R}^{n}$ satisfy
$\Psi(x,d)<0$. Assume that $F$ is bounded below component-wise along the ray $x+td$; that is, there exists
$A\in\mathbb{R}^{m}$ such that
\begin{equation}
\label{eq:ray-lower-bound}
    A\preceq F(x+td)
    \qquad
    \text{for every }t\geq0.
\end{equation}
Then, for every $0<\rho<\sigma<1$, there is a non-empty open interval $I\subset(0,\infty)$ such that every $\alpha\in I$ satisfies both the robust standard and strong Wolfe conditions.
\end{theorem}

\begin{proof}
Set
$c:=\Psi(x,d)=\displaystyle\max_{\xi\in\mathcal U}\psi(x,d;\xi)<0,$
and define $g_j(t):=F_j(x+td)=\max_{\xi\in\mathcal U}H_j(x+td,\xi)$ and $\ell_j(t):=F_j(x)+\rho tc$. By Lemma~\ref{lem:small-armijo}, we have $g_j(t)<\ell_j(t)$ for every $j$ when $t>0$ is sufficiently small. However, $g_j(t)\geq A_j$ by \eqref{eq:ray-lower-bound}, while $\ell_j(t)\to-\infty$ as $t\to\infty$. Since both functions are continuous, they must meet at some positive value of $t$. Let $T_j$ be their first positive intersection.
Let $T:=\min_{j\in[m]}T_j$, and choose $r\in[m]$ such that
$T=T_r$. Then
\begin{equation*}
    F_j(x+td)\leq F_j(x)+\rho tc
    \quad(j\in[m],\ 0\leq t\leq T),
\end{equation*}
with strict inequality for $0<t<T$, and
\begin{equation}
\label{eq:equality-at-T}
    F_r(x+Td)-F_r(x)=\rho Tc.
\end{equation}

By Lemma~\ref{lem:line-derivative-bound}, $g_r$ is absolutely continuous on $[0,T]$ and satisfies $g_r'(t)\leq\Psi(x+td,d)$ almost everywhere. We show that there is a point
$\widehat t\in(0,T)$ satisfies
\begin{equation}
\label{eq:Psi-reaches-rho}
    \Psi(x+\widehat t d,d)\geq\rho c.
\end{equation}
If no such point existed, continuity of $\Psi$ and the fundamental theorem of calculus would give
\begin{equation*}
    \rho Tc=g_r(T)-g_r(0)
    =\int_0^Tg_r'(t)\,dt
    \leq\int_0^T\Psi(x+td,d)\,dt<\rho Tc,
\end{equation*}
This contradicts \eqref{eq:equality-at-T}.
Now choose $\tau$ such that $\rho<\tau<\sigma$. Since $c<0$, we have $c<\sigma c<\tau c<\rho c$. Thus, $\Psi(x,d)=c<\tau c$, while \eqref{eq:Psi-reaches-rho} gives $\Psi(x+\widehat t d,d)>\tau c$. By continuity of $\Psi$, there exists $\bar\alpha\in(0,\widehat t)$ such that $\Psi(x+\bar\alpha d,d)=\tau c$.
Because $\bar\alpha<T$, the Armijo inequalities are strict at
$\bar\alpha$. Moreover,
\begin{equation*}
    \Psi(x+\bar\alpha d,d)=\tau c>\sigma c,
    \qquad
    |\Psi(x+\bar\alpha d,d)|=\tau|c|<\sigma|c|.
\end{equation*}
Thus, both curvature conditions hold strictly at $\bar\alpha$. Since $F$ and $\Psi$ are continuous, these inequalities also hold on a sufficiently small open interval around $\bar\alpha$ contained in $(0,T)$. This proves the result.
\end{proof}

\begin{remark}
\label{rem:ray-lower-bound}
Condition \eqref{eq:ray-lower-bound} holds if each robust objective $F_j$ is bounded below on $\mathbb{R}^{n}$. However, the theorem only requires a lower bound along the chosen search direction. It does not require differentiability of $F_j$; continuous differentiability of each function $H_j(\cdot,\xi)$ is sufficient.
\end{remark}

\subsubsection{A robust Zoutendijk-type condition}
\label{subsec:robust-zoutendijk}

We now study the decrease produced by repeated Wolfe steps~\cite[cf.~Proposition~3.3]{LucambioPrudente2018}. Consider the iteration
\begin{equation}
\label{eq:general-line-search-section3}
    x_{k+1}=x_k+\alpha_{k}d_k,
    \qquad
    k=0,1,2,\ldots,
\end{equation}
where $c_k:=\Psi(x_k,d_k)<0$ and each step size $\alpha_k>0$ satisfies the robust standard Wolfe conditions. Since $\Psi(x_k,0)=0$, we have $d_k\neq0$ for every $k$.
Define the initial robust level set by
\begin{equation*}
    \mathcal{L}_0
    :=
    \left\{
        x\in\mathbb{R}^{n}:
        F(x)\preceq F(x_0)
    \right\}.
\end{equation*}

We make the following assumption on the gradients near the robust level set.

\begin{assumption}
\label{ass:section3-regularity}
There exist an open convex set
$\mathcal{N}\supset\mathcal{L}_0$ and constants $L>0$ and $M>0$
such that, for every $j\in[m]$, $\xi\in\mathcal U$, and
$x,y\in\mathcal{N}$,
\begin{equation}
\label{eq:A1-bounded}
\begin{aligned}
    \left\|
        \nabla_xH_j(x,\xi)-\nabla_xH_j(y,\xi)
    \right\|
    &\leq
    L\|x-y\|,\\
    \|\nabla_xH_j(x,\xi)\|
    &\leq
    M.
\end{aligned}
\end{equation}
\end{assumption}

We also assume that the robust objectives are bounded below on this level set.

\begin{assumption}
\label{ass:section3-lower-bound}
There exists $\underline{F}\in\mathbb{R}^{m}$ such that
\begin{equation*}
    \underline{F}\preceq F(x)
    \qquad
    \text{for every }x\in\mathcal{L}_0.
\end{equation*}
\end{assumption}

The gap terms $H_j(x,\xi)-F_j(x)$ in $\Psi$ affect the Lipschitz bound used in the analysis. This leads to an additional term $2M$ in the robust Zoutendijk estimate below.

\begin{theorem}
\label{thm:robust-zoutendijk}
Suppose that Assumptions~\ref{ass:scenario-C1},
\ref{ass:section3-regularity}, and
\ref{ass:section3-lower-bound} hold. Let $\{x_k\}$ be generated by
\eqref{eq:general-line-search-section3}, where
$c_{k}=\Psi(x_k,d_k)<0,$
and suppose that every $\alpha_{k}$ satisfies the robust standard Wolfe
conditions with fixed parameters $0<\rho<\sigma<1$. Then
\begin{equation}
\label{eq:robust-zoutendijk-series}
    \sum_{k=0}^{\infty}
    \frac{\Psi(x_k,d_k)^2}
    {\|d_k\|\bigl(2M+L\|d_k\|\bigr)}
    <\infty.
\end{equation}
More precisely, for every $r\in[m]$,
\begin{equation}
\label{eq:robust-zoutendijk-bound}
    \sum_{k=0}^{\infty}
    \frac{\Psi(x_k,d_k)^2}
    {\|d_k\|\bigl(2M+L\|d_k\|\bigr)}
    \leq
    \frac{F_r(x_0)-\underline{F}_r}
    {\rho(1-\sigma)}.
\end{equation}
\end{theorem}

\begin{proof}
Recall that $c_k=\Psi(x_k,d_k)=\max_{\xi\in\mathcal U}\psi(x_k,d_k;\xi)$ and $F_r(x_k)=\max_{\xi\in\mathcal U}H_r(x_k,\xi)$. Both quantities are defined over the full uncertainty set $\mathcal U$.
The robust Armijo condition and $c_{k}<0$ give
\begin{equation*}
    F(x_{k+1})
    \preceq
    F(x_k)+\rho\alpha_{k}c_{k}\boldsymbol{e}
    \prec
    F(x_k).
\end{equation*}
Therefore, $F(x_k)\preceq F(x_0)$ for every $k\geq0$. Thus, all iterates belong to $\mathcal{L}_0\subset\mathcal{N}$.
The robust standard Wolfe curvature condition gives
$
    \Psi(x_{k+1},d_k)
    \geq
    \sigma\Psi(x_k,d_k)
    =
    \sigma c_{k}.$
Consequently,
\begin{equation}
\label{eq:curvature-lower-difference}
\begin{aligned}
    \Psi(x_{k+1},d_k)-\Psi(x_k,d_k)
    &\geq
    (\sigma-1)c_{k}=
    (1-\sigma)(-c_{k})
    >
    0.
\end{aligned}
\end{equation}

Since $x_k,x_{k+1}\in\mathcal{N}$ and $\mathcal{N}$ is convex, Lemma~\ref{lem:Psi-Lipschitz} gives
\begin{equation*}
\begin{aligned}
    \left|
        \Psi(x_{k+1},d_k)-\Psi(x_k,d_k)
    \right|
    &\leq
    \bigl(2M+L\|d_k\|\bigr)
    \|x_{k+1}-x_k\|=
    \alpha_{k}
    \|d_k\|
    \bigl(2M+L\|d_k\|\bigr).
\end{aligned}
\end{equation*}
Combining this bound with \eqref{eq:curvature-lower-difference}, we obtain
$
    (1-\sigma)(-c_{k})
    \leq
    \alpha_{k}
    \|d_k\|
    \bigl(2M+L\|d_k\|\bigr).
$
Since $d_k\neq0$ and the denominator is positive, we obtain
\begin{equation*}
    \alpha_{k}
    \geq
    \frac{(1-\sigma)(-c_{k})}
    {\|d_k\|\bigl(2M+L\|d_k\|\bigr)}.
\end{equation*}
Multiplying this inequality by $-c_{k}>0$ yields
\begin{equation}
\label{eq:alpha-c-lower}
    \alpha_{k}(-c_{k})
    \geq
    (1-\sigma)
    \frac{c_{k}^2}
    {\|d_k\|\bigl(2M+L\|d_k\|\bigr)}.
\end{equation}
Next, fix $r\in[m]$. The $r$th component of the robust Armijo condition gives
\begin{equation*}
    \max_{\xi\in\mathcal U}H_r(x_{k+1},\xi)
    \leq
    \max_{\xi\in\mathcal U}H_r(x_k,\xi)
    +\rho\alpha_{k}c_{k}.
\end{equation*}
Thus, $\rho\alpha_k(-c_k)\leq F_r(x_k)-F_r(x_{k+1})$. Summing from $k=0$ to $N$, we obtain
\begin{equation*}
\begin{aligned}
    \rho\sum_{k=0}^{N}\alpha_{k}(-c_{k})
    \leq
    \sum_{k=0}^{N}
    \bigl(F_r(x_k)-F_r(x_{k+1})\bigr)=
    F_r(x_0)-F_r(x_{N+1}).
\end{aligned}
\end{equation*}
Since $x_{N+1}\in\mathcal{L}_0$, Assumption~\ref{ass:section3-lower-bound} gives $F_r(x_{N+1})\geq\underline{F}_r$. Therefore,
\begin{equation}
\label{eq:summable-alpha-c}
    \rho\sum_{k=0}^{N}\alpha_{k}(-c_{k})
    \leq
    F_r(x_0)-\underline{F}_r.
\end{equation}

Combining \eqref{eq:alpha-c-lower} with
\eqref{eq:summable-alpha-c}, we obtain
\begin{equation*}
    \rho(1-\sigma)
    \sum_{k=0}^{N}
    \frac{c_{k}^2}
    {\|d_k\|\bigl(2M+L\|d_k\|\bigr)}
    \leq
    F_r(x_0)-\underline{F}_r.
\end{equation*}
All terms in the sum are non-negative. Letting $N\to\infty$ gives
\begin{equation*}
    \sum_{k=0}^{\infty}
    \frac{c_{k}^2}
    {\|d_k\|\bigl(2M+L\|d_k\|\bigr)}
    \leq
    \frac{F_r(x_0)-\underline{F}_r}
    {\rho(1-\sigma)}.
\end{equation*}
Since $c_{k}=\Psi(x_k,d_k)$, this proves
\eqref{eq:robust-zoutendijk-bound} and, consequently,
\eqref{eq:robust-zoutendijk-series}.
\end{proof}

The next remark explains the additional term in the denominator.

\begin{remark}
\label{rem:robust-zoutendijk-denominator}
In smooth deterministic vector optimization, the directional model contains only gradient terms, so its change can be bounded by $L\|x-y\|\,\|d\|$. In the robust case, $\Psi$ also contains the objective-gap term $H_j(x,\xi)-F_j(x)$ for $\xi\in\mathcal U$. Changes in this term depend on $\|x-y\|$ but not on $\|d\|$. This produces the additional term $2M$ in the denominator of \eqref{eq:robust-zoutendijk-series}. Without further assumptions, this term cannot generally be removed.
\end{remark}

If the model satisfies a stronger Lipschitz condition, we recover the classical Zoutendijk estimate.

\begin{corollary}
\label{cor:classical-zoutendijk}
In addition to the hypotheses of
Theorem~\ref{thm:robust-zoutendijk}, suppose that there exists a
constant $L_{\Psi}>0$, independent of $k$, such that
\begin{equation}
\label{eq:model-Lipschitz-strong}
    |\Psi(y,d_k)-\Psi(x,d_k)|
    \leq
    L_{\Psi}\|y-x\|\,\|d_k\|
\end{equation}
for every $k\geq0$ and all $x,y\in\mathcal{N}$. Then
\begin{equation}
\label{eq:classical-zoutendijk-series}
    \sum_{k=0}^{\infty}
    \frac{\Psi(x_k,d_k)^2}{\|d_k\|^2}
    <\infty.
\end{equation}
More precisely, for every $r\in[m]$,
\begin{equation}
\label{eq:classical-zoutendijk-bound}
    \sum_{k=0}^{\infty}
    \frac{\Psi(x_k,d_k)^2}{\|d_k\|^2}
    \leq
    \frac{
        L_{\Psi}\bigl(F_r(x_0)-\underline{F}_r\bigr)
    }{
        \rho(1-\sigma)
    }.
\end{equation}
\end{corollary}

\begin{proof}
By \eqref{eq:model-Lipschitz-strong}, taking $x=x_k$, $y=x_{k+1}$, and using $x_{k+1}-x_k=\alpha_k d_k$, we obtain
\begin{equation*}
\begin{aligned}
    \left|
        \Psi(x_{k+1},d_k)-\Psi(x_k,d_k)
    \right|
    \leq
    L_{\Psi}\|x_{k+1}-x_k\|\,\|d_k\|=
    L_{\Psi}\alpha_{k}\|d_k\|^2.
\end{aligned}
\end{equation*}
Combining this estimate with
\eqref{eq:curvature-lower-difference} gives
$(1-\sigma)(-c_{k}) \leq L_{\Psi}\alpha_{k}\|d_k\|^2.$
Since $d_k\neq0$, it follows that
\begin{equation*}
    \alpha_{k}(-c_{k})
    \geq
    \frac{1-\sigma}{L_{\Psi}}
    \frac{c_{k}^2}{\|d_k\|^2}.
\end{equation*}
Using \eqref{eq:summable-alpha-c}, we obtain
\begin{equation*}
    \frac{\rho(1-\sigma)}{L_{\Psi}}
    \sum_{k=0}^{N}
    \frac{c_{k}^2}{\|d_k\|^2}
    \leq
    F_r(x_0)-\underline{F}_r.
\end{equation*}
Letting $N\to\infty$ and using
$c_{k}=\Psi(x_k,d_k)$ proves
\eqref{eq:classical-zoutendijk-bound} and
\eqref{eq:classical-zoutendijk-series}.
\end{proof}

\begin{remark}
\label{rem:deterministic-model-regularity}
If $p=1$, there is only one uncertain parameter value, so every objective gap is zero and
$\Psi(x,d) = \max_{j\in[m]} \left\langle\nabla_xH_j(x,\xi_1),d\right\rangle.$
Consequently, if the gradients are Lipschitz continuous with common
constant $L$, then
$|\Psi(y,d)-\Psi(x,d)| \leq L\|y-x\|\,\|d\|.$
Thus, the stronger bound \eqref{eq:model-Lipschitz-strong} holds automatically in the deterministic case with $L_{\Psi}=L$. When $p>1$, this bound is an additional assumption. The general estimate \eqref{eq:robust-zoutendijk-series} does not require it.
\end{remark}
\subsection{Convergence of the Robust Steepest-Descent Method}
\label{subsec:robust-steepest-convergence}
We now apply the robust Zoutendijk estimate to the steepest-descent direction $v(x)$ defined in \eqref{eq:v-definition-section2}. This gives the following convergence result.

\begin{corollary}
\label{cor:robust-steepest-convergence}
Suppose that Assumptions~\ref{ass:scenario-C1},
\ref{ass:section3-regularity}, and
\ref{ass:section3-lower-bound} hold. Consider the iteration
\begin{equation*}
    x_{k+1}=x_k+\alpha_{k}
    v(x_k),
\end{equation*}
where, whenever $v(x_k)\neq0$, the step size $\alpha_{k}>0$
satisfies the robust standard Wolfe conditions with fixed parameters
$0<\rho<\sigma<1$.
Then the method either stops at a robust critical point after finitely many iterations or generates an infinite sequence satisfying
\begin{equation*}
    \sum_{k=0}^{\infty}\|v(x_k)\|^3<\infty
    \qquad\text{and}\qquad
    \lim_{k\to\infty}\|v(x_k)\|=0.
\end{equation*}
More precisely, in the infinite case, for every $r\in[m]$,
\begin{equation}
\label{eq:steepest-cubic-bound}
    \sum_{k=0}^{\infty}\|v(x_k)\|^3
    \leq
    \frac{
        (2M+LM)\bigl(F_r(x_0)-\underline{F}_r\bigr)
    }{
        \rho(1-\sigma)
    }.
\end{equation}
Moreover, every accumulation point of $\{x_k\}$ is robust critical.
\end{corollary}

\begin{proof}
First, suppose that $v(x_k)=0$ for some $k$. By Theorem~\ref{thm:v-theta-properties}, $x_k$ is robust critical, so the method stops.
Next, suppose that $v(x_k)\neq0$ for every $k$, and set $v_k:=v(x_k)$ and $c_k:=\Psi(x_k,v_k)$. By Theorem~\ref{thm:v-theta-properties},
\begin{equation}
\label{eq:ck-vk-descent}
    c_{k}
    \leq
    -\|v_k\|^2
    <
    0.
\end{equation}
Thus, $v_k$ is a valid robust descent direction at $x_k$.
The robust Armijo condition gives
\begin{equation*}
    F(x_{k+1})
    \preceq
    F(x_k)+\rho\alpha_{k}c_{k}\boldsymbol{e}
    \prec
    F(x_k).
\end{equation*}
Therefore,
$F(x_k)\preceq F(x_0) \qquad \text{for every }k\geq0,$
and hence $x_k\in\mathcal{L}_0\subset\mathcal{N}$. All the hypotheses
of Theorem~\ref{thm:robust-zoutendijk} are therefore satisfied with
$d_k=v_k$. Consequently,
\begin{equation*}
    \sum_{k=0}^{\infty}
    \frac{c_{k}^2}
    {\|v_k\|\bigl(2M+L\|v_k\|\bigr)}
    <\infty.
\end{equation*}

To use this estimate, we first bound $\|v_k\|$. Let the set of affine terms attaining the maximum in $\Psi(x_k,v_k)$ be
\begin{equation*}
    \mathcal{M}_{k}
    :=
    \operatorname*{argmax}_{\substack{j\in[m]\\\xi\in\mathcal U}}
    \left\{
        \delta_j(x_k,\xi)
        +
        \left\langle
            \nabla_xH_j(x_k,\xi),v_k
        \right\rangle
    \right\}.
\end{equation*}
Since $\Psi(x_k,\cdot)$ is the maximum of finitely many affine
functions, its sub-differential at $v_k$ is
\begin{equation*}
    \partial_d\Psi(x_k,v_k)
    =
    \operatorname{conv}
    \left\{
        \nabla_xH_j(x_k,\xi):
        (j,\xi)\in\mathcal{M}_{k}
    \right\}.
\end{equation*}
The first-order optimality condition for the strongly convex problem
defining $v_k$ is
$0\in\partial_d\Psi(x_k,v_k)+v_k.$
Therefore, there exist coefficients
$\lambda_{j,\xi}^{k}\geq0$, indexed by
$(j,\xi)\in\mathcal{M}_{k}$, such that
\begin{equation*}
    \sum_{(j,\xi)\in\mathcal{M}_{k}}\lambda_{j,\xi}^{k}=1
\quad \text{and}\quad
    -v_k
    =
    \sum_{(j,\xi)\in\mathcal{M}_{k}}
    \lambda_{j,\xi}^{k}
    \nabla_xH_j(x_k,\xi).
\end{equation*}
Since $x_k\in\mathcal{N}$, Assumption~\ref{ass:section3-regularity} gives $\|\nabla_xH_j(x_k,\xi)\|\leq M$ for every $\xi\in\mathcal U$. Therefore,
\begin{equation}
\label{eq:vk-bounded-M}
\begin{aligned}
    \|v_k\|
    \leq
    \sum_{(j,\xi)\in\mathcal{M}_{k}}
    \lambda_{j,\xi}^{k}
    \|\nabla_xH_j(x_k,\xi)\|\leq
    M
    \sum_{(j,\xi)\in\mathcal{M}_{k}}
    \lambda_{j,\xi}^{k}
    =
    M.
\end{aligned}
\end{equation}

It follows from \eqref{eq:ck-vk-descent} that
$-c_{k}\geq\|v_k\|^2,$
and therefore
$c_{k}^2\geq\|v_k\|^4.$
Using this inequality together with \eqref{eq:vk-bounded-M}, we obtain
\begin{equation*}
\begin{aligned}
    \frac{c_{k}^2}
    {\|v_k\|\bigl(2M+L\|v_k\|\bigr)}
    \geq
    \frac{\|v_k\|^4}
    {\|v_k\|\bigl(2M+L\|v_k\|\bigr)}=
    \frac{\|v_k\|^3}
    {2M+L\|v_k\|}\geq
    \frac{\|v_k\|^3}
    {2M+LM}.
\end{aligned}
\end{equation*}
Combining this estimate with the precise Zoutendijk bound
\eqref{eq:robust-zoutendijk-bound} gives, for every $r\in[m]$,
\begin{equation*}
    \frac{1}{2M+LM}
    \sum_{k=0}^{\infty}\|v_k\|^3
    \leq
    \frac{F_r(x_0)-\underline{F}_r}
    {\rho(1-\sigma)}.
\end{equation*}
This proves \eqref{eq:steepest-cubic-bound}. In particular, the series $\sum_{k=0}^{\infty}\|v_k\|^3$ converges. Since all its terms are non-negative, $\|v_k\|^3\to0$. Hence,
\begin{equation*}
    \lim_{k\to\infty}\|v(x_k)\|
    =
    \lim_{k\to\infty}\|v_k\|
    =
    0.
\end{equation*}
Finally, let $\bar{x}$ be an accumulation point of $\{x_k\}$. Then some subsequence $\{x_{k_\ell}\}$ converges to $\bar{x}$. Since $v$ is continuous by Theorem~\ref{thm:v-theta-properties},$
    v(\bar{x})
    =
    \lim_{\ell\to\infty}v(x_{k_\ell})
    =
    0.$
Theorem~\ref{thm:v-theta-properties} now implies that $\bar{x}$ is robust critical.
\end{proof}

We finish by showing that every robust strong Wolfe step also satisfies the robust standard Wolfe conditions.
\begin{remark}
\label{rem:strong-implies-standard}
Suppose that $\alpha_k$ satisfies the robust strong Wolfe conditions. Since $\Psi(x_k,d_k)<0$, the strong curvature condition gives
\begin{equation*}
    \left|\Psi(x_{k+1},d_k)\right|
    \leq
    \sigma\left|\Psi(x_k,d_k)\right|.
\end{equation*}
Consequently,
\begin{equation*}
\begin{aligned}
    \Psi(x_{k+1},d_k)
    \geq
    -\sigma\left|\Psi(x_k,d_k)\right|=
    \sigma\Psi(x_k,d_k).
\end{aligned}
\end{equation*}
This is the robust standard Wolfe curvature condition. Since both types of Wolfe conditions use the same Armijo inequality, every robust strong Wolfe step also satisfies the robust standard Wolfe conditions. Hence, the robust Zoutendijk result and Corollary~\ref{cor:robust-steepest-convergence} also hold for robust strong Wolfe steps.
\end{remark}

These results provide the line-search foundation for the robust non-linear conjugate gradient methods studied next. Under the ray lower-bound condition \eqref{eq:ray-lower-bound}, Theorem~\ref{thm:existence-robust-wolfe} ensures that suitable Wolfe steps exist. Theorem~\ref{thm:robust-zoutendijk} gives the summability estimate used in the convergence analysis.

\section{Robust Non-linear Conjugate Gradient Method and Its Convergence}
\label{sec:general-ncg}
In this section, we develop a non-linear conjugate gradient (NLCG) method for the robust multiobjective problem \eqref{eq:RMOP-section2} with a finite uncertainty set. At each iteration, the method combines the robust steepest-descent direction $v(x_k)$ with the previous search direction. It uses first-order information and requires little memory, without computing Hessian matrices or their approximations.
One difficulty is that the affine-gap function $\Psi(x,\cdot)$ defined in \eqref{eq:Psi-section2} is convex but is not necessarily positively homogeneous. It contains the objective-gap terms $H_j(x,\xi)-F_j(x)$, which do not scale with the search direction. Hence, when $p>1$, the inequality
\begin{equation*}
    \Psi(x,a+\beta b)
    \leq
    \Psi(x,a)+\beta\Psi(x,b)
\end{equation*}
may fail. Therefore, the usual analysis for smooth vector optimization cannot be applied directly. To handle this difficulty, we introduce a homogeneous gradient support function and use it to obtain suitable bounds on the conjugate gradient parameter.

\subsection{A homogeneous support function for direction control}
\label{subsec:Gamma-bound}

For $x,d\in\mathbb{R}^n$, define
\begin{equation*}
    \Gamma(x,d)
    :=
    \max_{\substack{j\in[m]\\\xi\in\mathcal U}}
    \left\langle
        \nabla_xH_j(x,\xi),d
    \right\rangle.
\end{equation*}
Unlike $\Psi$, the function $\Gamma(x,\cdot)$ contains only gradient terms. It is therefore positively homogeneous and sub-additive. The following lemma gives the properties needed to control the search direction.

\begin{lemma}
\label{lem:Gamma-transport}
Suppose that Assumption~\ref{ass:scenario-C1} holds. For any $x,a,b\in\mathbb{R}^n$ and $\beta,\lambda\geq0$, the following relations hold:
\begin{align}
    \Gamma(x,\lambda a)
    &=
    \lambda\Gamma(x,a),
    \label{eq:Gamma-homogeneous}\\
    \Gamma(x,a+\beta b)
    &\leq
    \Gamma(x,a)+\beta\Gamma(x,b),
    \label{eq:Gamma-sublinear}\\
    \Psi(x,a+\beta b)
    &\leq
    \Psi(x,a)+\beta\Gamma(x,b).
    \label{eq:Psi-Gamma-transport}
\end{align}
If, in addition,
\begin{equation*}
    \|\nabla_xH_j(x,\xi)\|\leq M
    \qquad
    \text{for every }j\in[m]\text{ and }\xi\in\mathcal U,
\end{equation*}
then
\begin{equation*}
    |\Gamma(x,d)|\leq M\|d\|
    \qquad
    \text{for every }d\in\mathbb{R}^{n}.
\end{equation*}
\end{lemma}

\begin{proof}
By the definition of $\Gamma$, for $\lambda\geq0$, we have
\begin{equation*}
\begin{aligned}
    \Gamma(x,\lambda a)
    =
    \max_{\substack{j\in[m]\\\xi\in\mathcal U}}
    \left\langle
        \nabla_xH_j(x,\xi),\lambda a
    \right\rangle=
    \lambda
    \max_{\substack{j\in[m]\\\xi\in\mathcal U}}
    \left\langle
        \nabla_xH_j(x,\xi),a
    \right\rangle=
    \lambda\Gamma(x,a).
\end{aligned}
\end{equation*}
This proves \eqref{eq:Gamma-homogeneous}. Next, for every $(j,\xi)\in[m]\times\mathcal U$, the linearity of the inner product gives
\begin{equation*}
\begin{aligned}
    \left\langle
        \nabla_xH_j(x,\xi),a+\beta b
    \right\rangle
    =
    \left\langle
        \nabla_xH_j(x,\xi),a
    \right\rangle
    +
    \beta
    \left\langle
        \nabla_xH_j(x,\xi),b
    \right\rangle\leq
    \Gamma(x,a)+\beta\Gamma(x,b),
\end{aligned}
\end{equation*}
where we have used $\beta\geq0$. Taking the maximum over all pairs proves \eqref{eq:Gamma-sublinear}.
To prove \eqref{eq:Psi-Gamma-transport}, recall that $\delta_j(x,\xi):=H_j(x,\xi)-F_j(x)\leq0$. For every $(j,\xi)\in[m]\times\mathcal U$,
\begin{equation*}
\begin{aligned}
    &\delta_j(x,\xi)
    +
    \left\langle
        \nabla_xH_j(x,\xi),a+\beta b
    \right\rangle\\
    &\quad=
    \left[
        \delta_j(x,\xi)
        +
        \left\langle
            \nabla_xH_j(x,\xi),a
        \right\rangle
    \right]
    +
    \beta
    \left\langle
        \nabla_xH_j(x,\xi),b
    \right\rangle\leq
    \Psi(x,a)+\beta\Gamma(x,b).
\end{aligned}
\end{equation*}
Taking the maximum over all pairs gives \eqref{eq:Psi-Gamma-transport}. Finally, by the Cauchy--Schwarz inequality,
\begin{equation*}
    \left|
        \left\langle
            \nabla_xH_j(x,\xi),d
        \right\rangle
    \right|
    \leq
    \|\nabla_xH_j(x,\xi)\|\,\|d\|
    \leq
    M\|d\|.
\end{equation*}
Thus, each term defining $\Gamma(x,d)$ lies between $-M\|d\|$ and $M\|d\|$. The same bound holds for their maximum, so $|\Gamma(x,d)|\leq M\|d\|$.
\end{proof}

\subsection{The robust NLCG algorithm}
\label{subsec:RNLCG-algorithm}

Starting from $x_0\in\mathbb{R}^n$, we define the robust NLCG search directions by
\begin{equation*}
    d_k
    :=
    \begin{cases}
        v(x_0), & k=0,\\[1mm]
        v(x_k)+\beta_{k}d_{k-1}, & k\geq1,
    \end{cases}
\end{equation*}
where $\beta_k\geq0$ is the conjugate gradient parameter after applying the restriction described below. We later consider robust versions of the Fletcher--Reeves (FR), conjugate-descent (CD), Dai--Yuan (DY), Polak--Ribi\`ere--Polyak (PRP), and Hestenes--Stiefel (HS) formulas.
\begin{algorithm}[htbp]
\caption{Robust non-linear conjugate gradient algorithm}
\label{alg:robust-ncg}
\begin{algorithmic}[1]
\Require Initial point $x_0\in\mathbb{R}^n$, line-search parameters $0<\rho<\sigma<1$,
         descent parameter $\mu\in[0,1)$, stopping tolerance $\varepsilon\geq0$
         (a small positive $\varepsilon$ in numerical computations).
\State Compute $v_0:=v(x_0)$ and set $k:=0$.
\While{$\|v_k\|>\varepsilon$}
    \If{$k=0$}
        \State $d_0:=v_0$
    \Else
        \State Compute a raw parameter $\widehat\beta_k$, restrict it to the admissible
               interval of Subsection~\ref{subsec:beta-restriction}, and obtain $\beta_k\geq0$.
        \State $d_k:=v_k+\beta_k d_{k-1}$
        \State Check the descent test
        \begin{equation}\label{eq:algorithm-descent-test}
            \Psi(x_k,d_k)\leq(1-\mu)\,\Psi(x_k,v_k).
        \end{equation}
        \If{\eqref{eq:algorithm-descent-test} fails}
            \State $\beta_k:=0$, \ $d_k:=v_k$ \Comment{restart}
        \EndIf
    \EndIf
    \State Choose $\alpha_k>0$ satisfying the robust standard Wolfe conditions
           \eqref{eq:RW1}--\eqref{eq:RW2} or the robust strong Wolfe conditions
           \eqref{eq:RSW1}--\eqref{eq:RSW2}.
    \State $x_{k+1}:=x_k+\alpha_k d_k$
    \State $v_{k+1}:=v(x_{k+1})$
    \State $k:=k+1$
\EndWhile
\State \Return $x_k$ \Comment{with $\varepsilon=0$, $x_k$ is an exact robust critical point}
\end{algorithmic}
\end{algorithm}

The stopping test follows from Theorem~\ref{thm:v-theta-properties}, which shows that
\begin{equation*}
    v(x_k)=0
    \quad\Longleftrightarrow\quad
    x_k\text{ is robust critical}.
\end{equation*}

The restart in Step~2 also guarantees descent. If $v_k\neq0$, then $\Psi(x_k,v_k)<0$, and $0\leq\mu<1$ gives
\begin{equation*}
    \Psi(x_k,v_k)
    \leq
    (1-\mu)\Psi(x_k,v_k)
    <
    0.
\end{equation*}
Thus, choosing $d_k=v_k$ satisfies \eqref{eq:algorithm-descent-test}. We now state the sufficient-descent condition used in the convergence analysis.

\begin{definition}
\label{def:robust-sufficient-descent}
The non-terminal directions $\{d_k\}$ satisfy the robust sufficient-descent condition if there exists a constant $\kappa>0$, independent of $k$, such that
\begin{equation*}
    \Psi(x_k,d_k)
    \leq
    \kappa\Psi(x_k,v_k)
\end{equation*}
at every iteration for which $v_k\neq0$.
\end{definition}

In the proposed algorithm, we take $\kappa=1-\mu>0$. This condition also holds at $k=0$ because $d_0=v_0$ and $\Psi(x_0,v_0)\leq(1-\mu)\Psi(x_0,v_0)$. If $v_k\neq0$, Theorem~\ref{thm:v-theta-properties} gives $\Psi(x_k,v_k)<0$. Hence sufficient descent implies
\begin{equation*}
    \Psi(x_k,d_k)
    \leq
    \kappa\Psi(x_k,v_k)
    <
    0.
\end{equation*}
Therefore, by Lemma~\ref{lem:Psi-properties}, $d_k$ is a robust first-order descent direction as well as a robust descent direction. If the ray lower-bound condition of Theorem~\ref{thm:existence-robust-wolfe} holds, suitable standard and strong Wolfe step sizes also exist.

\subsection{Admissible bounds for the conjugate gradient parameter}
\label{subsec:beta-restriction}

We next give an explicit range for $\beta_k$ that guarantees robust descent~\cite[cf.~Lemma~4.1]{LucambioPrudente2018}.

\begin{lemma}
\label{lem:beta-descent-bound}
Suppose that Assumption~\ref{ass:scenario-C1} holds. Let $k\geq1$,
and define
\begin{equation*}
    v_k:=v(x_k)\neq0,
    \qquad
    q_{k}:=\Gamma(x_k,d_{k-1}).
\end{equation*}
Let $d_k:=v_k+\beta_kd_{k-1}$ with $\beta_k\geq0$. Then the following statements hold.

\begin{enumerate}[ref=(\alph*)]
    \item[(a)]\refstepcounter{enumi}\label{item:lem:beta-descent-bound:a} If
    \begin{equation}
    \label{eq:beta-descent-range}
        \beta_{k}
        \in
        \begin{cases}
            [0,\infty),
            & q_{k}\leq0,\\[1mm]
            \displaystyle
            \left[
                0,
                -\frac{\Psi(x_k,v_k)}{q_{k}}
            \right),
            & q_{k}>0,
        \end{cases}
    \end{equation}
    then
    $\Psi(x_k,d_k)<0.$
    Hence $d_k$ is both a robust first-order descent direction and a robust descent direction.

    \item[(b)]\refstepcounter{enumi}\label{item:lem:beta-descent-bound:b} Let $\mu\in[0,1)$. If
    \begin{equation}
    \label{eq:beta-sufficient-range}
        \beta_{k}
        \in
        \begin{cases}
            [0,\infty),
            & q_{k}\leq0,\\[1mm]
            \displaystyle
            \left[
                0,
                -\frac{\mu\Psi(x_k,v_k)}{q_{k}}
            \right],
            & q_{k}>0,
        \end{cases}
    \end{equation}
    then
    \begin{equation*}
        \Psi(x_k,d_k)
        \leq
        (1-\mu)\Psi(x_k,v_k)
        <0.
    \end{equation*}
\end{enumerate}
\end{lemma}

\begin{proof}
Recall that, for any direction $d$,
\begin{equation*}
    \Psi(x_k,d)=\max_{\xi\in\mathcal U}\psi(x_k,d;\xi),
    \qquad
    \Gamma(x_k,d)
    =\max_{\substack{j\in[m]\\\xi\in\mathcal U}}
      \langle\nabla_xH_j(x_k,\xi),d\rangle.
\end{equation*}
Since $v_k\neq0$, Theorem~\ref{thm:v-theta-properties} gives $\Psi(x_k,v_k)<0$. Using $\beta_k\geq0$ and the transport inequality \eqref{eq:Psi-Gamma-transport}, we obtain
\begin{equation}
\label{eq:Psi-direction-upper}
\begin{aligned}
    \Psi(x_k,d_k)
    =
    \Psi(x_k,v_k+\beta_{k}d_{k-1})\leq
    \Psi(x_k,v_k)
    +
    \beta_{k}\Gamma(x_k,d_{k-1})=
    \Psi(x_k,v_k)+\beta_{k}q_{k}.
\end{aligned}
\end{equation}

Suppose first that $q_{k}\leq0$. Since $\beta_{k}\geq0$,
\begin{equation*}
    \Psi(x_k,d_k)
    \leq
    \Psi(x_k,v_k)+\beta_{k}q_{k}
    \leq
    \Psi(x_k,v_k)
    <0.
\end{equation*}
Thus, part~\ref{item:lem:beta-descent-bound:a} holds when $q_k\leq0$. Since $0\leq\mu<1$ and $\Psi(x_k,v_k)<0$, we also have $\Psi(x_k,d_k)\leq(1-\mu)\Psi(x_k,v_k)<0$. This proves part~\ref{item:lem:beta-descent-bound:b} for $q_k\leq0$.
Now let $q_k>0$. If $\beta_k$ satisfies \eqref{eq:beta-descent-range}, then $\beta_kq_k<-\Psi(x_k,v_k)$. From \eqref{eq:Psi-direction-upper}, we get
\begin{equation*}
\begin{aligned}
    \Psi(x_k,d_k)
    \leq
    \Psi(x_k,v_k)+\beta_{k}q_{k}<
    \Psi(x_k,v_k)-\Psi(x_k,v_k)
    =
    0.
\end{aligned}
\end{equation*}
This proves part~\ref{item:lem:beta-descent-bound:a} for $q_k>0$. Finally, if $\beta_k$ satisfies \eqref{eq:beta-sufficient-range}, then $\beta_kq_k\leq-\mu\Psi(x_k,v_k)$. Hence,
\begin{equation*}
\begin{aligned}
    \Psi(x_k,d_k)
    \leq
    \Psi(x_k,v_k)+\beta_{k}q_{k}\leq
    \Psi(x_k,v_k)-\mu\Psi(x_k,v_k)=
    (1-\mu)\Psi(x_k,v_k)
    <0.
\end{aligned}
\end{equation*}
This proves part~\ref{item:lem:beta-descent-bound:b}.
\end{proof}

The lemma leads to a direct rule for choosing $\beta_k$. Let $\widehat\beta_k\in\mathbb{R}$ be any well-defined raw conjugate gradient parameter, and define
\begin{equation}
\label{eq:beta-upper-adm}
    \beta_{k}^{\mathrm{adm}}
    :=
    \begin{cases}
        +\infty,
        & \Gamma(x_k,d_{k-1})\leq0,\\[2mm]
        \displaystyle
        -\frac{
            \mu\Psi(x_k,v_k)
        }{
            \Gamma(x_k,d_{k-1})
        },
        & \Gamma(x_k,d_{k-1})>0.
    \end{cases}
\end{equation}
The upper bound $\beta_k^{\mathrm{adm}}$ is non-negative because $\Psi(x_k,v_k)<0$ and $\mu\geq0$. We then choose
\begin{equation*}
    \beta_{k}
    :=
    \min
    \left\{
        \max\{0,\widehat\beta_{k}\},
        \beta_{k}^{\mathrm{adm}},
        \beta_{\max}
    \right\},
\end{equation*}
where $\beta_{\max}\in(0,\infty]$ is an optional upper bound. This choice gives $0\leq\beta_k\leq\beta_k^{\mathrm{adm}}$. Therefore, Lemma~\ref{lem:beta-descent-bound} ensures that
\begin{equation*}
    \Psi(x_k,d_k)
    \leq
    (1-\mu)\Psi(x_k,v_k)
    <0.
\end{equation*}

We also record why restarting with the robust steepest-descent direction is always valid.

\begin{corollary}
\label{cor:restart-restores-descent}
Suppose that $v_k\neq0$ and let $\mu\in[0,1)$. If a trial
direction
$\widehat d_k := v_k+\widehat\beta_{k}d_{k-1}$
does not satisfy
\begin{equation*}
    \Psi(x_k,\widehat d_k)
    \leq
    (1-\mu)\Psi(x_k,v_k),
\end{equation*}
then the restarted direction $d_k:=v_k$ satisfies the required
sufficient-descent inequality.
\end{corollary}

\begin{proof}
Since $v_k\neq0$, Theorem~\ref{thm:v-theta-properties} gives $\Psi(x_k,v_k)<0$. For $0\leq\mu<1$, it follows that $\Psi(x_k,v_k)\leq(1-\mu)\Psi(x_k,v_k)<0$. Thus, setting $\beta_k=0$ and $d_k=v_k$ restores sufficient descent.
\end{proof}

\subsection{Well-definedness of the robust NLCG method}
\label{subsec:well-defined-RNLCG}

We now show that each non-terminal iteration admits a descent direction and a suitable step size.

\begin{proposition}
\label{prop:RNLCG-well-defined}
Suppose that Assumption~\ref{ass:scenario-C1} holds. Let the line-search
parameters satisfy $0<\rho<\sigma<1$. At every non-critical iterate
$x_k$, suppose that $\beta_{k}$ is selected so that
\begin{equation*}
    \Psi(x_k,d_k)
    \leq
    \kappa\Psi(x_k,v_k)
\end{equation*}
for some fixed constant $\kappa>0$. Assume also that the robust
objectives are component-wise bounded below along every generated search
ray: for every $k$, there exists $A^k\in\mathbb{R}^{m}$ such that
\begin{equation}
\label{eq:generated-ray-lower-bound}
    A^k\preceq F(x_k+td_k)
    \qquad
    \text{for every }t\geq0.
\end{equation}
Then either the method terminates at a robust critical point, or every non-terminal search direction is a robust descent direction. At each non-terminal iteration, there is also a non-empty open interval of positive step sizes satisfying both the robust standard and the robust strong Wolfe conditions.
\end{proposition}

\begin{proof}
If $v_k=0$, Theorem~\ref{thm:v-theta-properties} shows that $x_k$ is robust critical, so the algorithm stops. Otherwise, $v_k\neq0$ and $\Psi(x_k,v_k)<0$. By sufficient descent,
\begin{equation*}
    \Psi(x_k,d_k)
    \leq
    \kappa\Psi(x_k,v_k)
    <0.
\end{equation*}
Lemma~\ref{lem:Psi-properties} then shows that $d_k$ is a robust descent direction. By the ray lower bound \eqref{eq:generated-ray-lower-bound}, we can apply Theorem~\ref{thm:existence-robust-wolfe} to $(x_k,d_k)$. This gives an open interval of step sizes satisfying both Wolfe-type conditions. The argument holds at every non-terminal iteration.
\end{proof}

\subsection{General convergence results}
\label{subsec:abstract-RNLCG-convergence}

We first establish convergence without specifying a particular formula for $\widehat\beta_k$. The proof uses robust sufficient descent, the Wolfe conditions, and a condition on the size of the search directions. The main tool is the robust Zoutendijk estimate~\cite[cf.~Theorem~4.2]{LucambioPrudente2018}.

\begin{theorem}
\label{thm:general-RNLCG-convergence}
Suppose that Assumptions~\ref{ass:scenario-C1},
\ref{ass:section3-regularity}, and
\ref{ass:section3-lower-bound} hold. Let $\{x_k\}$ be an infinite
sequence generated by the robust NLCG algorithm. Assume that:

\begin{enumerate}[ref=(\roman*)]
    \item[(i)]\refstepcounter{enumi}\label{item:thm:general-RNLCG-convergence:i} there exists a constant $\kappa>0$, independent of
    $k$, such that
    \begin{equation*}
        \Psi(x_k,d_k)
        \leq
        \kappa\Psi(x_k,v_k)
        \qquad
        \text{for every }k;
    \end{equation*}

    \item[(ii)]\refstepcounter{enumi}\label{item:thm:general-RNLCG-convergence:ii} every $\alpha_{k}$ satisfies the robust standard Wolfe
    conditions with fixed parameters $0<\rho<\sigma<1$;

    \item[(iii)]\refstepcounter{enumi}\label{item:thm:general-RNLCG-convergence:iii}
    \begin{equation}
    \label{eq:general-direction-divergence}
        \sum_{k=0}^{\infty}
        \frac{1}{
            \|d_k\|
            \bigl(2M+L\|d_k\|\bigr)
        }
        =
        \infty.
    \end{equation}
\end{enumerate}
Then
\begin{equation*}
    \liminf_{k\to\infty}\|v(x_k)\|=0.
\end{equation*}
\end{theorem}

\begin{proof}
By \eqref{eq:Psi-section2},
\begin{equation*}
    \Psi(x_k,d_k)
    =\max_{\xi\in\mathcal U}\psi(x_k,d_k;\xi)
    \qquad\text{for every }k.
\end{equation*}
Suppose, to the contrary, that $\liminf_{k\to\infty}\|v(x_k)\|>0$. Then there are $\gamma>0$ and $k_0\in\mathbb{N}$ such that
\begin{equation*}
    \|v_k\|
    =
    \|v(x_k)\|
    \geq
    \gamma
    \qquad
    \text{for every }k\geq k_0.
\end{equation*}
By Theorem~\ref{thm:v-theta-properties}, $\Psi(x_k,v_k)\leq-\|v_k\|^2$. Together with sufficient descent, this gives
\begin{equation*}
    \Psi(x_k,d_k)
    \leq
    \kappa\Psi(x_k,v_k)\leq
    -\kappa\|v_k\|^2\leq
    -\kappa\gamma^2,
    \qquad k\geq k_0.
\end{equation*}
Consequently,
\begin{equation*}
    \Psi(x_k,d_k)^2
    \geq
    \kappa^2\gamma^4
    \qquad
    \text{for every }k\geq k_0.
\end{equation*}
Using \eqref{eq:general-direction-divergence}, we obtain
\begin{equation*}
\begin{aligned}
    \sum_{k=k_0}^{\infty}
    \frac{\Psi(x_k,d_k)^2}
    {\|d_k\|\bigl(2M+L\|d_k\|\bigr)}\geq
    \kappa^2\gamma^4
    \sum_{k=k_0}^{\infty}
    \frac{1}{
        \|d_k\|
        \bigl(2M+L\|d_k\|\bigr)
    }
    =
    \infty.
\end{aligned}
\end{equation*}
This contradicts the robust Zoutendijk estimate \eqref{eq:robust-zoutendijk-series}. Hence $\liminf_{k\to\infty}\|v(x_k)\|=0$.
\end{proof}

If the affine-gap model satisfies the stronger Lipschitz condition, we obtain the usual form of the convergence result.

\begin{theorem}
\label{thm:classical-form-RNLCG-convergence}
Suppose that Assumptions~\ref{ass:scenario-C1},
\ref{ass:section3-regularity}, and
\ref{ass:section3-lower-bound} hold. Let $\{x_k\}$ be an infinite sequence generated by the robust NLCG algorithm. Assume that:

\begin{enumerate}[ref=(\roman*)]
    \item[(i)]\refstepcounter{enumi}\label{item:thm:classical-form-RNLCG-convergence:i} the directions satisfy robust sufficient descent with
    some fixed constant $\kappa>0$;

    \item[(ii)]\refstepcounter{enumi}\label{item:thm:classical-form-RNLCG-convergence:ii} every $\alpha_{k}$ satisfies the robust standard Wolfe
    conditions with fixed parameters $0<\rho<\sigma<1$;

    \item[(iii)]\refstepcounter{enumi}\label{item:thm:classical-form-RNLCG-convergence:iii} the stronger model regularity condition
    \eqref{eq:model-Lipschitz-strong} holds with a constant
    $L_{\Psi}>0$ independent of $k$;

    \item[(iv)]\refstepcounter{enumi}\label{item:thm:classical-form-RNLCG-convergence:iv}
    $
        \sum_{k=0}^{\infty}
        \frac{1}{\|d_k\|^2}
        =
        \infty.
   $
\end{enumerate}
Then
\begin{equation*}
    \liminf_{k\to\infty}\|v(x_k)\|=0.
\end{equation*}
\end{theorem}

\begin{proof}
Suppose, to the contrary, that there are $\gamma>0$ and $k_0\in\mathbb{N}$ such that
$
    \|v_k\|\geq\gamma
    ~
    \text{for every }k\geq k_0.
$
As in Theorem~\ref{thm:general-RNLCG-convergence}, sufficient descent implies
$
    \Psi(x_k,d_k)^2
    \geq
    \kappa^2\gamma^4
   ~
    \text{for every }k\geq k_0.
$
Therefore,
\begin{equation*}
    \sum_{k=k_0}^{\infty}
    \frac{\Psi(x_k,d_k)^2}{\|d_k\|^2}
    \geq
    \kappa^2\gamma^4
    \sum_{k=k_0}^{\infty}
    \frac{1}{\|d_k\|^2}
    =
    \infty.
\end{equation*}
This contradicts the classical-form Zoutendijk estimate \eqref{eq:classical-zoutendijk-series}. Therefore, $$\liminf_{k\to\infty}\|v(x_k)\|=0.$$
\end{proof}

A simpler condition is available when the search directions are uniformly bounded.

\begin{corollary}
\label{cor:bounded-directions-convergence}
Suppose that all the hypotheses of
Theorem~\ref{thm:general-RNLCG-convergence} hold except possibly
condition~\ref{item:thm:general-RNLCG-convergence:iii}. If
$\sup_{k\geq0}\|d_k\|<\infty,$
then condition \eqref{eq:general-direction-divergence} holds.
Consequently,
\begin{equation*}
    \liminf_{k\to\infty}\|v(x_k)\|=0.
\end{equation*}
\end{corollary}

\begin{proof}
Choose $D>0$ such that
$
    \|d_k\|\leq D
    ~\text{for every }k.
$
Sufficient descent implies $\Psi(x_k,d_k)<0$, so $d_k\neq0$.
Moreover,
\begin{equation*}
    \|d_k\|
    \bigl(2M+L\|d_k\|\bigr)
    \leq
    D(2M+LD).
\end{equation*}
Therefore,
\begin{equation*}
    \frac{1}{
        \|d_k\|
        \bigl(2M+L\|d_k\|\bigr)
    }
    \geq
    \frac{1}{D(2M+LD)}
    >
    0.
\end{equation*}
Hence the series in \eqref{eq:general-direction-divergence} diverges. The result follows from Theorem~\ref{thm:general-RNLCG-convergence}.
\end{proof}

We can also bound the search directions by restricting the conjugate gradient parameters.

\begin{corollary}
\label{cor:bounded-beta-directions}
Suppose that all the hypotheses of
Theorem~\ref{thm:general-RNLCG-convergence} hold except possibly
condition~\ref{item:thm:general-RNLCG-convergence:iii}. Assume that the restricted parameters
satisfy
\begin{equation}
\label{eq:beta-uniform-cap}
    0\leq\beta_{k}\leq\bar\beta<1
    \qquad
    \text{for every }k\geq1.
\end{equation}
Then
\begin{equation*}
    \|d_k\|
    \leq
    \frac{M}{1-\bar\beta}
    \qquad
    \text{for every }k\geq0.
\end{equation*}
Consequently,
\begin{equation*}
    \liminf_{k\to\infty}\|v(x_k)\|=0.
\end{equation*}
\end{corollary}

\begin{proof}
By the robust Armijo condition and sufficient descent,
\begin{equation*}
    \max_{\xi\in\mathcal U}H_j(x_{k+1},\xi)
    <
    \max_{\xi\in\mathcal U}H_j(x_k,\xi)
    \qquad (j\in[m]).
\end{equation*}
Thus, $x_k\in\mathcal{L}_0\subset\mathcal N$ for all $k$. The optimality condition for the robust steepest-descent subproblem and the gradient bound in \eqref{eq:A1-bounded} give
$ 
    \|v_k\|\leq M~
    \text{for every }k.
$
For $k\geq1$, the direction recurrence and
\eqref{eq:beta-uniform-cap} give
\begin{equation*}
\begin{aligned}
    \|d_k\|
    =
    \|v_k+\beta_{k}d_{k-1}\|\leq
    \|v_k\|+\beta_{k}\|d_{k-1}\|\leq
    M+\bar\beta\|d_{k-1}\|.
\end{aligned}
\end{equation*}
Since
$\|d_0\|=\|v_0\|\leq M,$
induction yields
\begin{equation*}
\begin{aligned}
    \|d_k\|
    \leq
    M\sum_{\ell=0}^{k}\bar\beta^\ell\leq
    \frac{M}{1-\bar\beta}.
\end{aligned}
\end{equation*}
Therefore, the search directions are uniformly bounded. Applying Corollary~\ref{cor:bounded-directions-convergence} proves the result.
\end{proof}

We next use compactness of the robust level set to obtain a robust critical accumulation point.

\begin{corollary}
\label{cor:critical-accumulation-RNLCG}
Suppose that the hypotheses of Theorem~\ref{thm:general-RNLCG-convergence} hold and the robust level set $\mathcal{L}_0$ is compact. Then the generated sequence has at least one robust critical accumulation point.
\end{corollary}

\begin{proof}
By Theorem~\ref{thm:general-RNLCG-convergence}, there exists a subsequence $\{x_{k_\ell}\}$ such that $\|v(x_{k_\ell})\|\to0$. The robust Armijo condition ensures that $x_k\in\mathcal{L}_0$ for all $k$. By compactness, a further subsequence converges to some $\bar{x}\in\mathcal{L}_0$. Since $v$ is continuous, we obtain $v(\bar{x})=\lim_{\ell\to\infty}v(x_{k_\ell})=0$. Hence, by Theorem~\ref{thm:v-theta-properties}, $\bar{x}$ is robust critical.
\end{proof}

The same convergence results hold when strong Wolfe steps are used.

\begin{remark}
\label{rem:RNLCG-strong-Wolfe}
Every robust strong Wolfe step also satisfies the robust standard Wolfe conditions by Remark~\ref{rem:strong-implies-standard}. Hence all convergence results in this section remain valid under the robust strong Wolfe conditions.
\end{remark}

We end with a reminder of why the usual deterministic strong Wolfe argument does not carry over directly.

\begin{remark}
\label{rem:no-verbatim-strong-Wolfe-proof}
When $p=1$, all objective-gap terms vanish and
$$
    \Psi(x,d)
    =
    \Gamma(x,d)
    =
    \max_{j\in[m]}
    \left\langle
        \nabla_xH_j(x,\xi_1),d
    \right\rangle.
$$
In that case, $\Psi(x,\cdot)$ is a support function and therefore
satisfies
\begin{equation*}
    \Psi(x,a+\beta b)
    \leq
    \Psi(x,a)+\beta\Psi(x,b),
    \qquad
    \beta\geq0.
\end{equation*}
This property is used in the convergence analysis for smooth deterministic vector optimization.

When $p>1$, the objective-gap terms generally prevent $\Psi(x,\cdot)$ from being positively homogeneous. Thus, non-negativity of $\beta_k$, descent, and the strong Wolfe conditions alone do not establish global convergence in the present framework. We instead use the bound \eqref{eq:beta-sufficient-range}, or the restart test \eqref{eq:algorithm-descent-test}, to ensure robust sufficient descent.
\end{remark}

The results above provide a general convergence framework without fixing the raw conjugate gradient formula. In the next section, we apply it to the robust Fletcher--Reeves, conjugate-descent, Dai--Yuan, Polak--Ribi\`ere--Polyak, and Hestenes--Stiefel methods.

\section{Convergence Analysis }
\label{sec:specific-beta-umop}

We now study robust versions of the Fletcher--Reeves (FR), conjugate-descent (CD), Dai--Yuan (DY), modified Dai--Yuan (mDY), Polak--Ribi\`ere--Polyak (PRP), and Hestenes--Stiefel (HS) parameters for problem \eqref{eq:RMOP-section2}. We use the robust steepest-descent direction $v(x)$, the affine-gap model $\Psi$, and the homogeneous support function $\Gamma$ introduced in Sections~\ref{sec:preliminaries}--\ref{sec:general-ncg}.

For $k\geq0$ and $\xi\in\mathcal U$, write
\begin{equation*}
    \psi_k(d;\xi)
    :=\psi(x_k,d;\xi)
    =
    \max_{j\in[m]}
    \left\{
        H_j(x_k,\xi)
        -\max_{\zeta\in\mathcal U}H_j(x_k,\zeta)
        +\left\langle\nabla_xH_j(x_k,\xi),d\right\rangle
    \right\}.
\end{equation*}
Then
\begin{equation}
\notag
    \Psi(x_k,d)=\max_{\xi\in\mathcal U}\psi_k(d;\xi).
\end{equation}
All maxima below are taken over the fixed uncertainty set $\mathcal U$. Thus, the algorithmic quantities $\beta_k$ and $v_k$ do not require an additional uncertainty index.
Unlike the model used in smooth vector optimization, $\Psi(x,\cdot)$ contains the objective gaps $H_j(x,\xi)-F_j(x)$ and is generally not positively homogeneous when $p>1$. Hence, the usual conjugate-gradient update need not preserve robust descent. We use the parameter restriction from Subsection~\ref{subsec:beta-restriction} for each method.

By Theorem~\ref{thm:v-theta-properties}, the method stops at a robust critical point whenever $v(x_k)=0$. At each non-terminal iteration, write $v_k:=v(x_k)\neq0$. Fix $\mu\in[0,1)$ and set $\kappa:=1-\mu\in(0,1]$. The parameter restriction gives
\begin{equation}
\label{eq:SD-section5}
\begin{aligned}
    \Psi(x_k,d_k)
    =\max_{\xi\in\mathcal U}\psi_k(d_k;\xi)\leq
    \kappa\max_{\xi\in\mathcal U}\psi_k(v_k;\xi)
    =\kappa\Psi(x_k,v_k)<0.
\end{aligned}
\end{equation}

For the PRP and HS convergence analysis, we also assume that the robust level set is bounded.

\begin{assumption}
\label{ass:bounded-level-section5}
The robust level set
$
    \mathcal{L}_0
    :=
    \left\{
        x\in\mathbb{R}^{n}:
        F(x)\preceq F(x_0)
    \right\}
$
is bounded.
\end{assumption}

Under Assumption~\ref{ass:scenario-C1}, each $F_j$ is continuous, so $\mathcal L_0$ is closed. The boundedness assumption therefore makes $\mathcal L_0$ compact. Moreover, the robust Armijo condition and $\Psi(x_k,d_k)<0$ imply $F(x_{k+1})\prec F(x_k)$, so all iterates remain in $\mathcal L_0$.

\subsection{Notations and Basic Estimates}
\label{subsec:common-specific-beta}

At each non-terminal iteration, let
\begin{align*}
    a_k
    &:=-\Psi(x_k,v_k)
      =-\max_{\xi\in\mathcal U}\psi_k(v_k;\xi)>0,
    \\
    b_k
    &:=-\Psi(x_k,d_k)
      =-\max_{\xi\in\mathcal U}\psi_k(d_k;\xi)>0.
    \end{align*}
For $k\geq1$, define the curvature difference
\begin{equation*}
\begin{aligned}
    \Delta_{k}
    :=
    \Psi(x_k,d_{k-1})
    -
    \Psi(x_{k-1},d_{k-1})=
    \max_{\xi\in\mathcal U}\psi_k(d_{k-1};\xi)
    -\max_{\xi\in\mathcal U}\psi_{k-1}(d_{k-1};\xi),
\end{aligned}
\end{equation*}
and the PRP numerator by
\begin{equation*}
\begin{aligned}
    N_{k}
    :=
    -\Psi(x_k,v_k)
    +
    \Psi(x_{k-1},v_k)=
    -\max_{\xi\in\mathcal U}\psi_k(v_k;\xi)
    +\max_{\xi\in\mathcal U}\psi_{k-1}(v_k;\xi).
\end{aligned}
\end{equation*}
Both are scalar quantities computed from the robust model.

The following lemma provides estimates used throughout this section.

\begin{lemma}
\label{lem:common-bounds-section5}
Suppose that Assumptions~\ref{ass:scenario-C1} and
\ref{ass:section3-regularity} hold. Assume that the generated
directions satisfy \eqref{eq:SD-section5} and that the step from
$x_{k-1}$ to $x_k$ satisfies the robust standard Wolfe conditions
with parameters $0<\rho<\sigma<1$. Then
\begin{align}
    \|v_k\|^2
    &\leq
    a_{k}
    \leq
    M\|v_k\|
    \leq
    M^2,
    \label{eq:a-bounds-section5}\\
    b_{k}
    &\geq
    \kappa a_{k},
    \label{eq:b-lower-section5}\\
    \Delta_{k}
    &\geq
    (1-\sigma)b_{k-1}
    \geq
    (1-\sigma)\kappa a_{k-1}
    >
    0.
    \label{eq:Delta-lower-section5}
\end{align}
Moreover, if
$s_{k-1}:=x_k-x_{k-1},$
then
\begin{equation}
\label{eq:N-Lipschitz-section5}
    |N_{k}|
    \leq
    \bigl(2M+L\|v_k\|\bigr)\|s_{k-1}\|
    \leq
    (2M+LM)\|s_{k-1}\|.
\end{equation}
\end{lemma}

\begin{proof}
By the robust Armijo condition, $x_{k-1},x_k\in\mathcal L_0\subset\mathcal N$, so the gradient bounds in Assumption~\ref{ass:section3-regularity} apply.
Theorem~\ref{thm:v-theta-properties} gives $a_k=-\Psi(x_k,v_k)\geq\|v_k\|^2$.
Choose $j\in[m]$ and $\xi\in\mathcal U_j(x_k)$. Then
$\delta_j(x_k,\xi)=0$. By the definition of $\Psi$,
\begin{equation*}
\begin{aligned}
    \Psi(x_k,v_k)
    &\geq
    \left\langle
        \nabla_xH_j(x_k,\xi),v_k
    \right\rangle&\geq
    -\|\nabla_xH_j(x_k,\xi)\|\,\|v_k\|\geq
    -M\|v_k\|.
\end{aligned}
\end{equation*}
Consequently,
\begin{equation*}
    a_{k}=-\Psi(x_k,v_k)\leq M\|v_k\|.
\end{equation*}
Combining the two estimates gives
\begin{equation*}
    \|v_k\|^2
    \leq
    a_{k}
    \leq
    M\|v_k\|.
\end{equation*}
Since $v_k\neq0$, division by $\|v_k\|$ gives
$\|v_k\|\leq M.$
Therefore,
$a_{k}\leq M\|v_k\|\leq M^2,$
which proves \eqref{eq:a-bounds-section5}.
Next, sufficient descent gives
$
    -\Psi(x_k,d_k)
    \geq
    -\kappa\Psi(x_k,v_k).
$
By the definitions of $a_k$ and $b_k$,
$
    b_{k}\geq\kappa a_{k},
$
which proves \eqref{eq:b-lower-section5}.
The robust standard Wolfe curvature condition for the step from
$x_{k-1}$ to $x_k$ is
\begin{equation*}
    \Psi(x_k,d_{k-1})
    \geq
    \sigma\Psi(x_{k-1},d_{k-1}).
\end{equation*}
Therefore,
\begin{equation*}
\begin{aligned}
    \Delta_{k}
    =
    \Psi(x_k,d_{k-1})
    -
    \Psi(x_{k-1},d_{k-1})\geq
    (\sigma-1)\Psi(x_{k-1},d_{k-1})=
    (1-\sigma)b_{k-1}\geq
    (1-\sigma)\kappa a_{k-1}>0.
\end{aligned}
\end{equation*}
This proves \eqref{eq:Delta-lower-section5}.
Finally,
$
    N_{k}
    =
    \Psi(x_{k-1},v_k)-\Psi(x_k,v_k).
$
Applying Lemma~\ref{lem:Psi-Lipschitz} with
$x=x_k$, $y=x_{k-1}$, and $d=v_k$, we obtain
\begin{equation*}
\begin{aligned}
    |N_{k}|
    &\leq
    \bigl(2M+L\|v_k\|\bigr)
    \|x_k-x_{k-1}\|=
    \bigl(2M+L\|v_k\|\bigr)
    \|s_{k-1}\|.
\end{aligned}
\end{equation*}
Since $\|v_k\|\leq M$,
\begin{equation*}
    |N_{k}|
    \leq
    (2M+LM)\|s_{k-1}\|.
\end{equation*}
This proves \eqref{eq:N-Lipschitz-section5}.
\end{proof}

For a finite raw scalar $t\in\mathbb{R}$ and an optional cap
$\bar\beta\in(0,\infty]$, define the admissible projection
\begin{equation}
\label{eq:Pk-section5}
    \mathcal{P}_{k}(t;\bar\beta)
    :=
    \min
    \left\{
        \max\{0,t\},
        \beta_{k}^{\mathrm{adm}},
        \bar\beta
    \right\},
\end{equation}
where $\beta_{k}^{\mathrm{adm}}$ is defined in
\eqref{eq:beta-upper-adm}. When an upper bound equals $+\infty$, that
bound is omitted from the minimum.
We first record how this projection controls the search direction.

\begin{proposition}
\label{prop:Pk-section5}
Suppose that $k\geq1$ and $v_k\neq0$. For every finite raw
parameter $t$, the choice
$\beta_{k}:=\mathcal{P}_{k}(t;\bar\beta)$
satisfies
\begin{equation*}
    \beta_{k}\geq0
    \qquad\text{and}\qquad
    \Psi(x_k,d_k)
    \leq
    \kappa\Psi(x_k,v_k)
    <
    0.
\end{equation*}
If $t\geq0$, then
$0\leq\beta_{k}\leq t.$
If the final numerical descent test causes a restart, replacing
$\beta_{k}$ by zero preserves all these conclusions.
\end{proposition}

\begin{proof}
Every quantity in the minimum defining
$\mathcal{P}_{k}(t;\bar\beta)$ is non-negative. Thus,
$\beta_{k}\geq0.$
Moreover,
$0\leq\beta_{k}\leq\beta_{k}^{\mathrm{adm}}.$
Lemma~\ref{lem:beta-descent-bound} therefore gives
$\Psi(x_k,d_k) \leq \kappa\Psi(x_k,v_k) < 0.$
If $t\geq0$, then $\max\{0,t\}=t$, and hence the minimum in
\eqref{eq:Pk-section5} satisfies
$0\leq\beta_{k}\leq t.$
After a restart,
$\beta_{k}=0,d_k=v_k.$
Since $\Psi(x_k,v_k)<0$ and $0<\kappa\leq1$,
\begin{equation*}
    \Psi(x_k,v_k)
    \leq
    \kappa\Psi(x_k,v_k)
    <
    0.
\end{equation*}
Thus, the restarted direction also satisfies sufficient descent. If
$t\geq0$, the inequality $0=\beta_{k}\leq t$ is preserved.
\end{proof}

The next theorem gives a common convergence condition for the FR, CD, and DY-type updates~\cite[cf.~Theorem~5.1]{LucambioPrudente2018}.

\begin{theorem}
\label{thm:FR-domination-section5}
Suppose that Assumptions~\ref{ass:scenario-C1},
\ref{ass:section3-regularity}, and
\ref{ass:section3-lower-bound} hold. Let $\{x_k\}$ be an infinite
sequence generated by the robust NLCG algorithm. Assume that:

\begin{enumerate}[ref=(\roman*)]
    \item[(i)]\refstepcounter{enumi}\label{item:thm:FR-domination-section5:i} every step satisfies the robust standard Wolfe conditions
    with fixed parameters $0<\rho<\sigma<1$;

    \item[(ii)]\refstepcounter{enumi}\label{item:thm:FR-domination-section5:ii} the directions satisfy
    \eqref{eq:SD-section5};

    \item[(iii)]\refstepcounter{enumi}\label{item:thm:FR-domination-section5:iii} there exists a constant $\delta\in[0,1)$ such that
    \begin{equation}
    \label{eq:FR-domination-section5}
        0\leq\beta_{k}
        \leq
        \delta\frac{a_{k}}{a_{k-1}}
        \qquad
        \text{for every }k\geq1.
    \end{equation}
\end{enumerate}
Then
\begin{equation*}
    \liminf_{k\to\infty}\|v_k\|=0.
\end{equation*}
\end{theorem}

\begin{proof}
Suppose, for contradiction, that
$\liminf_{k\to\infty}\|v_k\|>0.$
Then there exist $\gamma>0$ and $k_0\in\mathbb{N}$ such that
\begin{equation*}
    \|v_k\|\geq\gamma
    \qquad
    \text{for every }k\geq k_0.
\end{equation*}
Define
\begin{equation*}
    r_k:=\frac{\|d_k\|}{a_{k}}.
\end{equation*}
This is well defined because $a_k>0$. Using
$d_k=v_k+\beta_{k}d_{k-1}$,
\eqref{eq:FR-domination-section5}, and
$a_{k}\geq\|v_k\|^2$, we obtain, for $k\geq k_0+1$,
\begin{equation*}
\begin{aligned}
    r_k
    \leq
    \frac{\|v_k\|}{a_{k}}
    +
    \frac{\beta_{k}\|d_{k-1}\|}{a_{k}}\leq
    \frac{1}{\|v_k\|}
    +
    \delta\frac{\|d_{k-1}\|}{a_{k-1}}\leq
    \frac{1}{\gamma}
    +
    \delta r_{k-1}.
\end{aligned}
\end{equation*}
Repeated application of this inequality gives
\begin{equation*}
\begin{aligned}
    r_k
    \leq
    \delta^{k-k_0}r_{k_0}
    +
    \frac{1}{\gamma}
    \sum_{\ell=0}^{k-k_0-1}\delta^\ell\leq
    r_{k_0}
    +
    \frac{1}{\gamma(1-\delta)}.
\end{aligned}
\end{equation*}
Thus, $\{r_k\}_{k\geq k_0}$ is bounded.
Lemma~\ref{lem:common-bounds-section5} gives $a_{k}\leq M^2$.
Therefore,
$\|d_k\|=a_{k}r_k$
is bounded for $k\geq k_0$. Since the initial collection
$\{d_0,\ldots,d_{k_0-1}\}$ is finite, there exists $D>0$ such that
$
    \|d_k\|\leq D
    ~
    \text{for every }k\geq0.
$
Also, \eqref{eq:b-lower-section5} and
$a_{k}\geq\|v_k\|^2$ give, for $k\geq k_0$,
\begin{equation*}
    |\Psi(x_k,d_k)|
    =
    b_{k}
    \geq
    \kappa a_{k}
    \geq
    \kappa\gamma^2.
\end{equation*}
Consequently,
\begin{equation*}
\begin{aligned}
    \frac{\Psi(x_k,d_k)^2}
    {\|d_k\|\bigl(2M+L\|d_k\|\bigr)}
    &\geq
    \frac{\kappa^2\gamma^4}
    {D(2M+LD)}
    >
    0
\end{aligned}
\end{equation*}
for every $k\geq k_0$. Therefore,
\begin{equation*}
    \sum_{k=0}^{\infty}
    \frac{\Psi(x_k,d_k)^2}
    {\|d_k\|\bigl(2M+L\|d_k\|\bigr)}
    =
    \infty.
\end{equation*}
This contradicts the robust Zoutendijk condition
\eqref{eq:robust-zoutendijk-series}. Hence
$\liminf_{k\to\infty}\|v_k\|=0.$
\end{proof}

A uniform upper bound on $\beta_k$ gives another direct convergence result.

\begin{theorem}
\label{thm:uniform-cap-section5}
Suppose that Assumptions~\ref{ass:scenario-C1},
\ref{ass:section3-regularity}, and
\ref{ass:section3-lower-bound} hold. Let $\{x_k\}$ be an infinite
sequence generated by the robust NLCG algorithm, and suppose that every
step satisfies the robust standard Wolfe conditions with fixed parameters
$0<\rho<\sigma<1$. Let $t_{k}\in\mathbb{R}$ be any finite,
well-defined raw parameter for $k\geq1$, and choose
\begin{equation*}
    \beta_{k}
    :=
    \mathcal{P}_{k}(t_{k};\bar\beta),
    \qquad
    0<\bar\beta<1.
\end{equation*}
Then
\begin{equation*}
    \liminf_{k\to\infty}\|v_k\|=0.
\end{equation*}
\end{theorem}

\begin{proof}
By Proposition~\ref{prop:Pk-section5},
\begin{equation*}
    \Psi(x_k,d_k)
    \leq
    \kappa\Psi(x_k,v_k)
    <
    0
    \qquad
    \text{for every }k\geq1.
\end{equation*}
For $k=0$, $d_0=v_0$, and therefore
\begin{equation*}
    \Psi(x_0,d_0)
    =
    \Psi(x_0,v_0)
    \leq
    \kappa\Psi(x_0,v_0)
    <
    0.
\end{equation*}
Thus, all directions satisfy robust sufficient descent.
The projection also gives
$0\leq\beta_{k}\leq\bar\beta<1.$
By Lemma~\ref{lem:common-bounds-section5},
$\|v_k\|\leq M.$
Using the direction recurrence, we obtain
\begin{equation*}
\begin{aligned}
    \|d_k\|
    \leq
    \|v_k\|+\beta_{k}\|d_{k-1}\|\leq
    M+\bar\beta\|d_{k-1}\|.
\end{aligned}
\end{equation*}
Since $\|d_0\|=\|v_0\|\leq M$, induction gives
\begin{equation*}
\begin{aligned}
    \|d_k\|
    \leq
    M\sum_{\ell=0}^{k}\bar\beta^\ell\leq
    \frac{M}{1-\bar\beta}.
\end{aligned}
\end{equation*}
Hence the directions are uniformly bounded. By
Corollary~\ref{cor:bounded-directions-convergence},
$\liminf_{k\to\infty}\|v_k\|=0.$
\end{proof}

\subsection{Fletcher--Reeves Parameter}
\label{subsec:FR-UMOP}

For $k\geq1$, define the robust Fletcher--Reeves raw parameter by
\begin{equation}
\label{eq:FR-raw-section5}
    \widehat\beta_{k}^{\mathrm{FR}}
    :=
    \frac{\Psi(x_k,v_k)}
    {\Psi(x_{k-1},v_{k-1})}
    =
    \frac{
        \max_{\xi\in\mathcal U}\psi_k(v_k;\xi)
    }{
        \max_{\xi\in\mathcal U}\psi_{k-1}(v_{k-1};\xi)
    }
    =
    \frac{a_{k}}{a_{k-1}}.
\end{equation}
At every non-terminal iteration,
$
    \Psi(x_k,v_k)<0
    ~\text{and}~
    \Psi(x_{k-1},v_{k-1})<0.
$
Therefore, the denominator in \eqref{eq:FR-raw-section5} is non-zero and
$\widehat\beta_{k}^{\mathrm{FR}}>0.$
The following theorem establishes convergence for the damped FR update~\cite[cf.~Theorem~5.1]{LucambioPrudente2018}.

\begin{theorem}
\label{thm:FR-section5}
Suppose that Assumptions~\ref{ass:scenario-C1},
\ref{ass:section3-regularity}, and
\ref{ass:section3-lower-bound} hold. Let $\{x_k\}$ be an infinite
sequence generated by the robust NLCG algorithm, and suppose that every
step satisfies the robust standard Wolfe conditions with fixed parameters
$0<\rho<\sigma<1$.
Let $\delta\in[0,1)$, and, for every $k\geq1$, choose
\begin{equation*}
    \beta_{k}
    :=
    \mathcal{P}_{k}
    \bigl(
        \delta\widehat\beta_{k}^{\mathrm{FR}};
        +\infty
    \bigr).
\end{equation*}
Then the directions satisfy the robust sufficient-descent condition
\eqref{eq:SD-section5}, and
\begin{equation*}
    \liminf_{k\to\infty}\|v_k\|=0.
\end{equation*}
\end{theorem}

\begin{proof}
For $k\geq1$, Proposition~\ref{prop:Pk-section5} gives
$\Psi(x_k,d_k) \leq \kappa\Psi(x_k,v_k) < 0.$
For $k=0$, $d_0=v_0$, and therefore
\begin{equation*}
    \Psi(x_0,d_0)
    =
    \Psi(x_0,v_0)
    \leq
    \kappa\Psi(x_0,v_0)
    <
    0,
\end{equation*}
because $0<\kappa\leq1$. Thus, all directions satisfy
\eqref{eq:SD-section5}.
Since $\widehat\beta_{k}^{\mathrm{FR}}>0$,
Proposition~\ref{prop:Pk-section5} also gives
\begin{equation*}
\begin{aligned}
    0
    \leq
    \beta_{k}
    &\leq
    \delta\widehat\beta_{k}^{\mathrm{FR}}=
    \delta\frac{a_{k}}{a_{k-1}}.
\end{aligned}
\end{equation*}
Hence the fractional FR domination condition
\eqref{eq:FR-domination-section5} holds. The result follows from
Theorem~\ref{thm:FR-domination-section5}.
\end{proof}

The undamped raw FR parameter can also be used when a uniform cap is imposed.

\begin{corollary}
\label{cor:FR-cap-section5}
Suppose that Assumptions~\ref{ass:scenario-C1},
\ref{ass:section3-regularity}, and
\ref{ass:section3-lower-bound} hold. Let $\{x_k\}$ be an infinite
sequence generated by the robust NLCG algorithm, and suppose that every
step satisfies the robust standard Wolfe conditions with fixed parameters
$0<\rho<\sigma<1$.
If
\begin{equation*}
    \beta_{k}
    :=
    \mathcal{P}_{k}
    \bigl(
        \widehat\beta_{k}^{\mathrm{FR}};
        \bar\beta
    \bigr),
    \qquad
    0<\bar\beta<1,
\end{equation*}
then
$
    \liminf_{k\to\infty}\|v_k\|=0.
$
\end{corollary}

\begin{proof}
The raw FR parameter is positive and finite at every non-terminal iteration. Thus, Theorem~\ref{thm:uniform-cap-section5} applies with $t_k=\widehat\beta_k^{\mathrm{FR}}$.
\end{proof}

\subsection{Conjugate-Descent Parameter}
\label{subsec:CD-UMOP}

For $k\geq1$, define the robust conjugate-descent raw parameter by
\begin{equation}
\label{eq:CD-raw-section5}
    \widehat\beta_{k}^{\mathrm{CD}}
    :=
    \frac{\Psi(x_k,v_k)}
    {\Psi(x_{k-1},d_{k-1})}
    =
    \frac{
        \max_{\xi\in\mathcal U}\psi_k(v_k;\xi)
    }{
        \max_{\xi\in\mathcal U}\psi_{k-1}(d_{k-1};\xi)
    }
    =
    \frac{a_{k}}{b_{k-1}}.
\end{equation}
Since
\begin{equation*}
    \Psi(x_k,v_k)<0
    \qquad\text{and}\qquad
    \Psi(x_{k-1},d_{k-1})<0,
\end{equation*}
the denominator is non-zero and
$\widehat\beta_{k}^{\mathrm{CD}}>0.$
The next lemma compares CD with FR.

\begin{lemma}
\label{lem:CD-FR-section5}
Suppose that the previous direction satisfies
\eqref{eq:SD-section5}. Then, for every $k\geq1$,
\begin{equation*}
    0
    <
    \widehat\beta_{k}^{\mathrm{CD}}
    \leq
    \frac{1}{\kappa}
    \widehat\beta_{k}^{\mathrm{FR}}.
\end{equation*}
\end{lemma}

\begin{proof}
Applying \eqref{eq:b-lower-section5} at iteration $k-1$ gives
$b_{k-1} \geq \kappa a_{k-1} > 0.$
Therefore,
\begin{equation*}
\begin{aligned}
    \widehat\beta_{k}^{\mathrm{CD}}
    =
    \frac{a_{k}}{b_{k-1}}\leq
    \frac{a_{k}}{\kappa a_{k-1}}=
    \frac{1}{\kappa}
    \widehat\beta_{k}^{\mathrm{FR}}.
\end{aligned}
\end{equation*}
The strict positivity follows from $a_{k}>0$ and $b_{k-1}>0$.
\end{proof}

We can now prove convergence for the damped CD update~\cite[cf.~Theorem~5.4]{LucambioPrudente2018}.

\begin{theorem}
\label{thm:CD-section5}
Suppose that Assumptions~\ref{ass:scenario-C1},
\ref{ass:section3-regularity}, and
\ref{ass:section3-lower-bound} hold. Let $\{x_k\}$ be an infinite
sequence generated by the robust NLCG algorithm, and suppose that every
step satisfies the robust standard Wolfe conditions with fixed parameters
$0<\rho<\sigma<1$.
Let
\begin{equation}
\label{eq:eta-CD-range-section5}
    0\leq\eta<\kappa,
\end{equation}
and choose
\begin{equation}
\label{eq:CD-choice-section5}
    \beta_{k}
    :=
    \mathcal{P}_{k}
    \bigl(
        \eta\widehat\beta_{k}^{\mathrm{CD}};
        +\infty
    \bigr),
    \qquad
    k\geq1.
\end{equation}
Then the directions satisfy the robust sufficient-descent condition, and
\begin{equation*}
    \liminf_{k\to\infty}\|v_k\|=0.
\end{equation*}
\end{theorem}

\begin{proof}
For $k\geq1$, Proposition~\ref{prop:Pk-section5} gives
\eqref{eq:SD-section5}. The initial direction $d_0=v_0$ also satisfies
this condition because
$\Psi(x_0,v_0) \leq \kappa\Psi(x_0,v_0) < 0.$
Thus, all generated directions satisfy robust sufficient descent.
Since $\widehat\beta_{k}^{\mathrm{CD}}>0$,
Proposition~\ref{prop:Pk-section5} and
Lemma~\ref{lem:CD-FR-section5} give
\begin{equation*}
\begin{aligned}
    0
    \leq
    \beta_{k}
    \leq
    \eta\widehat\beta_{k}^{\mathrm{CD}}\leq
    \frac{\eta}{\kappa}
    \widehat\beta_{k}^{\mathrm{FR}}=
    \frac{\eta}{\kappa}
    \frac{a_{k}}{a_{k-1}}.
\end{aligned}
\end{equation*}
Set
$\delta:=\frac{\eta}{\kappa}.$
Condition \eqref{eq:eta-CD-range-section5} implies
$0\leq\delta<1.$
Therefore, the fractional FR domination condition
\eqref{eq:FR-domination-section5} holds. Applying
Theorem~\ref{thm:FR-domination-section5} proves
$\liminf_{k\to\infty}\|v_k\|=0.$
\end{proof}

The undamped raw CD parameter is covered by the following capped variant.

\begin{corollary}
\label{cor:CD-cap-section5}
Suppose that Assumptions~\ref{ass:scenario-C1},
\ref{ass:section3-regularity}, and
\ref{ass:section3-lower-bound} hold. Let $\{x_k\}$ be an infinite
sequence generated by the robust NLCG algorithm, and suppose that every
step satisfies the robust standard Wolfe conditions with fixed parameters
$0<\rho<\sigma<1$.
If
\begin{equation*}
    \beta_{k}
    :=
    \mathcal{P}_{k}
    \bigl(
        \widehat\beta_{k}^{\mathrm{CD}};
        \bar\beta
    \bigr),
    \qquad
    0<\bar\beta<1,
\end{equation*}
then
\begin{equation*}
    \liminf_{k\to\infty}\|v_k\|=0.
\end{equation*}
\end{corollary}

\begin{proof}
The raw CD parameter is positive and well defined at every non-terminal iteration. Apply Theorem~\ref{thm:uniform-cap-section5} with $t_k=\widehat\beta_k^{\mathrm{CD}}$.
\end{proof}

The restriction on $\beta_k$ is important in the uncertain setting.

\begin{remark}
\label{rem:CD-restriction-section5}
In smooth vector optimization, the directional model is sub-linear, and this property helps establish descent for the CD update under a suitable strong Wolfe condition.
Here, $\Psi(x,\cdot)$ contains objective-gap terms and is generally not sub-linear. The usual deterministic argument therefore does not apply directly. The projection in \eqref{eq:CD-choice-section5} uses $\Gamma$ to ensure sufficient descent.
\end{remark}

\subsection{Dai--Yuan and Modified Dai--Yuan Parameters}
\label{subsec:DY-UMOP}

The formulas below are defined for $k\geq1$. As before, $d_0=v_0$ satisfies the sufficient-descent condition.
The robust Dai--Yuan raw parameter is defined by
\begin{equation}
\label{eq:DY-raw-section5}
    \widehat\beta_{k}^{\mathrm{DY}}
    :=
    \frac{-\Psi(x_k,v_k)}
    {\Psi(x_k,d_{k-1})-\Psi(x_{k-1},d_{k-1})}
    =
    \frac{
        -\max_{\xi\in\mathcal U}\psi_k(v_k;\xi)
    }{
        \max_{\xi\in\mathcal U}\psi_k(d_{k-1};\xi)
        -\max_{\xi\in\mathcal U}\psi_{k-1}(d_{k-1};\xi)
    }
    =
    \frac{a_{k}}{\Delta_{k}}.
\end{equation}
The next lemma shows that the denominator is positive and compares DY with FR.

\begin{lemma}
\label{lem:DY-FR-section5}
Suppose that the previous direction satisfies
\eqref{eq:SD-section5} and that the step from $x_{k-1}$ to $x_k$
satisfies the robust standard Wolfe conditions with curvature parameter
$\sigma\in(0,1)$. Then
$\Delta_{k}>0$
and
\begin{equation*}
    0
    <
    \widehat\beta_{k}^{\mathrm{DY}}
    \leq
    \frac{1}{\kappa(1-\sigma)}
    \widehat\beta_{k}^{\mathrm{FR}}.
\end{equation*}
\end{lemma}

\begin{proof}
By \eqref{eq:Delta-lower-section5},
\begin{equation*}
    \Delta_{k}
    \geq
    (1-\sigma)b_{k-1}
    \geq
    (1-\sigma)\kappa a_{k-1}
    >
    0.
\end{equation*}
Therefore, the denominator in \eqref{eq:DY-raw-section5} is strictly
positive, and the raw DY parameter is well defined. Since $a_{k}>0$,
it is also strictly positive.
Dividing $a_{k}$ by the preceding lower bound gives
\begin{equation*}
\begin{aligned}
    \widehat\beta_{k}^{\mathrm{DY}}
    =
    \frac{a_{k}}{\Delta_{k}}\leq
    \frac{a_{k}}
    {(1-\sigma)\kappa a_{k-1}}=
    \frac{1}{\kappa(1-\sigma)}
    \widehat\beta_{k}^{\mathrm{FR}}.
\end{aligned}
\end{equation*}
\end{proof}

This comparison gives the convergence result for the damped DY update~\cite[cf.~Theorem~5.6]{LucambioPrudente2018}.

\begin{theorem}
\label{thm:DY-section5}
Suppose that Assumptions~\ref{ass:scenario-C1},
\ref{ass:section3-regularity}, and
\ref{ass:section3-lower-bound} hold. Let $\{x_k\}$ be an infinite
sequence generated by the robust NLCG algorithm, and suppose that every
step satisfies the robust standard Wolfe conditions with fixed parameters
$0<\rho<\sigma<1$.
Let
\begin{equation}
\label{eq:eta-DY-range-section5}
    0\leq\eta<\kappa(1-\sigma),
\end{equation}
and choose
$
    \beta_{k}
    :=
    \mathcal{P}_{k}
    \bigl(
        \eta\widehat\beta_{k}^{\mathrm{DY}};
        +\infty
    \bigr),
    ~
    k\geq1.
$
Then the directions satisfy the robust sufficient-descent condition, and
\begin{equation*}
    \liminf_{k\to\infty}\|v_k\|=0.
\end{equation*}
\end{theorem}

\begin{proof}
By Lemma~\ref{lem:DY-FR-section5},
$\widehat\beta_{k}^{\mathrm{DY}}>0$. Therefore,
Proposition~\ref{prop:Pk-section5} gives
$\Psi(x_k,d_k) \leq \kappa\Psi(x_k,v_k) < 0$
and
\begin{equation*}
\begin{aligned}
    0
    \leq
    \beta_{k}
    \leq
    \eta\widehat\beta_{k}^{\mathrm{DY}}\leq
    \frac{\eta}{\kappa(1-\sigma)}
    \widehat\beta_{k}^{\mathrm{FR}}=
    \frac{\eta}{\kappa(1-\sigma)}
    \frac{a_{k}}{a_{k-1}}.
\end{aligned}
\end{equation*}
The initial direction $d_0=v_0$ also satisfies sufficient descent.
Define
$\delta := \frac{\eta}{\kappa(1-\sigma)}.$
By \eqref{eq:eta-DY-range-section5},
$0\leq\delta<1.$
Hence
\begin{equation*}
    0\leq\beta_{k}
    \leq
    \delta\frac{a_{k}}{a_{k-1}}.
\end{equation*}
The fractional FR domination condition
\eqref{eq:FR-domination-section5} is therefore satisfied. Applying
Theorem~\ref{thm:FR-domination-section5} proves
$\liminf_{k\to\infty}\|v_k\|=0.$
\end{proof}

We now consider a modified DY parameter~\cite[cf.~Theorem~5.7]{LucambioPrudente2018}. Fix
$\tau>\sigma$, and define the modified curvature denominator by
\begin{equation*}
    \Delta_{k}^{(\tau)}
    :=
    \Psi(x_k,d_{k-1})
    -
    \tau\Psi(x_{k-1},d_{k-1}).
\end{equation*}
The corresponding modified DY raw parameter is
\begin{equation}
\label{eq:mDY-raw-section5}
    \widehat\beta_{k}^{\mathrm{mDY}}
    :=
    \frac{-\Psi(x_k,v_k)}
    {\Delta_{k}^{(\tau)}}
    =
    \frac{
        -\max_{\xi\in\mathcal U}\psi_k(v_k;\xi)
    }{
        \max_{\xi\in\mathcal U}\psi_k(d_{k-1};\xi)
        -\tau\max_{\xi\in\mathcal U}\psi_{k-1}(d_{k-1};\xi)
    }
    =
    \frac{a_{k}}{\Delta_{k}^{(\tau)}}.
\end{equation}
Since $0<\sigma<1$, every choice $\tau>1$ automatically satisfies
$\tau>\sigma$.
The following lemma bounds its denominator.

\begin{lemma}
\label{lem:mDY-section5}
Suppose that the previous direction satisfies
\eqref{eq:SD-section5}, the step from $x_{k-1}$ to $x_k$ satisfies
the robust standard Wolfe conditions, and $\tau>\sigma$. Then
\begin{equation*}
    \Delta_{k}^{(\tau)}
    \geq
    (\tau-\sigma)b_{k-1}
    \geq
    (\tau-\sigma)\kappa a_{k-1}
    >
    0.
\end{equation*}
Consequently,
\begin{equation*}
    0
    <
    \widehat\beta_{k}^{\mathrm{mDY}}
    \leq
    \frac{1}{\kappa(\tau-\sigma)}
    \widehat\beta_{k}^{\mathrm{FR}}.
\end{equation*}
\end{lemma}

\begin{proof}
The robust standard Wolfe curvature condition gives
\begin{equation*}
    \Psi(x_k,d_{k-1})
    \geq
    \sigma\Psi(x_{k-1},d_{k-1})
    =
    -\sigma b_{k-1}.
\end{equation*}
Since
$\Psi(x_{k-1},d_{k-1}) =-b_{k-1},$
we obtain
\begin{equation*}
\begin{aligned}
    \Delta_{k}^{(\tau)}
    &=
    \Psi(x_k,d_{k-1})
    -
    \tau\Psi(x_{k-1},d_{k-1})=
    \Psi(x_k,d_{k-1})
    +
    \tau b_{k-1}\geq
    (\tau-\sigma)b_{k-1}\geq
    (\tau-\sigma)\kappa a_{k-1}>
    0.
\end{aligned}
\end{equation*}
Thus, the modified DY denominator is strictly positive and the raw
parameter in \eqref{eq:mDY-raw-section5} is well defined.
Dividing $a_{k}$ by the lower bound gives
\begin{equation*}
\begin{aligned}
    \widehat\beta_{k}^{\mathrm{mDY}}
    =
    \frac{a_{k}}{\Delta_{k}^{(\tau)}}\leq
    \frac{a_{k}}
    {\kappa(\tau-\sigma)a_{k-1}}=
    \frac{1}{\kappa(\tau-\sigma)}
    \widehat\beta_{k}^{\mathrm{FR}}.
\end{aligned}
\end{equation*}
Strict positivity follows from $a_{k}>0$ and
$\Delta_{k}^{(\tau)}>0$.
\end{proof}

The corresponding convergence result follows.

\begin{theorem}
\label{thm:mDY-section5}
Suppose that Assumptions~\ref{ass:scenario-C1},
\ref{ass:section3-regularity}, and
\ref{ass:section3-lower-bound} hold. Let $\{x_k\}$ be an infinite
sequence generated by the robust NLCG algorithm, and suppose that every
step satisfies the robust standard Wolfe conditions with fixed parameters
$0<\rho<\sigma<1$.
Fix $\tau>\sigma$, let
\begin{equation}
\label{eq:eta-mDY-range-section5}
    0\leq\eta<\kappa(\tau-\sigma),
\end{equation}
and choose
\begin{equation*}
    \beta_{k}
    :=
    \mathcal{P}_{k}
    \bigl(
        \eta\widehat\beta_{k}^{\mathrm{mDY}};
        +\infty
    \bigr),
    \qquad
    k\geq1.
\end{equation*}
Then the directions satisfy the robust sufficient-descent condition, and
$
    \liminf_{k\to\infty}\|v_k\|=0.
$
In particular, the undamped choice $\eta=1$ is permitted whenever
\begin{equation*}
    \tau>\sigma+\frac{1}{\kappa}.
\end{equation*}
\end{theorem}

\begin{proof}
By Lemma~\ref{lem:mDY-section5},
$\widehat\beta_{k}^{\mathrm{mDY}}>0$. Hence
Proposition~\ref{prop:Pk-section5} gives robust sufficient descent and
\begin{equation*}
\begin{aligned}
    0
    \leq
    \beta_{k}
    \leq
    \eta\widehat\beta_{k}^{\mathrm{mDY}}\leq
    \frac{\eta}{\kappa(\tau-\sigma)}
    \widehat\beta_{k}^{\mathrm{FR}}=
    \frac{\eta}{\kappa(\tau-\sigma)}
    \frac{a_{k}}{a_{k-1}}.
\end{aligned}
\end{equation*}
Again, $d_0=v_0$ satisfies the same sufficient-descent condition.
Define
$\delta := \frac{\eta}{\kappa(\tau-\sigma)}.$
Condition \eqref{eq:eta-mDY-range-section5} gives
$0\leq\delta<1$. Thus,
\begin{equation*}
    0\leq\beta_{k}
    \leq
    \delta\frac{a_{k}}{a_{k-1}}.
\end{equation*}
Theorem~\ref{thm:FR-domination-section5} now gives
$\liminf_{k\to\infty}\|v_k\|=0.$
Finally, if
$\tau>\sigma+\frac{1}{\kappa},$
then
$1<\kappa(\tau-\sigma).$
Therefore, $\eta=1$ satisfies the strict inequality
\eqref{eq:eta-mDY-range-section5}, proving the final statement.
\end{proof}

Both DY variants also converge with a uniform cap smaller than one.

\begin{corollary}
\label{cor:DY-cap-section5}
Suppose that Assumptions~\ref{ass:scenario-C1},
\ref{ass:section3-regularity}, and
\ref{ass:section3-lower-bound} hold. Let $\{x_k\}$ be an infinite
sequence generated by the robust NLCG algorithm, and suppose that every
step satisfies the robust standard Wolfe conditions with fixed parameters
$0<\rho<\sigma<1$. Fix $\tau>\sigma$.
For any $0<\bar\beta<1$, consider either of the choices
\begin{equation*}
    \beta_{k}
    :=
    \mathcal{P}_{k}
    \bigl(
        \widehat\beta_{k}^{\mathrm{DY}};
        \bar\beta
    \bigr)
\end{equation*}
or
\begin{equation*}
    \beta_{k}
    :=
    \mathcal{P}_{k}
    \bigl(
        \widehat\beta_{k}^{\mathrm{mDY}};
        \bar\beta
    \bigr).
\end{equation*}
Then, for either method, we have
$
    \liminf_{k\to\infty}\|v_k\|=0.
$
\end{corollary}

\begin{proof}
Lemma~\ref{lem:DY-FR-section5} shows that
$\Delta_{k}>0$, while Lemma~\ref{lem:mDY-section5} shows that
$\Delta_{k}^{(\tau)}>0$. Therefore, both raw parameters are finite,
positive, and well defined at every non-terminal iteration.
Theorem~\ref{thm:uniform-cap-section5} applies separately with
$t_{k}=\widehat\beta_{k}^{\mathrm{DY}}$
and
$t_{k}=\widehat\beta_{k}^{\mathrm{mDY}}.$
This proves the conclusion for both choices.
\end{proof}

\subsection{Polak--Ribi\`ere--Polyak and Hestenes--Stiefel Parameters}
\label{subsec:PRP-HS-UMOP}

For $k\geq1$, define the robust Polak--Ribi\`ere--Polyak and
Hestenes--Stiefel raw parameters by
\begin{align}
    \widehat\beta_{k}^{\mathrm{PRP}}
    &:=
    \frac{
        -\max_{\xi\in\mathcal U}\psi_k(v_k;\xi)
        +\max_{\xi\in\mathcal U}\psi_{k-1}(v_k;\xi)
    }{
        -\max_{\xi\in\mathcal U}\psi_{k-1}(v_{k-1};\xi)
    }
    =\frac{N_k}{a_{k-1}},
    \label{eq:PRP-raw-section5}\\
    \widehat\beta_{k}^{\mathrm{HS}}
    &:=
    \frac{
        -\max_{\xi\in\mathcal U}\psi_k(v_k;\xi)
        +\max_{\xi\in\mathcal U}\psi_{k-1}(v_k;\xi)
    }{
        \max_{\xi\in\mathcal U}\psi_k(d_{k-1};\xi)
        -\max_{\xi\in\mathcal U}\psi_{k-1}(d_{k-1};\xi)
    }
    =\frac{N_k}{\Delta_k}.
    \label{eq:HS-raw-section5}
\end{align}
At every non-terminal iteration, $a_{k-1}>0$. Moreover,
\eqref{eq:Delta-lower-section5} gives $\Delta_{k}>0$. Thus, both raw
parameters are well defined. Their common numerator $N_{k}$, however,
may be positive, zero, or negative.

We therefore use the positive restricted variants
\begin{equation}
\label{eq:PRP-HS-positive-section5}
    \beta_{k}^{\mathrm{PRP}+}
    :=
    \mathcal{P}_{k}
    \bigl(
        \widehat\beta_{k}^{\mathrm{PRP}};
        +\infty
    \bigr),
    \qquad
    \beta_{k}^{\mathrm{HS}+}
    :=
    \mathcal{P}_{k}
    \bigl(
        \widehat\beta_{k}^{\mathrm{HS}};
        +\infty
    \bigr).
\end{equation}
Unlike the uniformly capped methods considered earlier, the convergence
result below does not require a fixed upper cap smaller than one.
To study these two methods without a fixed cap smaller than one, we use a boundedness property of the parameters~\cite[Section~5.4]{LucambioPrudente2018}.

\begin{definition}
\label{def:property-star-section5}
Consider a tail of a robust NLCG sequence on which
$
    0<\gamma\leq\|v_k\|\leq\overline\gamma.
$
A parameter rule is said to have \emph{Property $(\star)$} on this
tail if there exist constants $b>1$ and $\lambda>0$, independent of
$k$, such that, for all sufficiently large $k$,
\begin{equation*}
    0\leq\beta_{k}\leq b,
    \qquad
    \|s_{k-1}\|\leq\lambda
    \ \Longrightarrow\
    \beta_{k}\leq\frac{1}{2b},
\end{equation*}
where
$s_{k-1}:=x_k-x_{k-1}.$
\end{definition}

The next two lemmas provide the main tools for the PRP and HS convergence proofs.
The first lemma controls changes in the normalized search directions~\cite[cf.~Lemma~5.8]{LucambioPrudente2018}.

\begin{lemma}
\label{lem:normalized-directions-section5}
Suppose that Assumptions~\ref{ass:scenario-C1},
\ref{ass:section3-regularity}, and
\ref{ass:section3-lower-bound} hold. Let $\{x_k\}$ be an infinite
sequence generated by the robust NLCG algorithm. Assume that:

\begin{enumerate}[ref=(\roman*)]
    \item[(i)]\refstepcounter{enumi}\label{item:lem:normalized-directions-section5:i} the directions satisfy \eqref{eq:SD-section5};

    \item[(ii)]\refstepcounter{enumi}\label{item:lem:normalized-directions-section5:ii} $\beta_{k}\geq0$ for every $k\geq1$;

    \item[(iii)]\refstepcounter{enumi}\label{item:lem:normalized-directions-section5:iii} every step satisfies the robust standard Wolfe
    conditions with fixed parameters $0<\rho<\sigma<1$;

    \item[(iv)]\refstepcounter{enumi}\label{item:lem:normalized-directions-section5:iv} there exist $\gamma>0$ and $k_0\in\mathbb N$ such
    that
    \begin{equation}
    \label{eq:v-lower-gamma-section5}
        \|v_k\|\geq\gamma
        \qquad
        \text{for every }k\geq k_0.
    \end{equation}
\end{enumerate}

Define
$u_k:=\frac{d_k}{\|d_k\|}.$
Then
\begin{align}
    \sum_{k=0}^{\infty}
    \frac{\|v_k\|^4}{\|d_k\|^2}
    &<\infty,
    \label{eq:v4-d2-section5}\\
    \sum_{k=1}^{\infty}
    \|u_k-u_{k-1}\|^2
    &<\infty,
    \label{eq:u-difference-section5}\\
    \sum_{k=0}^{\infty}
    \frac{1}{\|d_k\|^2}
    &<\infty.
    \label{eq:inverse-d2-section5}
\end{align}
\end{lemma}

\begin{proof}
Sufficient descent and \eqref{eq:a-bounds-section5} imply
\begin{equation}
\label{eq:b-v2-section5}
    b_{k}
    =
    -\Psi(x_k,d_k)
    \geq
    \kappa a_{k}
    \geq
    \kappa\|v_k\|^2.
\end{equation}

Choose $j\in[m]$ and $\xi\in\mathcal U_j(x_k)$. Since $\delta_j(x_k,\xi)=0$,
\begin{equation*}
\begin{aligned}
    \Psi(x_k,d_k)
    \geq
    \left\langle
        \nabla_xH_j(x_k,\xi),d_k
    \right\rangle\geq
    -M\|d_k\|.
\end{aligned}
\end{equation*}
Consequently,
$
    b_{k}=-\Psi(x_k,d_k)\leq M\|d_k\|.
$
Combining this estimate with
\eqref{eq:v-lower-gamma-section5} and
\eqref{eq:b-v2-section5} gives
$
    M\|d_k\|
    \geq
    b_{k}
    \geq
    \kappa\gamma^2
$
for every $k\geq k_0$. Hence
\begin{equation*}
    \|d_k\|
    \geq
    d_*,
    \qquad
    d_*:=\frac{\kappa\gamma^2}{M}>0.
\end{equation*}

The robust Zoutendijk condition gives
\begin{equation*}
    \sum_{k=0}^{\infty}
    \frac{b_{k}^2}
    {\|d_k\|\bigl(2M+L\|d_k\|\bigr)}
    <\infty.
\end{equation*}
Since $b_{k}\geq\kappa\|v_k\|^2$, it follows that
\begin{equation}
\label{eq:v4-general-den-section5}
    \sum_{k=0}^{\infty}
    \frac{\|v_k\|^4}
    {\|d_k\|\bigl(2M+L\|d_k\|\bigr)}
    <\infty.
\end{equation}

For $k\geq k_0$, the lower bound $\|d_k\|\geq d_*$ gives
\begin{equation*}
\begin{aligned}
    \|d_k\|
    \bigl(2M+L\|d_k\|\bigr)
    =
    \|d_k\|^2
    \left(
        L+\frac{2M}{\|d_k\|}
    \right)\leq
    \left(
        L+\frac{2M}{d_*}
    \right)\|d_k\|^2.
\end{aligned}
\end{equation*}
Therefore,
\begin{equation*}
    \frac{\|v_k\|^4}{\|d_k\|^2}
    \leq
    \left(
        L+\frac{2M}{d_*}
    \right)
    \frac{\|v_k\|^4}
    {\|d_k\|\bigl(2M+L\|d_k\|\bigr)}.
\end{equation*}
Summing this inequality and using
\eqref{eq:v4-general-den-section5} proves
\eqref{eq:v4-d2-section5}. The finite number of terms preceding
$k_0$ does not affect convergence.
Since $\beta_{k}\geq0$, the recurrence
$d_k=v_k+\beta_{k}d_{k-1}$
can be divided by $\|d_k\|$ to give
$
    u_k=r_k+\delta_{k}u_{k-1},
$
where
\begin{equation*}
    r_k:=\frac{v_k}{\|d_k\|},
    \qquad
    \delta_{k}
    :=
    \frac{\beta_{k}\|d_{k-1}\|}{\|d_k\|}
    \geq0.
\end{equation*}
Because
$u_k-r_k=\delta_{k}u_{k-1}$
and $\|u_k\|=\|u_{k-1}\|=1$, the reverse triangle inequality gives
\begin{equation*}
\begin{aligned}
    |\delta_{k}-1|
    =
    \left|
        \|u_k-r_k\|-\|u_k\|
    \right|\leq
    \|r_k\|.
\end{aligned}
\end{equation*}
Therefore,
\begin{equation*}
\begin{aligned}
    \|u_k-u_{k-1}\|
    =
    \|r_k+(\delta_{k}-1)u_{k-1}\|\leq
    \|r_k\|+|\delta_{k}-1|\leq
    2\|r_k\|=
    2\frac{\|v_k\|}{\|d_k\|}.
\end{aligned}
\end{equation*}
Using $\|v_k\|\geq\gamma$, we obtain
\begin{equation*}
\begin{aligned}
    \|u_k-u_{k-1}\|^2
    \leq
    4\frac{\|v_k\|^2}{\|d_k\|^2}\leq
    \frac{4}{\gamma^2}
    \frac{\|v_k\|^4}{\|d_k\|^2}.
\end{aligned}
\end{equation*}
Summing and applying \eqref{eq:v4-d2-section5} proves
\eqref{eq:u-difference-section5}.
Finally, $\|v_k\|\geq\gamma$ gives
\begin{equation*}
    \frac{1}{\|d_k\|^2}
    \leq
    \frac{1}{\gamma^4}
    \frac{\|v_k\|^4}{\|d_k\|^2}.
\end{equation*}
Equation \eqref{eq:inverse-d2-section5} follows from
\eqref{eq:v4-d2-section5}.
\end{proof}

For $\lambda>0$, a positive integer $q$, and an index $k$, define
\begin{equation*}
    \mathcal{K}_{k,q}^{\lambda}
    :=
    \left\{
        i\in\{k+1,\ldots,k+q\}:
        \|s_{i-1}\|>\lambda
    \right\}.
\end{equation*}

The following lemma shows that arbitrarily late blocks contain more than half long steps~\cite[cf.~Lemma~5.9]{LucambioPrudente2018}.

\begin{lemma}
\label{lem:many-long-steps-section5}
Under the hypotheses of
Lemma~\ref{lem:normalized-directions-section5}, suppose additionally
that the robust parameter rule
$\{\beta_{k}\}$ has Property $(\star)$. Then, for the constant
$\lambda$ in Definition~\ref{def:property-star-section5}, every
positive integer $q$, and every starting index $k_0$, there exists
$k\geq k_0$ such that
\begin{equation}
\label{eq:many-long-steps-section5}
    \bigl|\mathcal{K}_{k,q}^{\lambda}\bigr|
    >
    \frac{q}{2}.
\end{equation}
\end{lemma}

\begin{proof}
Suppose, for contradiction, that there exist a positive integer $q$
and an index $k_0$ such that
\begin{equation*}
    \bigl|\mathcal{K}_{k,q}^{\lambda}\bigr|
    \leq
    \frac{q}{2}
    \qquad
    \text{for every }k\geq k_0.
\end{equation*}
Increase $k_0$, if necessary, so that Property $(\star)$ holds for
every $k\geq k_0+1$.
Define
\begin{equation*}
    D_k:=\|d_k\|^2,
    \qquad
    A_k:=2\beta_{k}^2,
    \qquad
    A:=2b^2>1.
\end{equation*}
By \eqref{eq:a-bounds-section5}, $\|v_k\|\leq M$. The elementary
inequality
$\|r+t\|^2\leq2\|r\|^2+2\|t\|^2$
(see Lemma~\ref{lem:elementary-inequalities})
therefore gives
\begin{equation}
\label{eq:D-rec-section5}
\begin{aligned}
    D_k
    =
    \|v_k+\beta_{k}d_{k-1}\|^2\leq
    2\|v_k\|^2+2\beta_{k}^2\|d_{k-1}\|^2\leq
    2M^2+A_kD_{k-1}.
\end{aligned}
\end{equation}

Property $(\star)$ implies
\begin{equation}
\label{eq:Ak-bounds-section5}
    A_k\leq A
    \quad\text{for all sufficiently large }k,
    \qquad
    A_k\leq\frac{1}{A}
    \quad\text{if }\|s_{k-1}\|\leq\lambda.
\end{equation}
Indeed, when $\|s_{k-1}\|\leq\lambda$,
$
    A_k
    =
    2\beta_{k}^2
    \leq
    2\left(\frac{1}{2b}\right)^2
    =
    \frac{1}{2b^2}
    =
    \frac{1}{A}.
$
In every block $k+1,\ldots,k+q$, at most $q/2$ indices correspond
to long steps. Hence at least $q/2$ indices correspond to short steps.
Using \eqref{eq:Ak-bounds-section5}, we obtain
\begin{equation}
\label{eq:block-product-section5}
    \prod_{i=k+1}^{k+q}A_i
    \leq
    1.
\end{equation}
Indeed, every long-step factor is at most $A$, every short-step factor
is at most $1/A$, and the number of short-step factors is at least the
number of long-step factors.
Iterating \eqref{eq:D-rec-section5} through one block gives
\begin{equation*}
\begin{aligned}
    D_{k+q}
    \leq
    \left(
        \prod_{i=k+1}^{k+q}A_i
    \right)D_k+
    2M^2
    \left(
        1
        +
        A_{k+q}
        +
        A_{k+q}A_{k+q-1}
        +\cdots+
        \prod_{i=k+2}^{k+q}A_i
    \right).
\end{aligned}
\end{equation*}
Every partial product in parentheses is bounded above by $A^q$.
Using \eqref{eq:block-product-section5}, we obtain
\begin{equation}
\label{eq:block-D-section5}
    D_{k+q}
    \leq
    D_k+C_q,
    \qquad
    C_q:=2M^2qA^q.
\end{equation}

Repeated application of \eqref{eq:block-D-section5} yields
$
    D_{k_0+nq}
    \leq
    D_{k_0}+nC_q
   ~
    \text{for every }n\geq0.
$
For $0\leq r<q$, applying \eqref{eq:D-rec-section5} at most $r$
additional times gives
\begin{equation*}
    D_{k_0+nq+r}
    \leq
    A^rD_{k_0+nq}
    +
    2M^2\sum_{\ell=0}^{r-1}A^\ell.
\end{equation*}
Since $r<q$, there exists a constant $C>0$, independent of $n$
and $r$, such that
\begin{equation*}
    D_\ell
    \leq
    C(\ell-k_0+2)
    \qquad
    \text{for every }\ell\geq k_0.
\end{equation*}
Consequently,
\begin{equation*}
\begin{aligned}
    \sum_{\ell=k_0}^{\infty}\frac{1}{\|d_\ell\|^2}
    =
    \sum_{\ell=k_0}^{\infty}\frac{1}{D_\ell}\geq
    \frac{1}{C}
    \sum_{\ell=k_0}^{\infty}
    \frac{1}{\ell-k_0+2}=
    \infty.
\end{aligned}
\end{equation*}
This contradicts \eqref{eq:inverse-d2-section5}. Therefore,
\eqref{eq:many-long-steps-section5} holds.
\end{proof}

We now use Property $(\star)$ to establish convergence~\cite[cf.~Theorem~5.10]{LucambioPrudente2018}.

\begin{theorem}
\label{thm:property-star-convergence-section5}
Suppose that Assumptions~\ref{ass:scenario-C1},
\ref{ass:section3-regularity},
\ref{ass:section3-lower-bound}, and
\ref{ass:bounded-level-section5} hold. Let $\{x_k\}$ be an infinite
sequence generated by the robust NLCG algorithm. Assume that:

\begin{enumerate}[ref=(\roman*)]
    \item[(i)]\refstepcounter{enumi}\label{item:thm:property-star-convergence-section5:i} the directions satisfy \eqref{eq:SD-section5};

    \item[(ii)]\refstepcounter{enumi}\label{item:thm:property-star-convergence-section5:ii} $\beta_{k}\geq0$ for every $k\geq1$;

    \item[(iii)]\refstepcounter{enumi}\label{item:thm:property-star-convergence-section5:iii} every step satisfies the robust standard Wolfe
    conditions with fixed parameters $0<\rho<\sigma<1$;

    \item[(iv)]\refstepcounter{enumi}\label{item:thm:property-star-convergence-section5:iv} whenever $\|v_k\|$ is bounded away from zero on a tail,
    the parameter rule has Property $(\star)$ on that tail.
\end{enumerate}
Then
\begin{equation*}
    \liminf_{k\to\infty}\|v_k\|=0.
\end{equation*}
\end{theorem}

\begin{proof}
Suppose, for contradiction, that
$\liminf_{k\to\infty}\|v_k\|>0.$
After deleting a finite number of indices, there exists $\gamma>0$
such that
$\gamma\leq\|v_k\|\leq M.$
The upper bound follows from \eqref{eq:a-bounds-section5}. By assumption,
the parameter rule has Property $(\star)$ on this tail. Let $b>1$
and $\lambda>0$ be the corresponding constants.
Since $\mathcal L_0$ is compact, its diameter
$R:=\operatorname{diam}(\mathcal{L}_0)$
is finite. Choose a positive integer $q$ sufficiently large that
$\frac{q\lambda}{4}>R.$
Lemma~\ref{lem:normalized-directions-section5} gives
\begin{equation*}
    \sum_{k=1}^{\infty}
    \|u_k-u_{k-1}\|^2
    <\infty.
\end{equation*}
Therefore, there exists $K$ such that
\begin{equation*}
    \sum_{\ell=K+1}^{\infty}
    \|u_\ell-u_{\ell-1}\|^2
    <
    \frac{1}{4q}.
\end{equation*}
For every $k\geq K$ and $0\leq r\leq q-1$, the Cauchy--Schwarz
inequality gives
\begin{equation*}
\begin{aligned}
    \|u_{k+r}-u_k\|
    \leq
    \sum_{\ell=k+1}^{k+r}
    \|u_\ell-u_{\ell-1}\|\leq
    \sqrt{r}
    \left(
        \sum_{\ell=k+1}^{k+r}
        \|u_\ell-u_{\ell-1}\|^2
    \right)^{1/2}<
    \frac{1}{2}.
\end{aligned}
\end{equation*}
Since $u_{k+r}$ and $u_k$ are unit vectors,
\begin{equation*}
\begin{aligned}
    \langle u_{k+r},u_k\rangle
    =
    1-\frac{1}{2}
    \|u_{k+r}-u_k\|^2>
    \frac{1}{2}.
\end{aligned}
\end{equation*}

By Lemma~\ref{lem:many-long-steps-section5}, there exists $k\geq K$
such that more than $q/2$ of the steps
$s_k,\ldots,s_{k+q-1}$
have norm greater than $\lambda$. Because
$
    s_i
    =
    x_{i+1}-x_i
    =
    \alpha_{i}d_i
    =
    \|s_i\|u_i
$
and $\alpha_{i}>0$, we obtain
\begin{equation*}
\begin{aligned}
\left\langle x_{k+q}-x_k,u_k\right\rangle
=\sum_{i=k}^{k+q-1}\|s_i\|\langle u_i,u_k\rangle>\frac{1}{2}\sum_{i=k}^{k+q-1}\|s_i\|
>\frac{q\lambda}{4}>R.
\end{aligned}
\end{equation*}
On the other hand, both $x_k$ and $x_{k+q}$ belong to
$\mathcal L_0$. Therefore,
$
    \left\langle
        x_{k+q}-x_k,u_k
    \right\rangle
    \leq
    \|x_{k+q}-x_k\|\leq
    R,
$
which is a contradiction. Hence
$\liminf_{k\to\infty}\|v_k\|=0.$
\end{proof}

We next verify Property $(\star)$ for the restricted PRP and HS parameters.

\begin{lemma}
\label{lem:PRP-HS-star-section5}
Suppose that Assumptions~\ref{ass:scenario-C1},
\ref{ass:section3-regularity}, and
\ref{ass:bounded-level-section5} hold. Assume that the directions satisfy
\eqref{eq:SD-section5} and that every step satisfies the robust standard
Wolfe conditions with fixed parameters $0<\rho<\sigma<1$. If there
exist $\gamma>0$ and $k_0$ such that
\begin{equation*}
    \|v_k\|\geq\gamma
    \qquad
    \text{for every }k\geq k_0,
\end{equation*}
then each parameter rule in \eqref{eq:PRP-HS-positive-section5} has Property $(\star)$ on this tail.
\end{lemma}
\begin{proof}
Let
$
    R:=\operatorname{diam}(\mathcal{L}_0),
    ~
    C_v:=2M+LM.
$
Since all iterates belong to $\mathcal L_0$,
$
    \|s_{k-1}\|
    =
    \|x_k-x_{k-1}\|
    \leq
    R.
$
By \eqref{eq:N-Lipschitz-section5}, we have
$
    |N_{k}|
    \leq
    C_v\|s_{k-1}\|
    \leq
    C_vR.
$
For PRP, \eqref{eq:a-bounds-section5} gives
$
    a_{k-1}
    \geq
    \|v_{k-1}\|^2
    \geq
    \gamma^2
$
for all sufficiently large $k$. Therefore,
\begin{equation*}
    \left|
        \widehat\beta_{k}^{\mathrm{PRP}}
    \right|
    =
    \frac{|N_{k}|}{a_{k-1}}
    \leq
    \frac{C_vR}{\gamma^2}.
\end{equation*}
Choose
\begin{equation*}
    b_{\mathrm{PRP}}
    :=
    2+\frac{C_vR}{\gamma^2}>1,
    \qquad
    \lambda_{\mathrm{PRP}}
    :=
    \frac{\gamma^2}
    {2b_{\mathrm{PRP}}C_v}>0.
\end{equation*}
If
$\|s_{k-1}\|\leq\lambda_{\mathrm{PRP}}$, then
\begin{equation*}
\begin{aligned}
    \left|
        \widehat\beta_{k}^{\mathrm{PRP}}
    \right|
    &\leq
    \frac{C_v\lambda_{\mathrm{PRP}}}{\gamma^2}=
    \frac{1}{2b_{\mathrm{PRP}}}.
\end{aligned}
\end{equation*}
Because the projection can only decrease the positive part of the raw
parameter,
\begin{equation*}
\begin{aligned}
    0
    \leq
    \beta_{k}^{\mathrm{PRP}+}
    &\leq
    \max
    \left\{
        0,\widehat\beta_{k}^{\mathrm{PRP}}
    \right\}\leq
    \left|
        \widehat\beta_{k}^{\mathrm{PRP}}
    \right|.
\end{aligned}
\end{equation*}
Thus, the PRP+ rule has Property $(\star)$.
For HS, \eqref{eq:Delta-lower-section5} gives
$
    \Delta_{k}
    \geq
    (1-\sigma)\kappa a_{k-1}\geq
    (1-\sigma)\kappa\gamma^2.
$
Consequently,
$
    \left|
        \widehat\beta_{k}^{\mathrm{HS}}
    \right|
    =
    \frac{|N_{k}|}{\Delta_{k}}
    \leq
    \frac{C_vR}
    {(1-\sigma)\kappa\gamma^2}.
$
Choose
\begin{equation*}
    b_{\mathrm{HS}}
    :=
    2+
    \frac{C_vR}
    {(1-\sigma)\kappa\gamma^2}
    >1
\end{equation*}
and
\begin{equation*}
    \lambda_{\mathrm{HS}}
    :=
    \frac{
        (1-\sigma)\kappa\gamma^2
    }{
        2b_{\mathrm{HS}}C_v
    }
    >0.
\end{equation*}
If $\|s_{k-1}\|\leq\lambda_{\mathrm{HS}}$, then we have
$
    \left|
        \widehat\beta_{k}^{\mathrm{HS}}
    \right|
    \leq
    \frac{1}{2b_{\mathrm{HS}}}.
$
Again, we have
$
    0
    \leq
    \beta_{k}^{\mathrm{HS}+}
    \leq
    \left|
        \widehat\beta_{k}^{\mathrm{HS}}
    \right|.
$
Thus, the HS+ rule also has Property $(\star)$.
\end{proof}

We can now state convergence for the PRP+ and HS+ methods~\cite[cf.~Theorem~5.11]{LucambioPrudente2018}.

\begin{theorem}
\label{thm:PRP-HS-section5}
Suppose that Assumptions~\ref{ass:scenario-C1},
\ref{ass:section3-regularity},
\ref{ass:section3-lower-bound}, and
\ref{ass:bounded-level-section5} hold. Let $\{x_k\}$ be an infinite
sequence generated by the robust NLCG algorithm, and suppose that every
step satisfies the robust standard Wolfe conditions with fixed parameters
$0<\rho<\sigma<1$.
If either
$\beta_{k}=\beta_{k}^{\mathrm{PRP}+}$
or
$\beta_{k}=\beta_{k}^{\mathrm{HS}+},$
where the parameters are defined in
\eqref{eq:PRP-HS-positive-section5}, then
\begin{equation}
\label{eq:PRP-HS-conclusion-section5}
    \liminf_{k\to\infty}\|v_k\|=0.
\end{equation}
The same conclusion holds when robust strong Wolfe steps are used.
\end{theorem}

\begin{proof}
For both parameter rules,
Proposition~\ref{prop:Pk-section5} gives
$
    \beta_{k}\geq0
$
and
$
    \Psi(x_k,d_k)
    \leq
    \kappa\Psi(x_k,v_k)
    <
    0.
$
The initial direction $d_0=v_0$ satisfies the same sufficient-descent
condition.
Lemma~\ref{lem:PRP-HS-star-section5} shows that each rule has Property
$(\star)$ whenever $\|v_k\|$ is bounded away from zero. Therefore,
all the hypotheses of
Theorem~\ref{thm:property-star-convergence-section5} are satisfied, and
\eqref{eq:PRP-HS-conclusion-section5} follows.
Finally, every robust strong Wolfe step is also a robust standard Wolfe
step by Remark~\ref{rem:strong-implies-standard}. Hence the same
conclusion holds when robust strong Wolfe steps are used.
\end{proof}

\subsection{Reduction to Classical Scalar Parameters}
\label{subsec:scalar-reduction-section5}

The raw parameters introduced above are extensions of their classical
scalar counterparts. To verify this, let $m=p=1$, and write
$f(x):=H_1(x,\xi_1),~g_k:=\nabla f(x_k).$
Since there is only one uncertain parameter value and one objective, the objective gap is zero. Consequently,
$
    \Psi(x,d)
    =
    \Gamma(x,d)
    =
    \langle\nabla f(x),d\rangle,
    ~
    v_k=-g_k.
$
It follows that
\begin{align*}
    a_{k}
    &=
    -\Psi(x_k,v_k)
    =
    \|g_k\|^2,
    \\
    b_{k-1}
    &=
    -\Psi(x_{k-1},d_{k-1})
    =
    -\langle g_{k-1},d_{k-1}\rangle,
    \\
    \Delta_{k}
    &=
    \Psi(x_k,d_{k-1})
    -
    \Psi(x_{k-1},d_{k-1}) 
    =
    \langle d_{k-1},g_k-g_{k-1}\rangle,
    \\
    N_{k}
    &=
    -\Psi(x_k,v_k)
    +
    \Psi(x_{k-1},v_k) 
    =
    \langle g_k,g_k-g_{k-1}\rangle.
    \end{align*}

Substituting these identities into the robust raw formulas gives
\begin{align*}
    \widehat\beta_{k}^{\mathrm{FR}}
    &=
    \frac{\|g_k\|^2}
    {\|g_{k-1}\|^2},
    \\[1mm]
    \widehat\beta_{k}^{\mathrm{CD}}
    &=
    -\frac{\|g_k\|^2}
    {\langle g_{k-1},d_{k-1}\rangle},
    \\[1mm]
    \widehat\beta_{k}^{\mathrm{DY}}
    &=
    \frac{\|g_k\|^2}
    {\langle d_{k-1},g_k-g_{k-1}\rangle},
    \\[1mm]
    \widehat\beta_{k}^{\mathrm{PRP}}
    &=
    \frac{
        \langle g_k,g_k-g_{k-1}\rangle
    }{
        \|g_{k-1}\|^2
    },
    \\[1mm]
    \widehat\beta_{k}^{\mathrm{HS}}
    &=
    \frac{
        \langle g_k,g_k-g_{k-1}\rangle
    }{
        \langle d_{k-1},g_k-g_{k-1}\rangle
    }.
    \end{align*}
These are precisely the classical FR, CD, DY, PRP, and HS parameters.
For the modified DY parameter, we have
\begin{equation*}
\begin{aligned}
    \Delta_{k}^{(\tau)}
    =
    \Psi(x_k,d_{k-1})
    -
    \tau\Psi(x_{k-1},d_{k-1})=
    \langle d_{k-1},g_k-\tau g_{k-1}\rangle.
\end{aligned}
\end{equation*}
Therefore,
\begin{equation*}
    \widehat\beta_{k}^{\mathrm{mDY}}
    =
    \frac{\|g_k\|^2}
    {\langle d_{k-1},g_k-\tau g_{k-1}\rangle},
\end{equation*}
which is the corresponding scalar modified-DY formula.
Thus, the raw parameters reduce to their classical scalar forms. The projection $\mathcal P_k$ may reduce these values to preserve descent, so this exact reduction applies to the raw formulas, not necessarily to the restricted parameters.

\subsection{Critical Accumulation Points and Implementation}
\label{subsec:conclusion-specific-beta}

When the robust level set is compact, the convergence results also yield a robust critical accumulation point.

\begin{corollary}
\label{cor:critical-accumulation-section5}
Consider an infinite sequence generated by any method covered by
Theorems~\ref{thm:FR-section5},
\ref{thm:CD-section5},
\ref{thm:DY-section5},
\ref{thm:mDY-section5},
\ref{thm:uniform-cap-section5}, or
\ref{thm:PRP-HS-section5}. Suppose that all the assumptions of the
corresponding convergence theorem hold. If the robust level set
$\mathcal L_0$ is compact, then the generated sequence has at least
one robust critical accumulation point.
\end{corollary}

\begin{proof}
Each convergence theorem gives $\liminf_{k\to\infty}\|v(x_k)\|=0$. Hence, there is a subsequence $\{x_{k_\ell}\}$ for which $\|v(x_{k_\ell})\|\to0$.
The robust Armijo condition keeps the iterates in $\mathcal L_0$. By compactness, a further subsequence converges to some $\bar x\in\mathcal L_0$, which we still denote by $\{x_{k_\ell}\}$. Continuity of $v$ gives $v(\bar x)=\lim_{\ell\to\infty}v(x_{k_\ell})=0$. By Theorem~\ref{thm:v-theta-properties}, $\bar x$ is robust critical.
\end{proof}

If the algorithm stops at an iterate with $v_k=0$, that iterate is already robust critical by Theorem~\ref{thm:v-theta-properties}. The corollary concerns infinite sequences.
The next remark explains the convergence conclusion.

\begin{remark}
\label{rem:meaning-global-section5}
The conclusion $\liminf_{k\to\infty}\|v_k\|=0$ means that a subsequence of stationarity measures approaches zero. It does not mean that the entire sequence converges.
In particular, it does not imply $\|v_k\|\to0$ or convergence of $\{x_k\}$ to a single point. If $\mathcal L_0$ is compact, Corollary~\ref{cor:critical-accumulation-section5} guarantees at least one robust critical accumulation point. Stronger convergence claims need additional assumptions.
\end{remark}

We finish with the common implementation rule.

\begin{remark}
\label{rem:implementation-section5}
At iteration $k\geq1$, compute
$a_{k}$, $b_{k-1}$, $\Delta_{k}$, $N_{k}$, and, when needed,
$\Delta_{k}^{(\tau)}$. The raw parameter is then obtained from
\eqref{eq:FR-raw-section5},
\eqref{eq:CD-raw-section5},
\eqref{eq:DY-raw-section5},
\eqref{eq:mDY-raw-section5},
\eqref{eq:PRP-raw-section5}, or
\eqref{eq:HS-raw-section5}.
Choose the scalar $t_k$ for the selected method. For example,
\begin{equation*}
    t_{k}
    =
    \delta\widehat\beta_{k}^{\mathrm{FR}},
    \qquad
    t_{k}
    =
    \eta\widehat\beta_{k}^{\mathrm{CD}},
    \qquad
    t_{k}
    =
    \eta\widehat\beta_{k}^{\mathrm{DY}},
\end{equation*}
or use the corresponding undamped raw parameter in a uniformly capped
method. Then compute
$\beta_{k}=\mathcal P_{k}(t_{k};\bar\beta)$
with the appropriate choice of $\bar\beta$, and form
$d_k=v_k+\beta_{k}d_{k-1}.$
If a denominator is too small for reliable numerical evaluation, restart with
$\beta_{k}=0, d_k=v_k.$
Restart also if the descent test
\begin{equation*}
    \Psi(x_k,d_k)
    \leq
    (1-\mu)\Psi(x_k,v_k)
\end{equation*}
fails because of numerical errors. In both cases, sufficient descent is restored.
\end{remark}
\section{Numerical Results}\label{subsec:impl} 
All methods were implemented in Python~3 using NumPy, and the figures were prepared with
Matplotlib. The gradients $\nabla_x H_j(x,\xi_i)$ were computed with the complex-step derivative,
which is exact up to rounding errors for all test functions. CPU time was measured with
\texttt{time.process\_time}. All methods were run on the same machine with identical starting
points, identical limits, and the same success test. The code, the raw results of every run,
and the scripts that produce the tables and figures are provided as supplementary material.

\paragraph{Robust counterpart and model.} For objectives $H_j(x,\xi)$, $j=1,\dots,m$, and a finite
uncertainty set $\mathcal U=\{\xi_1,\dots,\xi_p\}$, we solve the objective-wise worst-case robust
counterpart
\[
  \min_x F(x)=\bigl(F_1(x),\dots,F_m(x)\bigr),\qquad F_j(x)=\max_{\xi\in\mathcal U}H_j(x,\xi).
\]
At each iterate $x$, we use the affine-gap model
\[
  \Psi(x,d)=\max_{\xi\in\mathcal U,\;j=1,\dots,m}\bigl\{H_j(x,\xi)-F_j(x)+\nabla_xH_j(x,\xi)^\top d\bigr\},
  \qquad \Psi(x,0)=0,
\]
and compute the robust steepest-descent direction $v(x)=\arg\min_d\,\Psi(x,d)+\tfrac12\|d\|^2$.
For each of the $N=mp$ objective--scenario pairs, write $c_i=H_j(x,\xi)-F_j(x)\le 0$ and
$g_i=\nabla_xH_j(x,\xi)$, and let $G$ be the matrix with rows $g_i$. The direction is obtained from
the dual problem on the unit simplex $\Delta_N$,
\[
  \min_{\lambda\in\Delta_N}\ \tfrac12\|G^\top\lambda\|^2-c^\top\lambda,\qquad v(x)=-G^\top\lambda^*.
\]
We solve this problem with a Wolfe-type active-set (simplicial decomposition) method: a pair
with the largest value of $c_i+g_i^\top v$ is added to the working set, the equality-constrained
problem on the working set is solved through its KKT system, and pairs whose multipliers become
zero are removed by a ratio test. The method terminates when the duality gap
$\max_i(c_i+g_i^\top v)-\sum_i\lambda_i(c_i+g_i^\top v)$ is below $10^{-13}$ (relative to the data).
On 300 random instances, including instances with repeated rows, the computed objective value
agreed with the value returned by SLSQP from \texttt{scipy.optimize} to within $3\times10^{-12}$.
For the numerical implementation, we write $\theta(x)=\Psi(x,v(x))$. This quantity is
non-positive and vanishes at robust critical points.

\paragraph{Proposed robust conjugate gradient iteration.} Starting from $x_0$, we set $d_0=v(x_0)$. At each
later iteration,
\[
  d_k=v(x_k)+\beta_kd_{k-1},\qquad \beta_k=\max\{0,\hat\beta_k\},\qquad x_{k+1}=x_k+\alpha_kd_k .
\]
The implementation uses the following safeguards.
\begin{enumerate}
  \item[(i)] Non-negativity: $\beta_k=\max\{0,\hat\beta_k\}$.
  \item[(ii)] Descent test and restart: if $\Psi(x_k,d_k)\le(1-\mu)\,\theta(x_k)$ fails, the
  direction is reset to $d_k=v(x_k)$ (restart).
  \item[(iii)] Line-search failure: if the line search returns $\alpha_k=0$ for $d_k\ne v(x_k)$,
  it is repeated with $d_k=v(x_k)$; if it fails again, the run is stopped.
  \item[(iv)] Stopping rule: the run stops when $\|v(x_k)\|\le\varepsilon$, when $k$ reaches the
  maximum number of iterations, or when the number of evaluations of $F$ exceeds the evaluation
  budget in Table~\ref{tab:params}.
\end{enumerate}

\paragraph{Conjugacy parameters.} Let $v_k=v(x_k)$, $\theta_k=\Psi(x_k,v_k)$,
$\Delta_k=\Psi(x_k,d_{k-1})-\Psi(x_{k-1},d_{k-1})$ and
$\delta_k=\Psi(x_k,v_k)-\Psi(x_{k-1},v_k)$. We consider the following six raw parameters:
\[
\hat\beta_k^{FR}=\frac{\theta_k}{\theta_{k-1}},\quad
\hat\beta_k^{CD}=\frac{\theta_k}{\Psi(x_{k-1},d_{k-1})},\quad
\hat\beta_k^{DY}=\frac{-\theta_k}{\Delta_k},\quad
\hat\beta_k^{PRP}=\frac{\delta_k}{\theta_{k-1}},\quad
\hat\beta_k^{HS}=\frac{-\delta_k}{\Delta_k},
\]
\[
\hat\beta_k^{GEN}=\tau\hat\beta_k^{FR}+(1-\tau)\max\{0,\hat\beta_k^{PRP}\}.
\]
The hybrid parameter GEN uses $\tau=0.5$. If the absolute value of a denominator is below
$10^{-14}$, we set the corresponding parameter to zero, which gives a steepest-descent step.

\paragraph{Line searches.} Let $\psi_k=\Psi(x_k,d_k)<0$. The robust searches start with $\alpha=1$
and allow at most 60 trial steps. Both use the robust sufficient-decrease condition
\begin{equation}\tag*{(RA)}
F_j(x_k+\alpha d_k)\le F_j(x_k)+\rho\,\alpha\,\psi_k\quad\text{for all } j=1,\dots,m.
\end{equation}
\begin{itemize}
\item \emph{Robust standard Wolfe (RW1--RW2).} In addition to (RA) (RW1), the curvature condition
\begin{equation}\tag*{(RW2)}
\Psi(x_k+\alpha d_k,d_k)\ge\sigma\,\psi_k
\end{equation}
is required.
\item \emph{Robust strong Wolfe (RSW1--RSW2).} (RSW1) is (RA), and the curvature condition is
replaced by
\begin{equation}\tag*{(RSW2)}
|\Psi(x_k+\alpha d_k,d_k)|\le\sigma\,|\psi_k|.
\end{equation}
\end{itemize}
For the Wolfe searches we use bracketing and bisection. If (RA) fails, the trial step becomes
an upper bracket; if (RA) holds but the model slope is still too negative, the trial step becomes
a lower bracket; for (RSW2), a too large positive slope gives an upper bracket. Before an upper
bracket is found the trial step is doubled; otherwise the bracket is bisected. If no Wolfe step
is found within the allowed trials, the last step satisfying (RA) is accepted. The model data at
an accepted Wolfe step are reused in the next iteration.

\paragraph{The vector NLCG methods of Lucambio P\'erez and Prudente.}
To assess the effect of handling the worst-case structure explicitly, we also apply the
non-linear conjugate gradient methods for smooth vector optimization of Lucambio P\'erez and
Prudente~[36] (abbreviated LPP), which are the methods that our framework extends, directly to the robust objective $F$. This is what a practitioner
would obtain by passing $F$ to an existing smooth vector NLCG code. At $x$, the Jacobian of $F$
is formed from the gradients of the active scenarios: for each $j$, the rows
$\nabla_xH_j(x,\xi_i)$ with $H_j(x,\xi_i)\ge F_j(x)-10^{-12}(1+|F_j(x)|)$ are used. Hence the
function
\[
  f(x,d)=\max_{j\in[m]}\ \max_{i\in I_j(x)}\ \langle\nabla_xH_j(x,\xi_i),d\rangle
\]
coincides with the exact first-order descent function $\Phi(x,d)$ in~(4), and
$v_{\rm LPP}(x)=\arg\min_d f(x,d)+\tfrac12\|d\|^2$ is the steepest-descent direction
of~[36]. With $f_k(d)=f(x_k,d)$ and $v_k=v_{\rm LPP}(x_k)$, the parameters of~[36] are
\[
\beta_k^{FR}=\frac{f_k(v_k)}{f_{k-1}(v_{k-1})},\quad
\beta_k^{CD}=\frac{f_k(v_k)}{f_{k-1}(d_{k-1})},\quad
\beta_k^{DY}=\frac{-f_k(v_k)}{f_k(d_{k-1})-f_{k-1}(d_{k-1})},
\]
\[
\beta_k^{PRP}=\frac{-f_k(v_k)+f_{k-1}(v_k)}{-f_{k-1}(v_{k-1})},\quad
\beta_k^{HS}=\frac{-f_k(v_k)+f_{k-1}(v_k)}{f_k(d_{k-1})-f_{k-1}(d_{k-1})},
\]
\[
\beta_k^{mDY}=\frac{-f_k(v_k)}{f_k(d_{k-1})-\tau f_{k-1}(d_{k-1})}.
\]
We use the choices recommended in~[36, Section~6.1]: $\beta_k=0.98\beta_k^{FR}$ (LPP-FR),
$\beta_k=0.99(1-\sigma)\beta_k^{CD}$ (LPP-CD), $\beta_k=0.99\frac{1-\sigma}{1+\sigma}\beta_k^{DY}$
(LPP-DY), $\beta_k^{mDY}$ with $\tau=1.02$ (LPP-mDY), $\max\{\beta_k^{PRP},0\}$ (LPP-PRP+) and
$\max\{\beta_k^{HS},0\}$ (LPP-HS+). As in~[36], the step sizes satisfy the vector strong Wolfe
conditions
\[
F_j(x_k+\alpha d_k)\le F_j(x_k)+\rho\alpha f_k(d_k)\ (j\in[m]),\qquad
|f(x_k+\alpha d_k,d_k)|\le-\sigma f_k(d_k),
\]
with $\rho=10^{-4}$ and $\sigma=0.1$, the initial trial step is $1/\|v_0\|$ for $k=0$ and
$\alpha_{k-1}f_{k-1}(d_{k-1})/f_k(d_k)$ afterwards, and the sufficient-descent condition
$f_k(d_k)\le c\,f_k(v_k)$ with $c=0.1$ is enforced by restarting with $d_k=v_k$ when it fails.
The step is computed with the same bracketing and bisection procedure, the same 60-trial limit,
and the same fall-back rule as for the proposed methods. Thus the LPP methods differ from the
proposed ones only in the first-order model ($f=\Phi$ instead of $\Psi$), in the conjugacy
parameters and in the line-search constants of~[36].

The method of~[36] stops when $\|v_{\rm LPP}(x_k)\|\le\varepsilon$. Since $\Phi(x,\cdot)$ uses only
the active scenarios, this test may never be satisfied at a robust critical point where several
scenarios are active, although $\|v(x_k)\|$ is small there. To avoid penalizing LPP for this, we
compute the robust measure $\|v(x_k)\|$ after every LPP iteration and stop the run as soon as
$\|v(x_k)\|\le\varepsilon$. The cost of this monitor is not added to the counters of LPP, so the
reported LPP costs are lower bounds. A run of LPP that stops by its own test is counted as
successful only if $\|v(x_k)\|\le\varepsilon$ also holds.

\paragraph{Parameters.} Unless stated otherwise, all methods use the values in
Table~\ref{tab:params}.

\begin{table}[!htbp]
\centering
\small
\footnotesize
\caption{Parameters used in the implementation.}
\label{tab:params}
\begin{tabular}{llll}
\toprule
Parameter & Symbol & Proposed & LPP [36]\\
\midrule
Sufficient-decrease constant & $\rho$ & $10^{-4}$ & $10^{-4}$\\
Curvature constant & $\sigma$ & $0.9$ & $0.1$\\
Descent-test constant for restart & $\mu$ / $c$ & $\mu=0.5$ & $c=0.1$\\
Weight in GEN / parameter of mDY & $\tau$ & $0.5$ & $1.02$\\
Damping of FR, CD, DY & $\delta,\eta$ & -- & $0.98,\ 0.99(1-\sigma),\ 0.99\frac{1-\sigma}{1+\sigma}$\\
Initial trial step & $\alpha_0$ & $1$ & $1/\|v_0\|$, then Shanno--Phua\\
Maximum number of trial steps per line search & -- & 60 & 60\\
Stopping tolerance & $\varepsilon$ & \multicolumn{2}{c}{$10^{-4}$ ($\|v(x_k)\|\le\varepsilon$)}\\
Maximum number of iterations & -- & \multicolumn{2}{c}{5000}\\
Evaluation budget (evaluations of $F$ per run) & -- & \multicolumn{2}{c}{20\,000}\\
Number of random starting points & -- & \multicolumn{2}{c}{100}\\
Random seed & -- & \multicolumn{2}{c}{2026}\\
\bottomrule
\end{tabular}
\end{table}

\paragraph{Compared methods.} Each of the six parameter choices FR, CD, DY, PRP, HS, GEN is tested
with the robust standard Wolfe search (W-FR, \dots, W-GEN) and the robust strong Wolfe search
(SW-FR, \dots, SW-GEN). These 12 proposed methods are compared with the six LPP methods. Thus,
18 methods are tested on each problem. In the figures, the robust NLCG algorithm of Section~4.2 is
called Algorithm~1: Algorithm~1 (Standard Wolfe) and Algorithm~1 (Strong Wolfe) denote the
algorithm with the robust standard and strong Wolfe searches, and, for example, Algorithm~1 (PRP) or
Algorithm~1 (Standard Wolfe, PRP) denotes the algorithm with the PRP parameter; the existing methods
are denoted by LPP, for example LPP (PRP+). In the text and tables we use the abbreviations
W-$\ast$ for Algorithm~1 (Standard Wolfe, $\ast$), SW-$\ast$ for Algorithm~1 (Strong Wolfe, $\ast$),
and LPP-$\ast$ for LPP ($\ast$).

\paragraph{Multistart strategy.} For each problem, we draw 100 starting points uniformly from the box
$[\ell,u]$ in Table~\ref{tab:problems}, using the same points for all methods. The algorithms remain
unconstrained. A run is successful if $\|v(x_k)\|\le\varepsilon$ at termination, where $v$ is the
robust steepest-descent direction~(7); this test is the same for all methods.

\paragraph{Evaluation counters.} A function evaluation (Fev) means one evaluation of the robust
objective $F(x)$, which involves $p$ values of $H$. A gradient evaluation (Gev) means forming the
first-order model data at a point: $(G,c)$ for the proposed methods, and the Jacobian
rows of the active scenarios for LPP. Since a Gev of LPP requires fewer gradients than a Gev of
the robust model, we also count the individual scenario gradients (SGev): $mp$ per robust model
and the number of active pairs per LPP model. Counts include the evaluations performed in the
line searches. The reported averages are taken over the 100 runs.

\paragraph{Performance measures.} We report the convergence percentage (conv\%), the average
numbers of iterations (it), Fev, Gev and SGev, and the CPU time. The computed fronts are compared
with the following measures:
\begin{itemize}
\item Approximate front: the set of non-dominated points among the values $F(x^*)$ of the
successful runs of a method.
\item Purity: the fraction of points of a method's front that are not dominated by the
non-dominated set of the union of the fronts of the compared methods.
\item Spread metrics $\Gamma$ and $\Delta$ of Cust\'odio et al.~[8], where the extreme points are
taken from the union front; smaller values indicate a more uniform front.
\item Hypervolume (HV): computed for $m=2$ with the common reference point
$z^{\rm ref}=z^{\max}+0.1(z^{\max}-z^{\min})$, where $z^{\max},z^{\min}$ are the component-wise
extreme values of the union front; larger values are better.
\end{itemize}
In Section~\ref{sec:frontcomp}, we also compare the computed fronts with a reference front. For a
bi-objective problem with $n\le2$, the reference front is the set of non-dominated values of $F$ on a
dense grid ($300\times300$ points for $n=2$, $20\,000$ points for $n=1$) of the smallest box that
contains the starting box and all computed points. We report the hypervolume ratio HVr (hypervolume
of the method's front divided by that of the reference front, with the reference point
$r^{\max}+0.1(r^{\max}-r^{\min})$ of the reference front) and the inverted generational distance
IGD (mean distance from the reference front to the method's front in objective space normalized by
the ranges of the reference front). HVr close to one and small IGD indicate that the whole front
is approximated.
The front measures depend on the set of compared methods, so they are computed separately for
each experiment in Section~\ref{sec:profiles}.

\subsection{Detail of Test Problems}
We consider four groups of test problems with finite uncertainty sets: SNAD1--SNAD18, taken from
Kumar et al.~[29]; DNX1--DNX8, the robust counterparts of the set-valued Examples 5.1--5.10 of~[17];
BQC1--BQC2, the robust counterparts of Test Instances 5.2--5.3 of~[6]; and five new problems
SP1--SP5 with large uncertainty sets ($p=200,250,300,400,500$). Each problem is solved through its
objective-wise worst-case counterpart. Their formulations are given in Appendix~A, and
Table~\ref{tab:problems} reports the number of objectives $m$, the decision dimension $n$, the size
$p=|\mathcal U|$ of the uncertainty set, and the box used for the starting points. For BQC1, the 100
uncertainty values $u_i$ form a uniform $10\times10$ grid in $[-1,1]^2$.

\begin{table}[!htbp]
\centering
\small
\caption{Summary of the test problems.}
\label{tab:problems}
\begin{tabular}{lcccc}
\toprule
Problem & $(m,n,p)$ & $\ell^\top$ & $u^\top$ & Convex\\
\midrule
\multicolumn{5}{l}{\textit{Kumar et al. [29]}}\\
SNAD1 & (2, 2, 2) & $(-4, -4)^\top$ & $(4, 4)^\top$ & Yes\\
SNAD2 & (2, 1, 2) & $-5$ & $5$ & No\\
SNAD3 & (2, 3, 3) & $(0, 0, 0)^\top$ & $(1, 1, 1)^\top$ & No\\
SNAD4 & (3, 3, 3) & $(1, -2, 0)^\top$ & $(3.5, 2, 1)^\top$ & No\\
SNAD5 & (2, 2, 2) & $(-6, -6)^\top$ & $(6, 4)^\top$ & Yes\\
SNAD6 & (2, 1, 2) & $-1$ & $5$ & No\\
SNAD7 & (3, 3, 3) & $(-1, -1, -1)^\top$ & $(5, 5, 5)^\top$ & No\\
SNAD8 & (3, 2, 3) & $(-1, -1)^\top$ & $(5, 2)^\top$ & No\\
SNAD9 & (3, 2, 3) & $(-1, -1)^\top$ & $(0, 0)^\top$ & No\\
SNAD10 & (2, 2, 2) & $(-2, -2)^\top$ & $(5, 5)^\top$ & Yes\\
SNAD11 & (2, 2, 2) & $(-2, -2)^\top$ & $(5, 5)^\top$ & No\\
SNAD12 & (2, 1, 2) & $-100$ & $100$ & No\\
SNAD13 & (2, 2, 2) & $(0, 0)^\top$ & $(1, 1)^\top$ & Yes\\
SNAD14 & (3, 2, 3) & $(0, 0)^\top$ & $(1, 1)^\top$ & No\\
SNAD15 & (2, 5, 3) & $(0.001, -1, -1, -1, -1)^\top$ & $(1,\dots,1)^\top$ & No\\
SNAD16 & (3, 3, 3) & $(0, 0.001, 0.001)^\top$ & $(1, 1, 1)^\top$ & Yes\\
SNAD17 & (2, 2, 2) & $(0.001, 0.001)^\top$ & $(1, 1)^\top$ & No\\
SNAD18 & (2, 2, 3) & $(0.001, 0.001)^\top$ & $(1, 1)^\top$ & No\\
\midrule
\multicolumn{5}{l}{\textit{Ghosh et al. [17, Ex.~5.1--5.10]}}\\
DNX1 & (2, 2, 30) & $(-0.5, -0.5)^\top$ & $(2, 0.5)^\top$ & Yes*\\
DNX2 & (2, 2, 10) & $(0.4, 0.4)^\top$ & $(2.2, 1.1)^\top$ & Yes*\\
DNX3 & (2, 2, 100) & $(0, 0)^\top$ & $(1.8, 1.8)^\top$ & Yes*\\
DNX4 & (2, 1, 250) & $1.87$ & $2$ & Yes*\\
DNX5 & (2, 2, 14) & $(0, -0.15)^\top$ & $(2, 0.3)^\top$ & Yes*\\
DNX6 & (2, 1, 30) & $2.27$ & $2.47$ & Yes*\\
DNX7 & (3, 2, 10) & $(-50, -50)^\top$ & $(50, 50)^\top$ & Yes\\
DNX8 & (2, 1, 4) & $4.34$ & $4.7$ & Yes*\\
\midrule
\multicolumn{5}{l}{\textit{Bouza et al. [6, TI~5.2--5.3]}}\\
BQC1 & (3, 2, 100) & $(-50, -50)^\top$ & $(50, 50)^\top$ & Yes\\
BQC2 & (2, 2, 100) & $(-10\pi, -10\pi)^\top$ & $(10\pi, 10\pi)^\top$ & No\\
\midrule
\multicolumn{5}{l}{\textit{Appendix \ref{appendix}}}\\
SP1 & (2, 2, 200) & $(-2, -2)^\top$ & $(5, 4)^\top$ & Yes\\
SP2 & (2, 2, 250) & $(-2, -2)^\top$ & $(2, 2)^\top$ & No\\
SP3 & (2, 2, 300) & $(-1, -1)^\top$ & $(3, 3)^\top$ & No\\
SP4 & (2, 5, 400) & $(-1,\dots,-1)^\top$ & $(3,\dots,3)^\top$ & Yes\\
SP5 & (2, 2, 500) & $(-1, -1)^\top$ & $(3, 3)^\top$ & No\\
\bottomrule
\multicolumn{5}{l}{\footnotesize $^*$ Locally strongly convex on the specified domain.}
\end{tabular}
\end{table}

\paragraph{Selection of the test problems.} Our initial collection contained 38 problems. Five of
them were removed by two rules that do not depend on the compared methods.
\begin{itemize}
\item[(R1)] Problems on which no method converges in at least 50\% of the runs are removed. This
removes the problems 18 (with $m=3$, $n=10$) and 19 of~[29], for which the best convergence rates
over all 18 methods were 5\% and 23\%.
\item[(R2)] Problems whose computed fronts cannot be compared are removed. These are Example~5.3 and
Example~5.10 of~[17] and Test Instance~5.1 of~[6]: an objective is unbounded below (through the
terms $(1+x_1^2)\cos(\cdot)$, $\log|x_1x_2|$ and $x_1$, respectively), the iterates leave the
starting box, and the computed points dominate the front of the starting box, so that the computed
fronts depend on how far the iterates travel.
\end{itemize}
The results on these five problems are reported in the supplementary material for completeness.
The remaining 33 problems are used in all comparisons.

\section{Performance Profile Comparison}\label{sec:profiles}

\paragraph{Performance profiles~[11].} For each problem, a method's cost is divided by the best cost
among the compared methods. For purity and HV, we first take reciprocals so that smaller
transformed values are preferred. A method that has no successful run on a problem is treated as
having failed on it. The performance profile $\rho_s(\tau)$ gives the fraction of problems on which
method $s$ is within a factor $\tau$ of the best result. Its value at $\tau=1$ shows how often the
method is best or tied for best, while larger values of $\tau$ show how consistently it remains
competitive. Higher curves are better. We plot the cost measures up to $\tau=6$, purity and the
spread measures up to $2.5$, and HV up to $4.5$. Problems on which a measure is undefined for all
compared methods are omitted from the profile of that measure; HV is available for 22 of
the 25 bi-objective problems.

\paragraph{Summary of the numerical results.} Table~\ref{tab:summary} reports the mean convergence
rate and geometric means of the cost measures over the 33 test problems for the 18 methods.
Geometric means are used because the costs vary by several orders of magnitude across problems.

\begin{table}[!htbp]
\centering
\small
\caption{Mean convergence rate (\%) and geometric means of the cost measures over the 33 test problems for the 18 tested methods. avgSGev counts individual scenario gradients. \#100: number of problems on which all 100 runs succeeded. Lower is better for the cost columns.}
\label{tab:summary}
\begin{tabular}{llrrrrrrr}
\toprule
Line search & Method & Conv.\ (\%) & \#100 & avgIt & avgFev & avgGev & avgSGev & avgCPU (s)\\
\midrule
Standard Wolfe & FR & 98.4 & 31 & 4.1 & 12.8 & 7.1 & 173.8 & 0.0022\\
 & CD & 98.3 & 30 & 4.0 & 12.5 & 7.0 & 172.4 & 0.0022\\
 & DY & 95.8 & 22 & 9.4 & 52.2 & 15.1 & 371.2 & 0.0061\\
 & PRP & 98.4 & 30 & 3.9 & 11.1 & 7.0 & 172.0 & 0.0021\\
 & HS & 98.3 & 30 & 3.8 & 10.7 & 6.8 & 168.0 & 0.0021\\
 & GEN & 98.4 & 31 & 4.3 & 13.2 & 7.4 & 182.0 & 0.0024\\
\midrule
Strong Wolfe & FR & 97.3 & 26 & 11.5 & 52.7 & 35.7 & 879.1 & 0.0080\\
 & CD & 97.4 & 26 & 11.2 & 49.7 & 35.0 & 861.3 & 0.0078\\
 & DY & 93.0 & 19 & 21.0 & 135.9 & 55.1 & 1357.0 & 0.0157\\
 & PRP & 97.4 & 26 & 11.0 & 46.6 & 35.1 & 864.7 & 0.0078\\
 & HS & 97.4 & 26 & 11.0 & 46.7 & 35.2 & 868.1 & 0.0075\\
 & GEN & 97.3 & 27 & 11.3 & 48.8 & 34.7 & 856.2 & 0.0078\\
\midrule
LPP [36] & FR & 90.6 & 19 & 17.0 & 276.4 & 177.6 & 492.4 & 0.0367\\
 & CD & 91.7 & 20 & 10.3 & 200.4 & 120.1 & 336.9 & 0.0243\\
 & DY & 88.1 & 14 & 12.3 & 334.9 & 191.6 & 574.6 & 0.0374\\
 & mDY & 91.1 & 18 & 15.5 & 234.1 & 148.2 & 410.9 & 0.0320\\
 & PRP+ & 89.8 & 16 & 8.7 & 265.0 & 147.7 & 443.7 & 0.0297\\
 & HS+ & 89.4 & 13 & 9.9 & 307.5 & 165.7 & 501.9 & 0.0337\\
\bottomrule
\end{tabular}
\end{table}

The proposed methods with standard Wolfe searches converge in 95.8\%--98.4\% of the runs, and in
98.3\%--98.4\% for all parameters except DY. With strong Wolfe searches, the convergence rates are
93.0\%--97.4\%. The LPP methods reach 88.1\%--91.7\%. Standard Wolfe HS and PRP are the cheapest
methods: W-HS requires on average 3.8 iterations and 10.7 function evaluations, whereas the LPP
methods require 8.7--17.0 iterations and 200--335 function evaluations. The CPU time of the LPP
methods is about 10--18 times that of the standard Wolfe methods with FR, CD, PRP, HS and GEN, and
about 1.5--5 times that of the strong Wolfe methods. The number of individual scenario gradients is
the only measure in which LPP has a structural advantage, because an LPP model uses only the
gradients of the active scenarios, whereas the robust model uses all $mp$ gradients. Nevertheless,
the standard Wolfe methods except DY need fewer scenario gradients on average (168--182 against
337--575), while the strong Wolfe methods need more (856--1357). DY is the most expensive parameter
in both proposed families. SNAD4 is the most difficult problem, with convergence rates between 37\%
and 60\% for all methods. The detailed problem-wise results are given in the supplementary material.

\subsection{Proposed Methods with Standard Wolfe Searches versus LPP}

\begin{figure}[!htbp]
\centering
\includegraphics[width=0.86\textwidth]{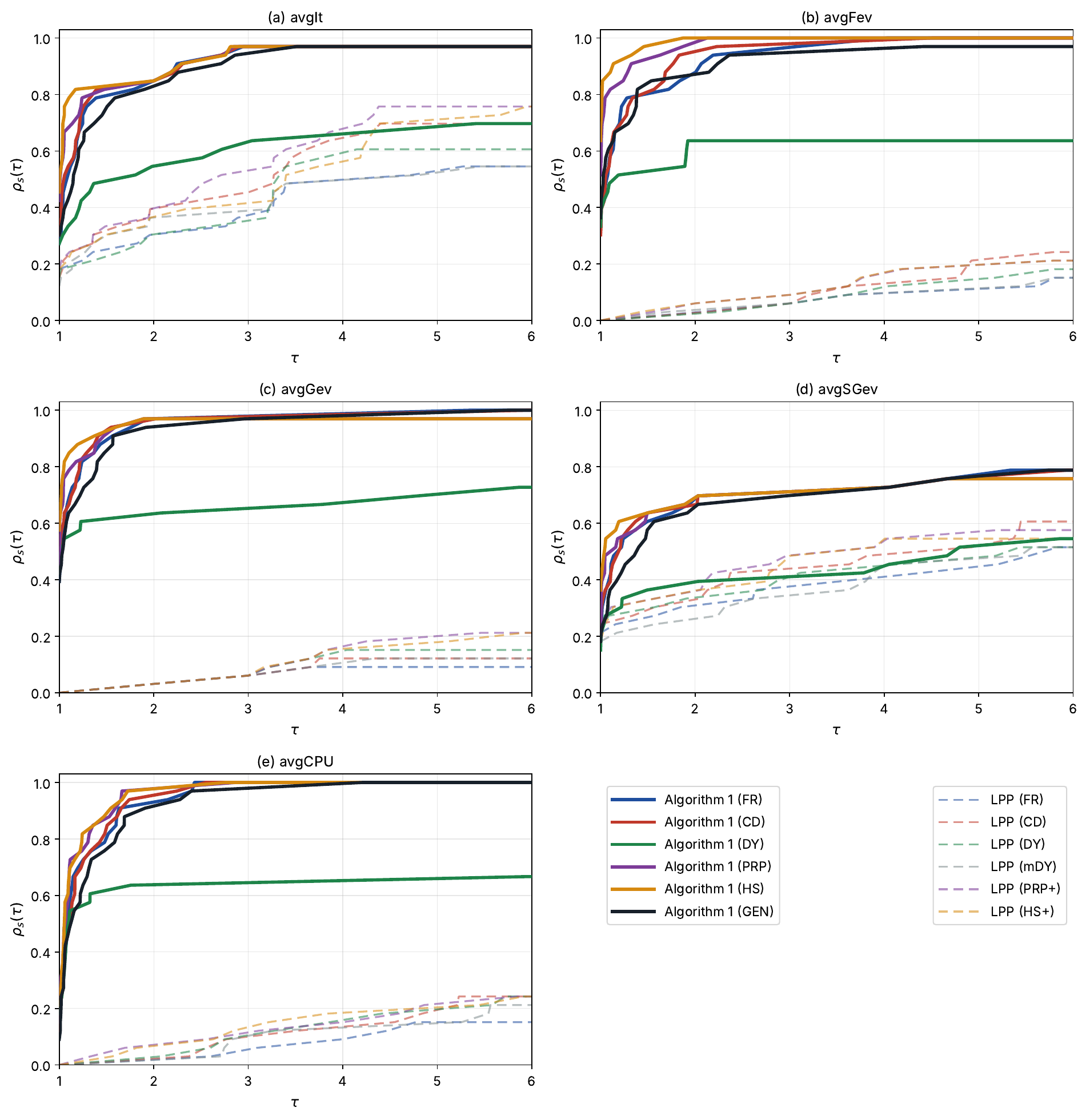}
\caption{Performance profiles of the cost measures for Algorithm~1 (Standard Wolfe) (solid lines)
and LPP~[36] (dashed lines) on the 33 test problems.}
\label{fig:E1cost}
\end{figure}

\begin{figure}[!htbp]
\centering
\includegraphics[width=0.86\textwidth]{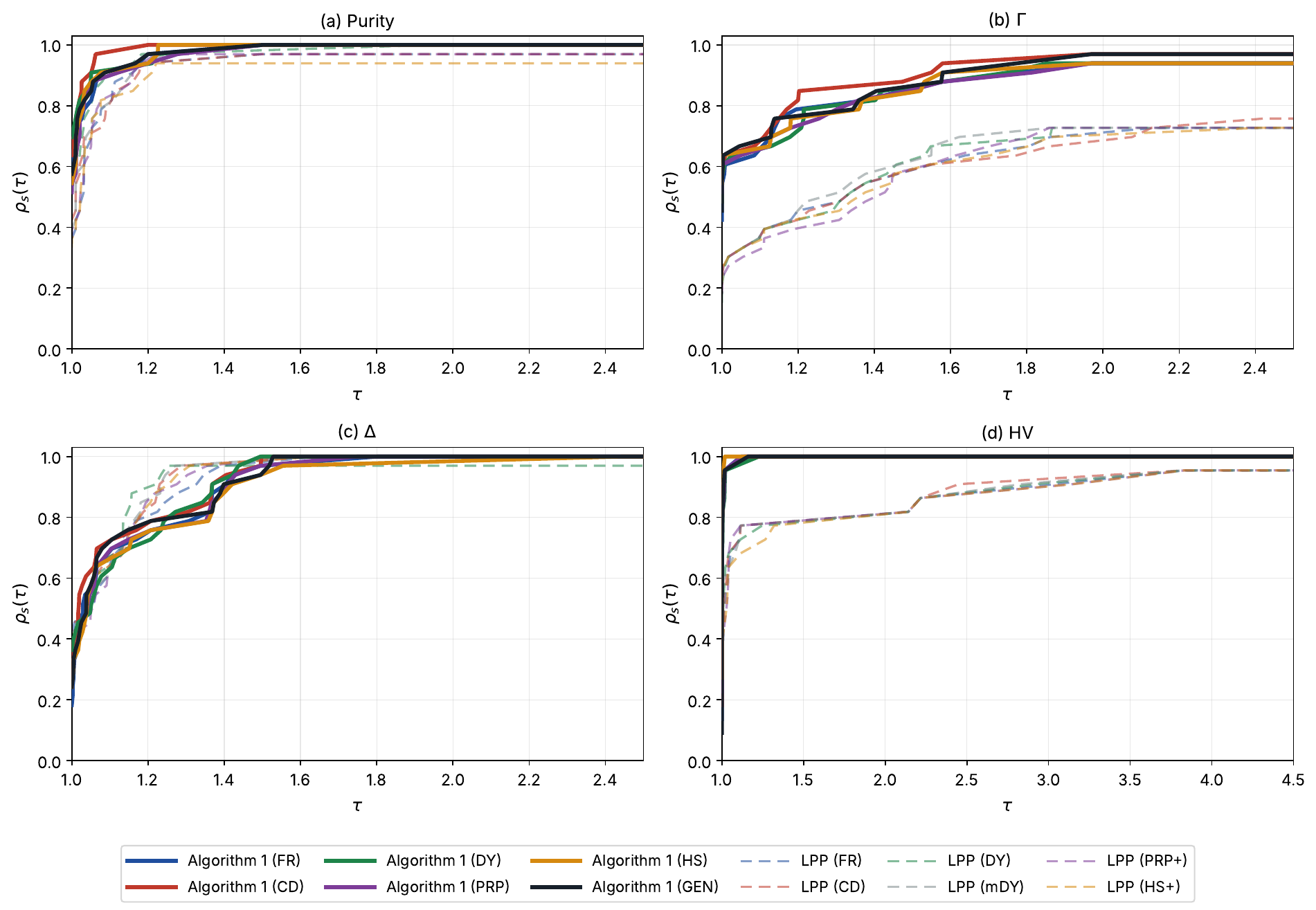}
\caption{Performance profiles of the front-quality measures for Algorithm~1 (Standard Wolfe) (solid
lines) and LPP~[36] (dashed lines).}
\label{fig:E1qual}
\end{figure}

Figures~\ref{fig:E1cost} and~\ref{fig:E1qual} show the performance profiles of the six proposed
standard Wolfe methods and the six LPP methods. Methods with the same parameter have the same colour;
Algorithm~1 is drawn with solid lines and LPP with dashed lines. The curves connect the values of
$\rho_s$ at the points where the profiles change. Tables~\ref{tab:E1rho1} and~\ref{tab:E1rho2} report $\rho_s(1)$ and
$\rho_s(2)$.

\begin{table}[!htbp]
\centering
\small
\setlength{\tabcolsep}{4pt}
\caption{Standard Wolfe methods vs.\ LPP methods [36]: fraction of problems on which each method is best or tied for best, $\rho_s(1)$.}
\label{tab:E1rho1}
\begin{tabular}{lrrrrrrrrr}
\toprule
Method & avgIt & avgFev & avgGev & avgSGev & avgCPU & Purity & $\Gamma$ & $\Delta$ & HV\\
\midrule
W-FR & 0.273 & 0.333 & 0.394 & 0.182 & 0.152 & 0.606 & 0.424 & 0.182 & 0.136\\
W-CD & 0.303 & 0.303 & 0.424 & 0.212 & 0.121 & 0.636 & 0.485 & 0.333 & 0.182\\
W-DY & 0.273 & 0.333 & 0.424 & 0.152 & 0.182 & \textbf{0.697} & 0.485 & \textbf{0.364} & \textbf{0.409}\\
W-PRP & 0.424 & 0.515 & 0.455 & 0.212 & \textbf{0.242} & 0.515 & 0.515 & 0.273 & 0.227\\
W-HS & \textbf{0.455} & \textbf{0.636} & \textbf{0.576} & \textbf{0.364} & 0.212 & 0.545 & \textbf{0.545} & 0.242 & 0.273\\
W-GEN & 0.303 & 0.364 & 0.394 & 0.182 & 0.091 & 0.576 & 0.455 & 0.242 & 0.091\\
LPP-FR & 0.182 & 0.000 & 0.000 & 0.212 & 0.000 & 0.364 & 0.182 & 0.242 & 0.091\\
LPP-CD & 0.152 & 0.000 & 0.000 & 0.242 & 0.000 & 0.424 & 0.182 & 0.333 & 0.091\\
LPP-DY & 0.152 & 0.000 & 0.000 & 0.212 & 0.000 & 0.515 & 0.152 & 0.273 & 0.182\\
LPP-mDY & 0.121 & 0.000 & 0.000 & 0.182 & 0.000 & 0.394 & 0.152 & 0.303 & 0.091\\
LPP-PRP+ & 0.182 & 0.000 & 0.000 & 0.242 & 0.000 & 0.364 & 0.182 & 0.242 & 0.136\\
LPP-HS+ & 0.182 & 0.000 & 0.000 & 0.182 & 0.000 & 0.333 & 0.212 & 0.242 & 0.091\\
\bottomrule
\end{tabular}
\end{table}
\begin{table}[!htbp]
\centering
\small
\setlength{\tabcolsep}{4pt}
\caption{Standard Wolfe methods vs.\ LPP methods [36]: fraction of problems on which each method is within a factor 2 of the best, $\rho_s(2)$.}
\label{tab:E1rho2}
\begin{tabular}{lrrrrrrrrr}
\toprule
Method & avgIt & avgFev & avgGev & avgSGev & avgCPU & Purity & $\Gamma$ & $\Delta$ & HV\\
\midrule
W-FR & \textbf{0.848} & 0.848 & \textbf{0.970} & \textbf{0.667} & 0.909 & \textbf{1.000} & 0.939 & \textbf{1.000} & \textbf{1.000}\\
W-CD & \textbf{0.848} & 0.939 & 0.939 & 0.636 & 0.939 & \textbf{1.000} & \textbf{0.970} & \textbf{1.000} & \textbf{1.000}\\
W-DY & 0.545 & 0.636 & 0.606 & 0.364 & 0.636 & \textbf{1.000} & 0.939 & \textbf{1.000} & \textbf{1.000}\\
W-PRP & 0.818 & 0.970 & \textbf{0.970} & \textbf{0.667} & \textbf{0.970} & \textbf{1.000} & 0.939 & \textbf{1.000} & \textbf{1.000}\\
W-HS & 0.818 & \textbf{1.000} & \textbf{0.970} & \textbf{0.667} & \textbf{0.970} & \textbf{1.000} & 0.939 & 0.970 & \textbf{1.000}\\
W-GEN & 0.818 & 0.848 & 0.939 & 0.636 & 0.909 & \textbf{1.000} & \textbf{0.970} & \textbf{1.000} & \textbf{1.000}\\
LPP-FR & 0.303 & 0.000 & 0.030 & 0.303 & 0.000 & 0.970 & 0.697 & \textbf{1.000} & 0.773\\
LPP-CD & 0.394 & 0.000 & 0.030 & 0.303 & 0.000 & 0.970 & 0.667 & \textbf{1.000} & 0.773\\
LPP-DY & 0.303 & 0.000 & 0.030 & 0.333 & 0.000 & \textbf{1.000} & 0.727 & 0.970 & 0.773\\
LPP-mDY & 0.364 & 0.030 & 0.030 & 0.242 & 0.000 & \textbf{1.000} & 0.727 & \textbf{1.000} & 0.773\\
LPP-PRP+ & 0.394 & 0.030 & 0.030 & 0.333 & 0.061 & 0.970 & 0.727 & \textbf{1.000} & 0.773\\
LPP-HS+ & 0.364 & 0.061 & 0.030 & 0.333 & 0.061 & 0.939 & 0.697 & \textbf{1.000} & 0.773\\
\bottomrule
\end{tabular}
\end{table}

\paragraph{Iterations, evaluations and CPU time.} The proposed methods dominate the LPP methods in
function evaluations, model evaluations and CPU time. In function evaluations, W-HS and W-PRP are
best or tied for best on 63.6\% and 51.5\% of the problems, and no LPP method is best on any problem;
the same holds for CPU time. At $\tau=2$, the standard Wolfe methods except DY reach 0.848--1.000 in
function evaluations and 0.909--0.970 in CPU time, whereas the LPP methods reach at most 0.061 in
both measures. The difference in iterations is smaller: W-HS and W-PRP are best on 45.5\% and 42.4\%
of the problems and the LPP methods on at most 18.2\%. Hence the main difference lies in the cost of
each iteration. The median number of function evaluations per iteration is 2.0 for W-PRP and W-HS,
but 13.7 for LPP-CD and 39.8 for LPP-PRP+. In scenario gradients, W-HS is best on 36.4\% of the
problems and the LPP methods on at most 24.2\%; at $\tau=2$ the values are 0.636--0.667 for the
proposed methods except DY and at most 0.333 for LPP. W-DY is the least efficient proposed method,
but its geometric means of function evaluations, model evaluations and CPU time are still well
below those of every LPP method.

\paragraph{Quality of the computed fronts.} The proposed methods give the better fronts. For
purity, W-DY (0.697) and W-CD (0.636) are best at $\tau=1$, followed by LPP-DY (0.515); the other
LPP methods reach 0.333--0.424. The largest difference is in $\Gamma$: the proposed methods are best
on 42.4\%--54.5\% of the problems and the LPP methods on at most 21.2\%; at $\tau=2$, the values are
0.939--0.970 and 0.667--0.727. For hypervolume, W-DY is best on 40.9\% of the bi-objective problems,
W-HS on 27.3\% and LPP-DY on 18.2\%; at $\tau=2$, every proposed method reaches 1.000 and every LPP
method 0.773. The $\Delta$ values are similar for all methods.

\subsection{Proposed Methods with Strong Wolfe Searches versus LPP}

\begin{figure}[!htbp]
\centering
\includegraphics[width=0.86\textwidth]{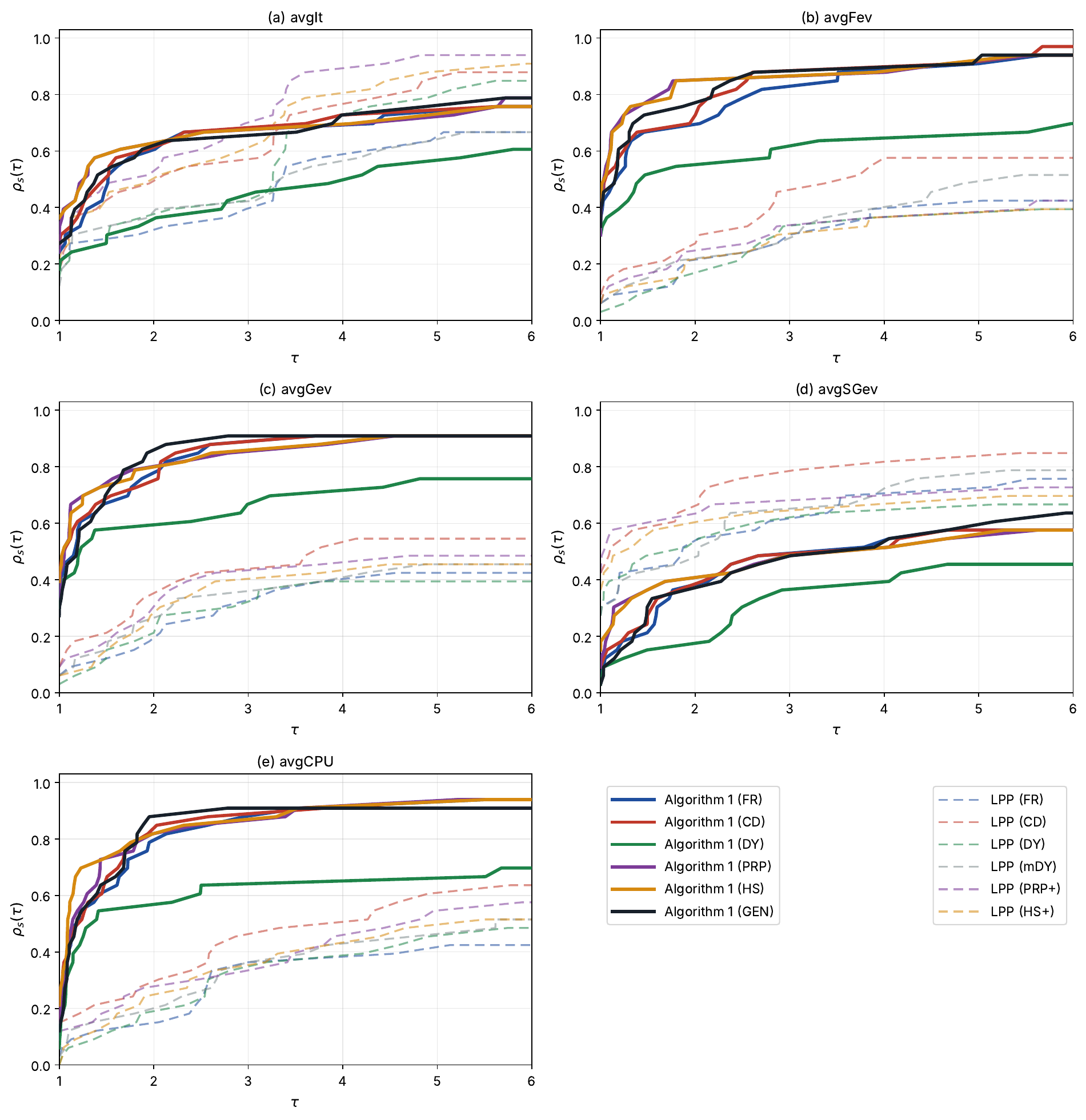}
\caption{Performance profiles of the cost measures for Algorithm~1 (Strong Wolfe) (solid lines)
and LPP~[36] (dashed lines) on the 33 test problems.}
\label{fig:E2cost}
\end{figure}

\begin{figure}[!htbp]
\centering
\includegraphics[width=0.86\textwidth]{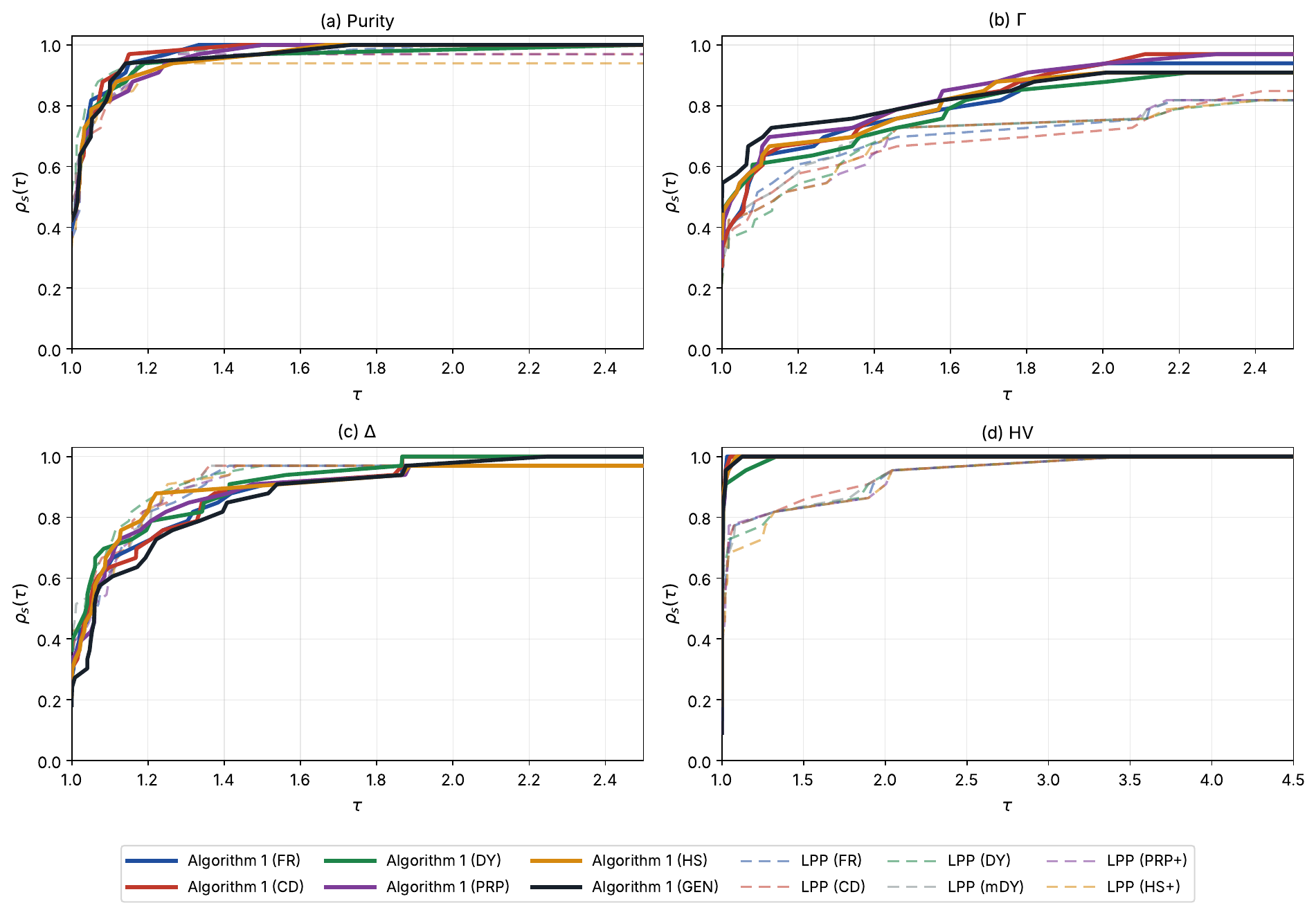}
\caption{Performance profiles of the front-quality measures for Algorithm~1 (Strong Wolfe) (solid
lines) and LPP~[36] (dashed lines).}
\label{fig:E2qual}
\end{figure}

The LPP methods use strong Wolfe searches, as in~[36]. Figures~\ref{fig:E2cost}
and~\ref{fig:E2qual} and Tables~\ref{tab:E2rho1} and~\ref{tab:E2rho2} therefore compare them with
the proposed strong Wolfe methods.

\begin{table}[!htbp]
\centering
\small
\setlength{\tabcolsep}{4pt}
\caption{Strong Wolfe methods vs.\ LPP methods [36]: $\rho_s(1)$.}
\label{tab:E2rho1}
\begin{tabular}{lrrrrrrrrr}
\toprule
Method & avgIt & avgFev & avgGev & avgSGev & avgCPU & Purity & $\Gamma$ & $\Delta$ & HV\\
\midrule
SW-FR & 0.242 & 0.333 & 0.333 & 0.061 & 0.091 & 0.394 & 0.273 & 0.242 & 0.136\\
SW-CD & 0.273 & 0.364 & \textbf{0.394} & 0.091 & 0.152 & 0.424 & 0.273 & 0.273 & \textbf{0.227}\\
SW-DY & 0.182 & 0.303 & 0.303 & 0.030 & 0.061 & 0.424 & 0.394 & \textbf{0.364} & \textbf{0.227}\\
SW-PRP & 0.242 & 0.303 & 0.333 & 0.091 & 0.152 & 0.424 & 0.303 & 0.242 & 0.091\\
SW-HS & \textbf{0.364} & \textbf{0.424} & \textbf{0.394} & 0.152 & \textbf{0.212} & 0.424 & 0.364 & 0.212 & 0.182\\
SW-GEN & 0.273 & 0.333 & 0.273 & 0.030 & 0.121 & 0.424 & \textbf{0.455} & 0.182 & 0.091\\
LPP-FR & 0.212 & 0.061 & 0.061 & 0.273 & 0.030 & 0.364 & 0.242 & 0.242 & 0.091\\
LPP-CD & 0.182 & 0.091 & 0.091 & \textbf{0.424} & 0.091 & 0.424 & 0.212 & 0.242 & 0.136\\
LPP-DY & 0.152 & 0.030 & 0.030 & 0.273 & 0.000 & \textbf{0.515} & 0.212 & 0.273 & 0.182\\
LPP-mDY & 0.121 & 0.061 & 0.061 & 0.273 & 0.030 & 0.485 & 0.242 & 0.303 & 0.136\\
LPP-PRP+ & 0.242 & 0.061 & 0.091 & \textbf{0.424} & 0.061 & 0.364 & 0.273 & 0.212 & 0.136\\
LPP-HS+ & 0.212 & 0.061 & 0.061 & 0.364 & 0.000 & 0.333 & 0.273 & 0.242 & 0.091\\
\bottomrule
\end{tabular}
\end{table}
\begin{table}[!htbp]
\centering
\small
\setlength{\tabcolsep}{4pt}
\caption{Strong Wolfe methods vs.\ LPP methods [36]: $\rho_s(2)$.}
\label{tab:E2rho2}
\begin{tabular}{lrrrrrrrrr}
\toprule
Method & avgIt & avgFev & avgGev & avgSGev & avgCPU & Purity & $\Gamma$ & $\Delta$ & HV\\
\midrule
SW-FR & 0.576 & 0.667 & 0.758 & 0.364 & 0.788 & \textbf{1.000} & \textbf{0.909} & 0.970 & \textbf{1.000}\\
SW-CD & \textbf{0.606} & 0.697 & 0.727 & 0.364 & 0.818 & \textbf{1.000} & \textbf{0.909} & \textbf{1.000} & \textbf{1.000}\\
SW-DY & 0.333 & 0.545 & 0.576 & 0.152 & 0.545 & 0.970 & 0.848 & \textbf{1.000} & \textbf{1.000}\\
SW-PRP & \textbf{0.606} & \textbf{0.848} & 0.788 & 0.394 & 0.818 & \textbf{1.000} & \textbf{0.909} & 0.970 & \textbf{1.000}\\
SW-HS & \textbf{0.606} & \textbf{0.848} & 0.788 & 0.394 & 0.818 & \textbf{1.000} & 0.879 & 0.970 & \textbf{1.000}\\
SW-GEN & \textbf{0.606} & 0.758 & \textbf{0.848} & 0.364 & \textbf{0.879} & \textbf{1.000} & 0.879 & 0.970 & \textbf{1.000}\\
LPP-FR & 0.303 & 0.212 & 0.182 & 0.515 & 0.121 & \textbf{1.000} & 0.727 & 0.970 & 0.909\\
LPP-CD & 0.485 & 0.242 & 0.333 & \textbf{0.636} & 0.273 & 0.970 & 0.697 & 0.970 & 0.909\\
LPP-DY & 0.364 & 0.152 & 0.182 & 0.515 & 0.182 & \textbf{1.000} & 0.727 & 0.970 & 0.909\\
LPP-mDY & 0.364 & 0.212 & 0.242 & 0.455 & 0.182 & \textbf{1.000} & 0.727 & 0.970 & 0.909\\
LPP-PRP+ & 0.515 & 0.242 & 0.303 & 0.606 & 0.273 & 0.970 & 0.727 & 0.970 & 0.864\\
LPP-HS+ & 0.485 & 0.212 & 0.273 & 0.576 & 0.242 & 0.939 & 0.727 & 0.970 & 0.864\\
\bottomrule
\end{tabular}
\end{table}

The proposed strong Wolfe methods are more expensive than the standard Wolfe methods, so the
differences are smaller in this comparison, but they still favour the proposed methods in most
measures. In function evaluations, SW-HS and SW-CD are best on 42.4\% and 36.4\% of the problems and
the LPP methods on at most 9.1\%; at $\tau=2$, SW-PRP and SW-HS reach 0.848 and the LPP methods at
most 0.242. In CPU time, the values at $\tau=2$ are 0.788--0.879 for the proposed methods except DY
and at most 0.273 for LPP. In iterations, the methods are closer: at $\tau=2$, the proposed methods
except DY reach 0.576--0.606 and LPP-PRP+ 0.515. The LPP methods are better in scenario gradients:
LPP-CD and LPP-PRP+ are best on 42.4\% of the problems, compared with at most 15.2\% for the proposed
strong Wolfe methods. This is expected, since each strong Wolfe trial step that satisfies the
sufficient-decrease condition needs a robust model with all $mp$ gradients, whereas LPP needs only
the active gradients. The front measures are close in this comparison. LPP-DY has the highest purity
at $\tau=1$ (0.515), while the proposed methods are better in $\Gamma$ (up to 0.455 at $\tau=1$
against at most 0.273, and 0.848--0.909 against 0.697--0.727 at $\tau=2$) and in hypervolume at
$\tau=2$ (1.000 against 0.864--0.909).

\subsection{Matched-Parameter Comparison and the Effect of Non-smoothness}

Table~\ref{tab:pairs} compares each LPP method with the proposed method that uses the corresponding
parameter.

\begin{table}[!htbp]
\centering
\small
\caption{Matched-parameter comparison of the proposed methods with the LPP methods [36]: number of problems (out of 33) on which the proposed method is better/tied/worse. Conv: higher is better; other columns: lower is better. CPU times that differ by less than 2\% are counted as ties.}
\label{tab:pairs}
\begin{tabular}{llcccccc}
\toprule
Proposed & LPP & Conv. & avgIt & avgFev & avgGev & avgSGev & avgCPU\\
\midrule
W-FR & LPP-FR & 14/19/0 & 24/1/8 & 33/0/0 & 33/0/0 & 21/0/12 & 33/0/0\\
SW-FR & LPP-FR & 13/16/4 & 23/0/10 & 28/0/5 & 28/0/5 & 11/0/22 & 29/0/4\\
W-CD & LPP-CD & 13/20/0 & 24/1/8 & 33/0/0 & 33/0/0 & 20/0/13 & 33/0/0\\
SW-CD & LPP-CD & 11/19/3 & 19/0/14 & 27/0/6 & 26/0/7 & 9/0/24 & 25/0/8\\
W-DY & LPP-DY & 15/12/6 & 19/1/13 & 26/0/7 & 32/0/1 & 18/0/15 & 27/2/4\\
SW-DY & LPP-DY & 12/14/7 & 11/0/22 & 23/0/10 & 26/0/7 & 9/0/24 & 22/0/11\\
W-PRP & LPP-PRP+ & 17/16/0 & 25/1/7 & 33/0/0 & 32/0/1 & 21/0/12 & 32/0/1\\
SW-PRP & LPP-PRP+ & 15/15/3 & 16/0/17 & 28/0/5 & 27/0/6 & 8/0/25 & 25/0/8\\
W-HS & LPP-HS+ & 20/13/0 & 26/1/6 & 33/0/0 & 32/0/1 & 20/0/13 & 32/0/1\\
SW-HS & LPP-HS+ & 17/14/2 & 17/0/16 & 27/0/6 & 26/0/7 & 8/0/25 & 26/0/7\\
\bottomrule
\end{tabular}
\end{table}

\paragraph{Reliability and cost.} Each standard Wolfe method has a higher convergence rate than the
corresponding LPP method on 13--20 problems and a lower one on none, except for DY (6 problems).
The strong Wolfe methods have a higher convergence rate on 11--17 problems and a lower one on 2--7
problems. The largest differences occur on SNAD15 (99\% for W-PRP versus 8\% for LPP-PRP+), SP4
(100\% versus 34\%), DNX2 (94\% versus 67\%) and SNAD13 (100\% versus 76\%). In function
evaluations, the standard Wolfe methods except DY are better than the corresponding LPP methods on
all 33 problems (W-DY on 26), and the strong Wolfe methods on 23--28 problems. In scenario
gradients, the standard Wolfe methods are better on 18--21 problems, whereas the strong Wolfe
methods are better on only 8--11.

\paragraph{Effect of non-smooth worst-case objectives.} To explain these differences, we checked,
at every point computed by W-PRP, whether some $F_j$ has two active scenarios with different
gradients, that is, whether $F$ is non-smooth there. Table~\ref{tab:kinks} lists the problems on
which this is the case for at least half of the computed points.

\begin{table}[!htbp]
\centering
\small
\caption{Problems on which at least half of the computed robust critical points are non-smooth points of $F$ (some $F_j$ has two active scenarios with different gradients). kink: percentage of such points among the successful W-PRP runs. Conv.\ in \%, avgFev averaged over the 100 runs.}
\label{tab:kinks}
\begin{tabular}{lrrrrrrr}
\toprule
 & & \multicolumn{3}{c}{Conv.\ (\%)} & \multicolumn{3}{c}{avgFev}\\ \cmidrule(lr){3-5}\cmidrule(lr){6-8}
Problem & kink (\%) & W-PRP & SW-PRP & LPP-PRP+ & W-PRP & SW-PRP & LPP-PRP+\\
\midrule
SNAD1 & 100 & 100 & 97 & 98 & 4.2 & 825.8 & 474.9\\
SNAD2 & 83 & 100 & 100 & 100 & 2.0 & 14.7 & 56.8\\
SNAD4 & 53 & 53 & 60 & 43 & 6395.0 & 7689.7 & 10324.0\\
SNAD11 & 55 & 100 & 100 & 95 & 28.4 & 45.3 & 1113.5\\
SNAD15 & 93 & 99 & 97 & 8 & 575.7 & 904.1 & 18598.9\\
DNX7 & 94 & 100 & 100 & 96 & 2.0 & 2.0 & 878.0\\
BQC1 & 85 & 100 & 100 & 100 & 2.0 & 2.0 & 57.7\\
SP2 & 99 & 100 & 100 & 99 & 9.1 & 59.2 & 303.0\\
SP4 & 73 & 100 & 100 & 34 & 16.8 & 349.1 & 13293.3\\
\bottomrule
\end{tabular}
\end{table}

On these problems, the robust critical points lie on kinks of $F$. Since $\Phi(x,\cdot)$ uses only
the active scenarios, the LPP direction ignores scenarios that become active after a short step,
and the strong Wolfe curvature condition cannot be satisfied when the active scenario changes
inside the search interval: the slope of $F$ along the line jumps from a negative to a positive
value. The search then uses all 60 trials and returns the fall-back step, which is short. We
counted these fall-back steps on the first 10 starting points of eight problems: for LPP-PRP+, 36\%
(SNAD1), 82\% (SNAD11), 95\% (DNX7), 99\% (SNAD15), 68\% (SNAD3), 72\% (SNAD13), 61\% (SP2) and
97\% (SP4) of all line searches ended with the fall-back step, whereas for W-PRP every line search
found a robust Wolfe step. Consequently, LPP-PRP+ needs 475 function evaluations on SNAD1, 878 on
DNX7, 1114 on SNAD11 and 13\,293 on SP4, whereas W-PRP needs between 2.0 and 28.4; on SNAD15 and SP4,
LPP-PRP+ converges in only 8\% and 34\% of the runs. The termination reasons confirm this behaviour.
Of the 3300 runs of each LPP method, only 350 stop by the LPP stationarity test; 2558--2675 runs stop
because the monitored robust measure reaches the tolerance, and 265--384 exhaust the evaluation
budget. In contrast, the standard Wolfe methods stop by their own test in 3160--3247 runs. The
affine-gap model $\Psi$ includes the nearly active scenarios through the gap terms
$H_j(x,\xi)-F_j(x)$. It therefore anticipates the change of the active scenario and allows the
Wolfe search to find acceptable steps. This is precisely the situation for which the robust Wolfe
conditions and the Zoutendijk-type analysis of Section~3 were developed. Table~\ref{tab:kinks} also
shows that the two-sided strong Wolfe condition can be expensive for the proposed methods at kinks
(SW-PRP needs 826 function evaluations on SNAD1 and 349 on SP4), which is a further reason to prefer
the standard Wolfe search.

The LPP methods are also less efficient on some problems whose computed solutions are smooth points
of $F$, for example SNAD3 and SNAD13. On these problems the active scenario changes along the path
of the iterates, and the same line-search difficulty occurs before the solution is reached, as the
fall-back rates above show. On problems in which the worst-case scenario does not change (DNX1,
DNX3, DNX4 and DNX5, where the uncertainty only shifts the objectives), all methods converge in
every run.

\paragraph{Large uncertainty sets.} The new problems SP1--SP5 have 200--500 scenarios. On all of
them, the proposed methods converge in every run, and W-PRP needs only 4.2--16.8 function
evaluations on average. LPP-PRP+ converges in 99\%--100\% of the runs on SP1, SP2, SP3 and SP5, but
needs 52--303 function evaluations; on SP4, whose 400 scenarios are scattered in $\mathbb R^5$, it
converges in only 34\% of the runs. A large uncertainty set therefore does not prevent the proposed
methods from being efficient, although every robust model evaluation requires $mp$ gradients (up to
1000 for SP5).

\subsection{Pareto-Front Comparison for Each Conjugate Gradient Variant}\label{sec:frontcomp}

\begin{figure}[!htbp]
\centering
\includegraphics[width=\textwidth]{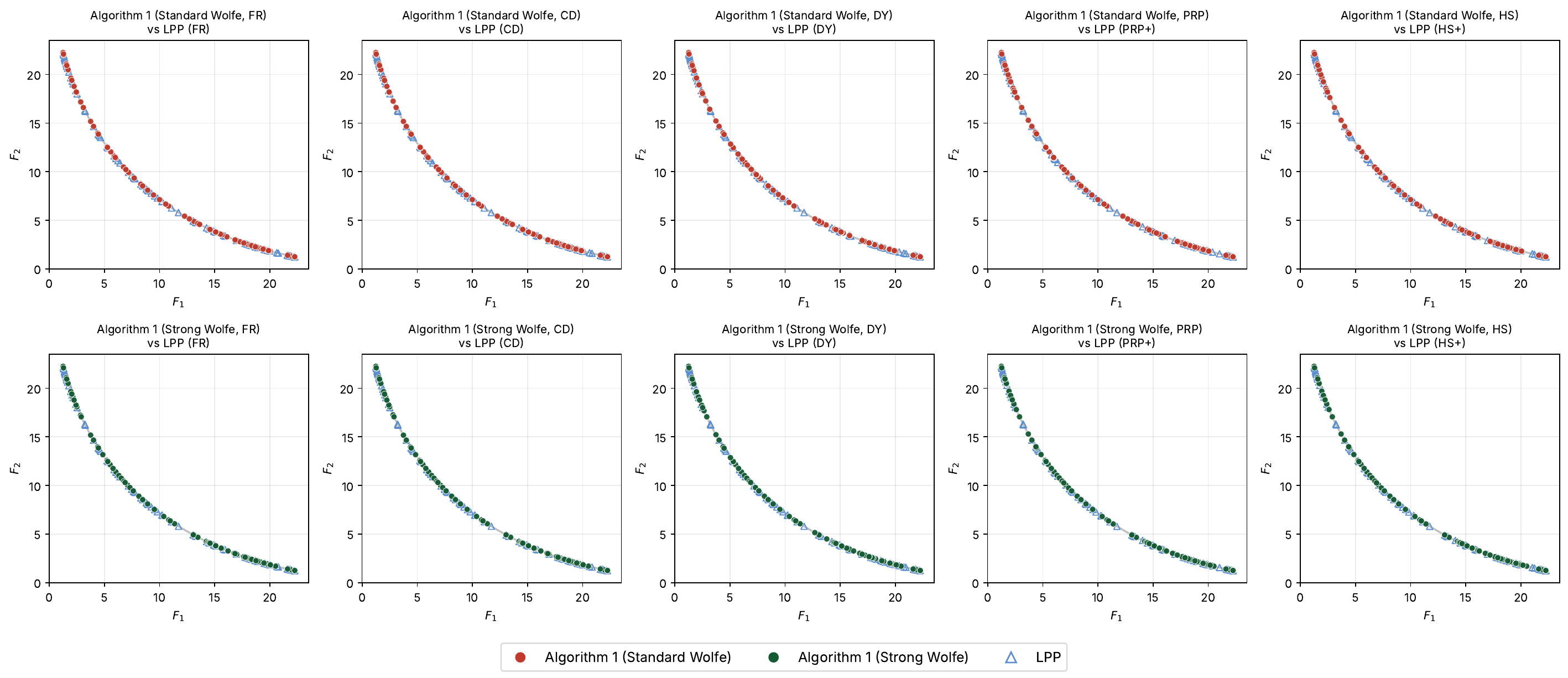}
\caption{Pareto-front comparison for each conjugate gradient variant: Algorithm~1 (Standard Wolfe)
(first row, red) and Algorithm~1 (Strong Wolfe) (second row, green) versus LPP [36] (open triangles).
Grey curve: reference front (bi-objective problems with $n\le2$). Problem SP1 ($m=2$, $n=2$, $p=200$).}
\label{fig:fvSP1}
\end{figure}

\begin{figure}[!htbp]
\centering
\includegraphics[width=\textwidth]{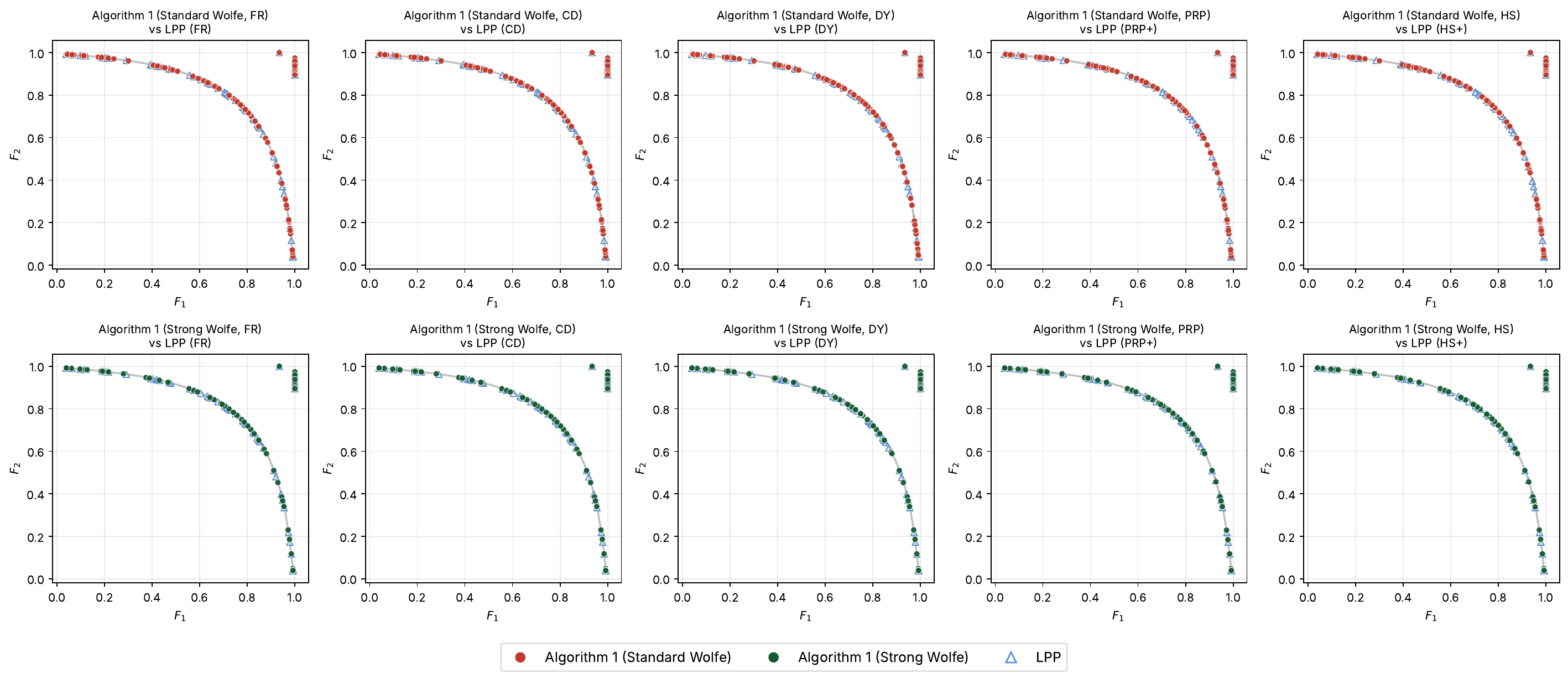}
\caption{Pareto-front comparison for each conjugate gradient variant: Algorithm~1 (Standard Wolfe)
(first row, red) and Algorithm~1 (Strong Wolfe) (second row, green) versus LPP [36] (open triangles).
Grey curve: reference front (bi-objective problems with $n\le2$). Problem SP2 ($m=2$, $n=2$, $p=250$).}
\label{fig:fvSP2}
\end{figure}

\begin{figure}[!htbp]
\centering
\includegraphics[width=\textwidth]{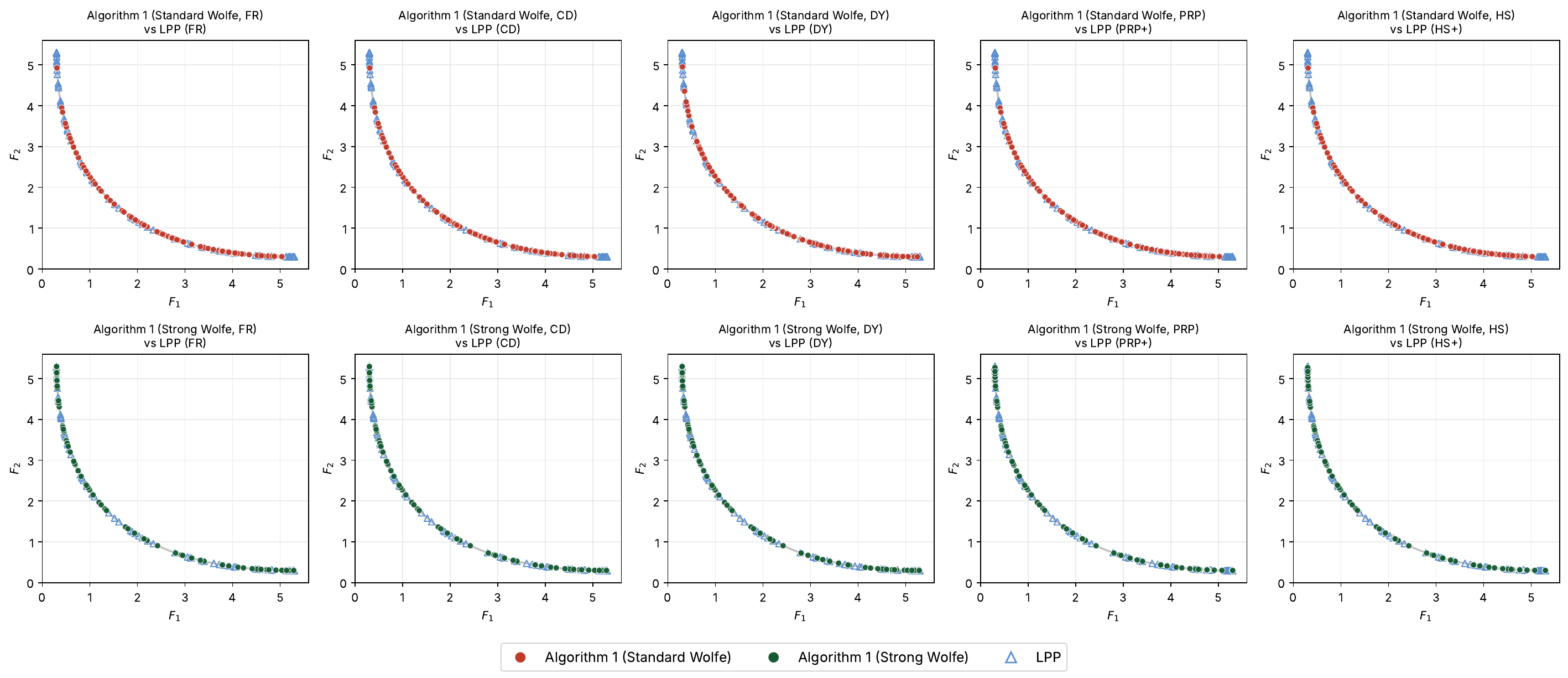}
\caption{Pareto-front comparison for each conjugate gradient variant: Algorithm~1 (Standard Wolfe)
(first row, red) and Algorithm~1 (Strong Wolfe) (second row, green) versus LPP [36] (open triangles).
Grey curve: reference front (bi-objective problems with $n\le2$). Problem SP3 ($m=2$, $n=2$, $p=300$).}
\label{fig:fvSP3}
\end{figure}

\begin{figure}[!htbp]
\centering
\includegraphics[width=\textwidth]{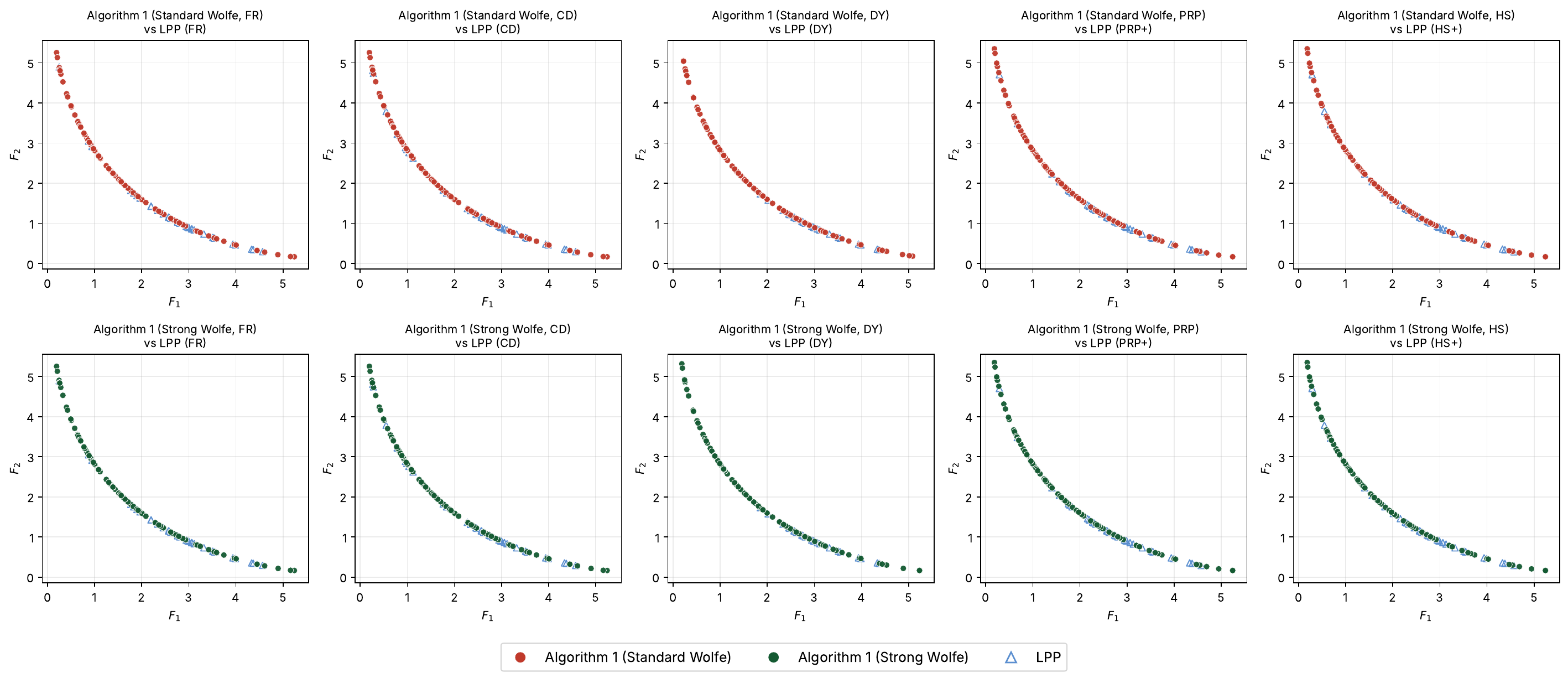}
\caption{Pareto-front comparison for each conjugate gradient variant: Algorithm~1 (Standard Wolfe)
(first row, red) and Algorithm~1 (Strong Wolfe) (second row, green) versus LPP [36] (open triangles).
Grey curve: reference front (bi-objective problems with $n\le2$). Problem SP4 ($m=2$, $n=5$, $p=400$; no reference front since $n>2$).}
\label{fig:fvSP4}
\end{figure}

\begin{figure}[!htbp]
\centering
\includegraphics[width=\textwidth]{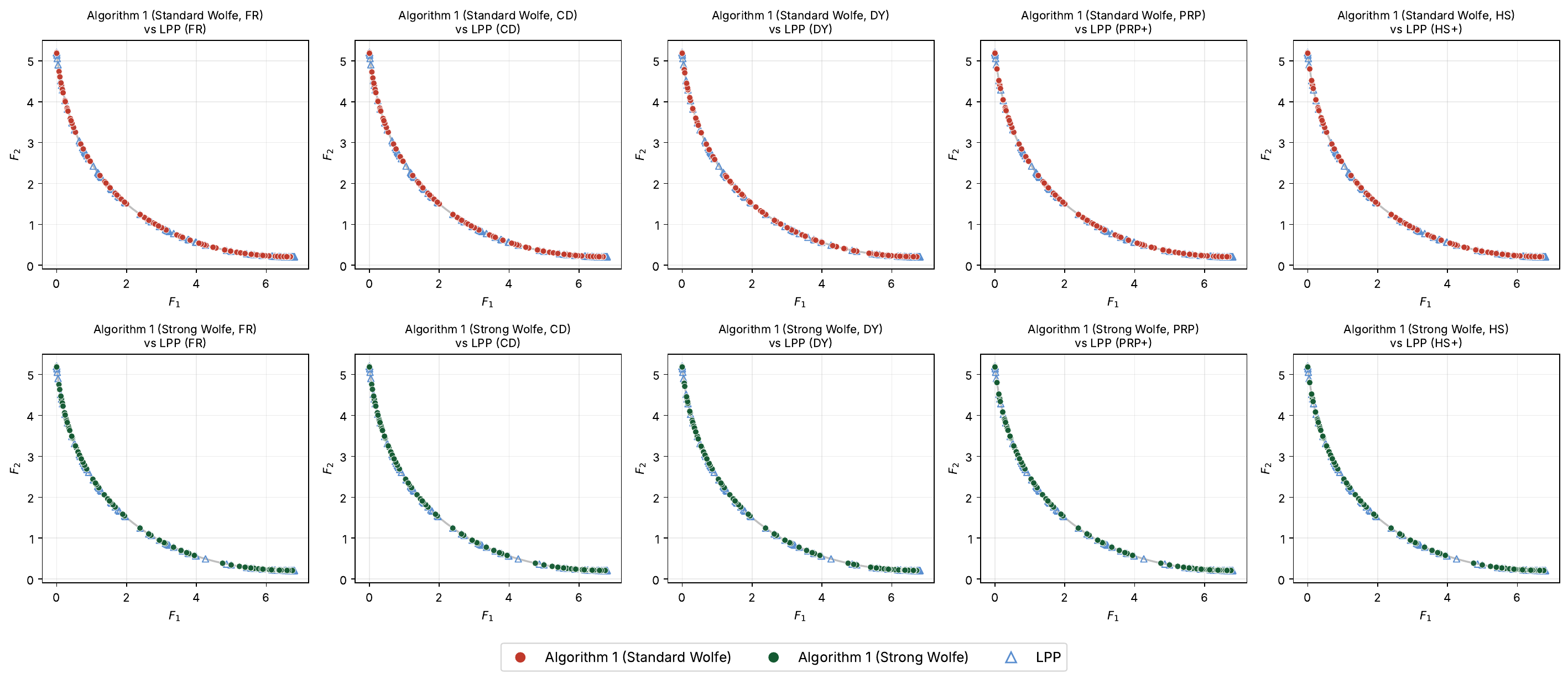}
\caption{Pareto-front comparison for each conjugate gradient variant: Algorithm~1 (Standard Wolfe)
(first row, red) and Algorithm~1 (Strong Wolfe) (second row, green) versus LPP [36] (open triangles).
Grey curve: reference front (bi-objective problems with $n\le2$). Problem SP5 ($m=2$, $n=2$, $p=500$).}
\label{fig:fvSP5}
\end{figure}

\begin{figure}[!htbp]
\centering
\includegraphics[width=\textwidth]{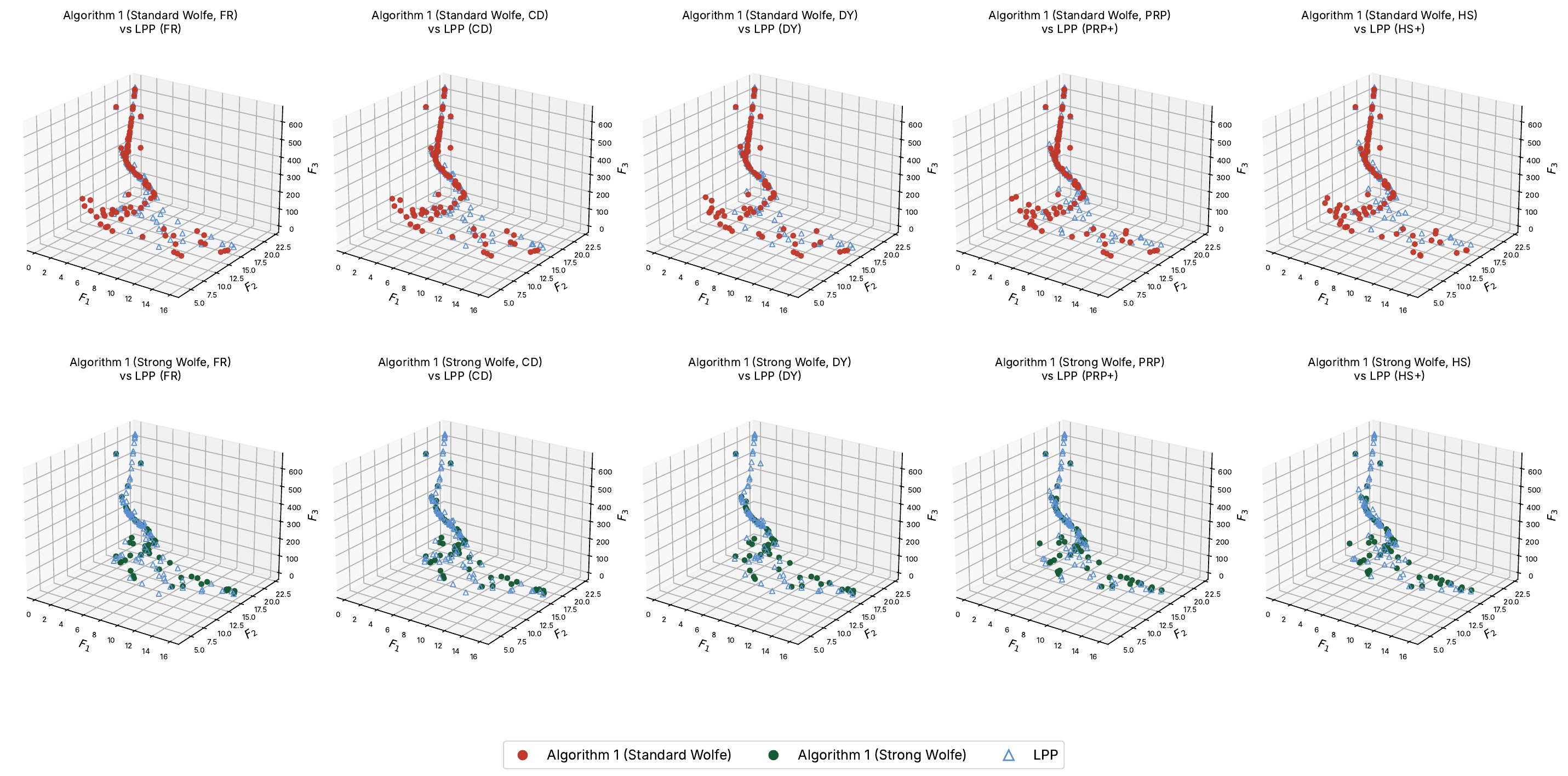}
\caption{Pareto-front comparison for each conjugate gradient variant: Algorithm~1 (Standard Wolfe)
(first row, red) and Algorithm~1 (Strong Wolfe) (second row, green) versus LPP [36] (open triangles).
Grey curve: reference front (bi-objective problems with $n\le2$). Problem SNAD7 ($m=3$, $n=3$, $p=3$).}
\label{fig:fvSNAD7}
\end{figure}

\begin{figure}[!htbp]
\centering
\includegraphics[width=\textwidth]{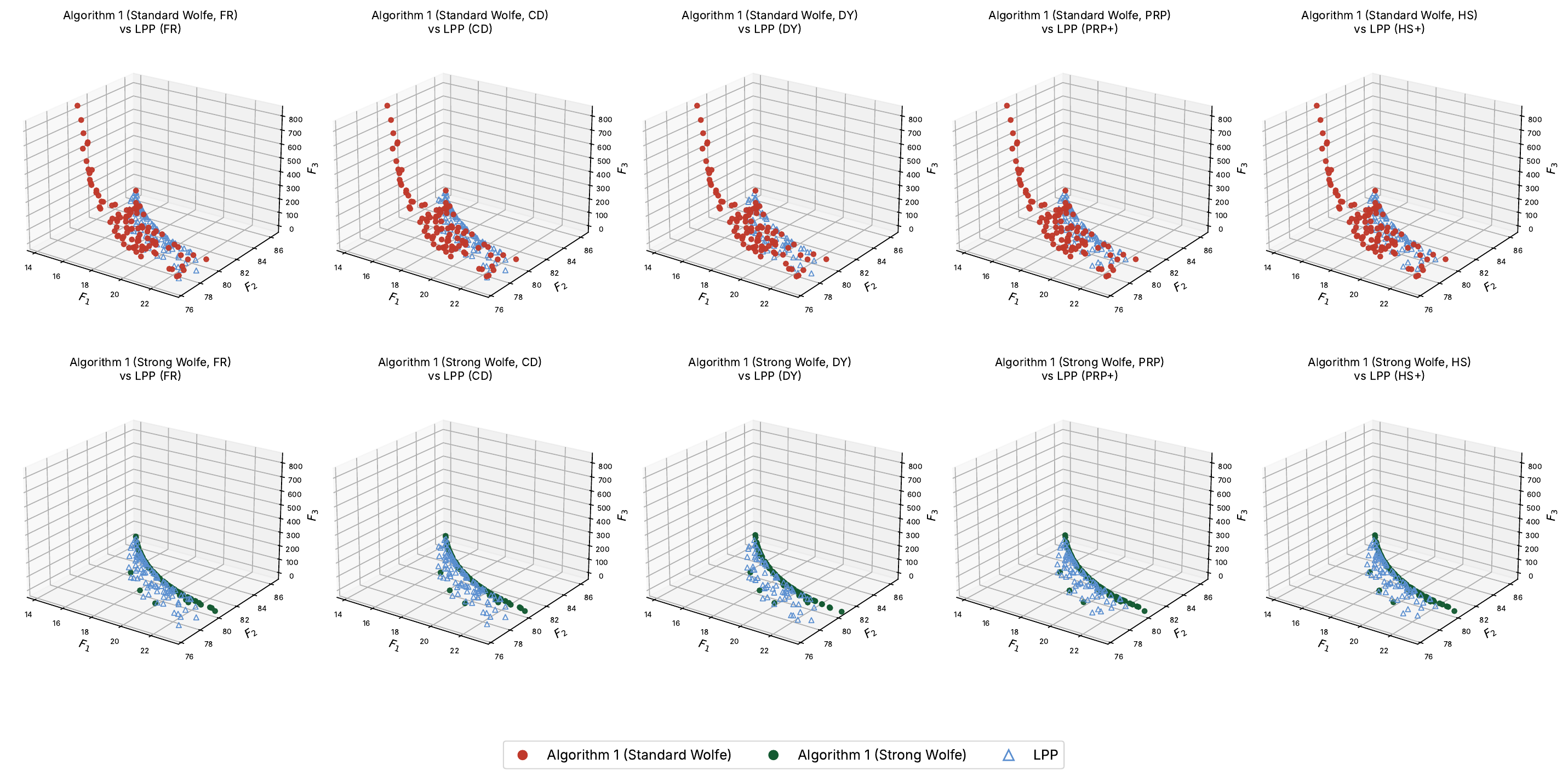}
\caption{Pareto-front comparison for each conjugate gradient variant: Algorithm~1 (Standard Wolfe)
(first row, red) and Algorithm~1 (Strong Wolfe) (second row, green) versus LPP [36] (open triangles).
Grey curve: reference front (bi-objective problems with $n\le2$). Problem SNAD16 ($m=3$, $n=3$, $p=3$).}
\label{fig:fvSNAD16}
\end{figure}

We now compare the Pareto fronts computed by the proposed methods, with both standard and strong
Wolfe searches, and by the existing methods for every conjugate gradient variant. We consider the five new problems SP1--SP5 with large uncertainty sets
and two three-objective problems, SNAD7 (nonconvex) and SNAD16 (convex). For each problem,
Figures~\ref{fig:fvSP1}--\ref{fig:fvSNAD16} contain one column per variant (FR, CD, DY, PRP/PRP+,
HS/HS+). The first row compares Algorithm~1 (Standard Wolfe) (red circles) and the second row
Algorithm~1 (Strong Wolfe) (green circles) with LPP with the same parameter (open triangles). In each panel, the
values $F(x^*)$ of the successful runs of both methods are shown together; for the bi-objective problems with $n\le2$, the grey
curve is the reference front of Section~\ref{subsec:impl}. Table~\ref{tab:fv} reports the number of
successful runs and, where a reference front is available, the hypervolume ratio and the IGD for
W-$\ast$, SW-$\ast$ and LPP-$\ast$.

\begin{table}[!htbp]
\centering
\footnotesize
\setlength{\tabcolsep}{3pt}
\caption{Pareto-front comparison of the proposed methods with standard Wolfe (W-$\ast$) and strong Wolfe (SW-$\ast$) searches and the existing methods (LPP-$\ast$ [36]) for each conjugate gradient variant. Each cell gives W / SW / LPP. succ.: successful runs out of 100; HVr: hypervolume ratio with respect to the reference front; IGD: inverted generational distance (normalised). HVr and IGD are given for the bi-objective problems with $n\le 2$.}
\label{tab:fv}
\resizebox{\textwidth}{!}{%
\begin{tabular}{llccccc}
\toprule
Problem & Measure & FR & CD & DY & PRP / PRP+ & HS / HS+\\
\midrule
SP1 & succ. & 100 / 100 / 100 & 100 / 100 / 100 & 100 / 100 / 100 & 100 / 100 / 100 & 100 / 100 / 99\\
 & HVr & 0.9891 / 0.9894 / 0.9887 & 0.9891 / 0.9894 / 0.9889 & 0.9885 / 0.9901 / 0.9889 & 0.9888 / 0.9897 / 0.9892 & 0.9888 / 0.9897 / 0.9891\\
 & IGD & 0.0096 / 0.0093 / 0.0098 & 0.0096 / 0.0093 / 0.0097 & 0.0100 / 0.0088 / 0.0096 & 0.0098 / 0.0090 / 0.0095 & 0.0098 / 0.0090 / 0.0097\\
\midrule
SP2 & succ. & 100 / 100 / 100 & 100 / 100 / 100 & 100 / 100 / 98 & 100 / 100 / 99 & 100 / 100 / 99\\
 & HVr & 0.9860 / 0.9811 / 0.9783 & 0.9860 / 0.9812 / 0.9784 & 0.9870 / 0.9794 / 0.9788 & 0.9864 / 0.9808 / 0.9807 & 0.9838 / 0.9811 / 0.9807\\
 & IGD & 0.0111 / 0.0137 / 0.0149 & 0.0111 / 0.0137 / 0.0149 & 0.0106 / 0.0145 / 0.0147 & 0.0107 / 0.0138 / 0.0141 & 0.0122 / 0.0137 / 0.0141\\
\midrule
SP3 & succ. & 100 / 100 / 98 & 100 / 100 / 99 & 100 / 100 / 99 & 100 / 100 / 100 & 100 / 100 / 100\\
 & HVr & 0.9932 / 0.9900 / 0.9888 & 0.9932 / 0.9900 / 0.9888 & 0.9944 / 0.9902 / 0.9889 & 0.9933 / 0.9901 / 0.9889 & 0.9933 / 0.9901 / 0.9889\\
 & IGD & 0.0122 / 0.0113 / 0.0127 & 0.0122 / 0.0113 / 0.0127 & 0.0092 / 0.0110 / 0.0127 & 0.0121 / 0.0114 / 0.0127 & 0.0121 / 0.0114 / 0.0127\\
\midrule
SP4 & succ. & 100 / 100 / 31 & 100 / 100 / 36 & 100 / 100 / 23 & 100 / 100 / 34 & 100 / 100 / 33\\
\midrule
SP5 & succ. & 100 / 100 / 99 & 100 / 100 / 100 & 100 / 100 / 100 & 100 / 100 / 99 & 100 / 100 / 99\\
 & HVr & 0.9921 / 0.9905 / 0.9900 & 0.9921 / 0.9905 / 0.9903 & 0.9925 / 0.9903 / 0.9903 & 0.9920 / 0.9903 / 0.9900 & 0.9920 / 0.9903 / 0.9900\\
 & IGD & 0.0084 / 0.0099 / 0.0112 & 0.0084 / 0.0099 / 0.0110 & 0.0086 / 0.0103 / 0.0110 & 0.0086 / 0.0102 / 0.0113 & 0.0086 / 0.0102 / 0.0113\\
\midrule
SNAD7 & succ. & 100 / 64 / 94 & 100 / 66 / 94 & 95 / 60 / 78 & 100 / 67 / 87 & 100 / 67 / 85\\
\midrule
SNAD16 & succ. & 100 / 100 / 99 & 100 / 100 / 99 & 100 / 100 / 68 & 100 / 100 / 88 & 100 / 100 / 88\\
\bottomrule
\end{tabular}}
\end{table}


\emph{Standard Wolfe versus LPP.} On SP2, SP3 and SP5, every standard Wolfe variant gives a larger
hypervolume ratio and a smaller IGD than the corresponding existing variant (hypervolume ratio
0.984--0.994 against 0.978--0.990, and IGD 0.0084--0.0122 against 0.0110--0.0149). The figures show
that both methods find points along the whole front, but the proposed points are spread more evenly.
On SP1, the fronts of the two methods are practically identical for all variants (hypervolume ratios
between 0.9885 and 0.9892).

\emph{Strong Wolfe versus LPP.} The strong Wolfe variants also give fronts that are at least as good
as those of the existing variants. On SP1, SP2 and SP3, every strong Wolfe variant has a larger
hypervolume ratio and a smaller IGD than the corresponding LPP variant (for example 0.9900--0.9902
against 0.9888--0.9889 on SP3); on SP5, the hypervolume ratios are 0.9903--0.9905 against
0.9900--0.9903 and the IGD values 0.0099--0.0103 against 0.0110--0.0113. On SP1, the strong Wolfe
variants give the best fronts of the three methods (hypervolume ratio 0.9894--0.9901, IGD
0.0088--0.0093), whereas on SP2, SP3 and SP5 the standard Wolfe variants have the largest
hypervolume ratios.

\emph{Reliability.} The largest difference occurs on SP4, whose 400 scenarios are scattered in
$\mathbb R^5$: every proposed variant, with standard or strong Wolfe searches, converges in all 100
runs, whereas the existing variants converge in only 23--36 runs, so their fronts contain far fewer
points (Figure~\ref{fig:fvSP4}). On the three-objective problem SNAD16, all proposed variants converge
in all runs, while the existing variants converge in 68--99 runs; the standard Wolfe variants also
reach the part of the front with large values of $F_3$ (the branch with $F_1\le16$ in
Figure~\ref{fig:fvSNAD16}), which neither the strong Wolfe variants nor the existing variants reach. On SNAD7, the standard Wolfe
variants converge in 95--100 runs and the existing variants in 78--94 runs, and both find the same
curved part of the front. The strong Wolfe variants, however, converge in only 60--67 runs on
SNAD7, fewer than the existing variants; on this problem, the second objective is unbounded below in
the direction of $x_3$, and all failed strong Wolfe runs stop because they exhaust the evaluation
budget.

The comparison of the fronts therefore agrees with the performance profiles. For each conjugate
gradient variant, the proposed methods with standard and with strong Wolfe searches are as good as
or better than the existing methods in front quality on SP1--SP5 (up to differences below 0.001 in
the hypervolume ratio), and the proposed methods are more reliable, with the exception of the strong
Wolfe variants on SNAD7. We note that on the convex location problems DNX7 and BQC1, the standard
Wolfe methods converge in one or two iterations and many runs end at the same points, so their fronts
contain fewer distinct points than those of the LPP methods; plots of the computed fronts of all 33
problems are given in the supplementary material.

\paragraph{Sensitivity to the curvature constant.} The LPP methods use $\sigma=0.1$, as
in~[36], whereas the proposed methods use $\sigma=0.9$. To check that the differences are not
caused by this choice, we repeated the runs of LPP-PRP+ and LPP-HS+ with $\sigma=0.9$
(Table~\ref{tab:sens}). The larger constant reduces the cost of LPP by about one half
(geometric mean of avgFev 153--161 instead of 265--308) and increases the mean convergence rate
slightly (91.0\%--91.1\% instead of 89.4\%--89.8\%). The proposed methods remain clearly better:
W-PRP and W-HS converge more often than LPP-PRP+ and LPP-HS+ with $\sigma=0.9$ on 16 problems and
less often on none, and they need fewer function evaluations on 31 and 32 of the 33 problems,
respectively. The largest differences in reliability again occur on SNAD15 (99\% versus 5\%), SP4
(100\% versus 43\%), SNAD7 and SNAD11.

\begin{table}[!htbp]
\centering
\small
\caption{Sensitivity of the LPP methods to the curvature constant: mean convergence rate (\%) and geometric means over the 33 problems for $\sigma=0.1$ (setting of [36]) and $\sigma=0.9$ (setting of the proposed methods).}
\label{tab:sens}
\begin{tabular}{lrrrrrr}
\toprule
Method & Conv.\ (\%) & avgIt & avgFev & avgGev & avgSGev & avgCPU (s)\\
\midrule
W-PRP & 98.4 & 3.9 & 11.1 & 7.0 & 172.0 & 0.0021\\
W-HS & 98.3 & 3.8 & 10.7 & 6.8 & 168.0 & 0.0021\\
LPP-PRP+ ($\sigma=0.1$) & 89.8 & 8.7 & 265.0 & 147.7 & 443.7 & 0.0297\\
LPP-HS+ ($\sigma=0.1$) & 89.4 & 9.9 & 307.5 & 165.7 & 501.9 & 0.0337\\
LPP-PRP+ ($\sigma=0.9$) & 91.0 & 9.6 & 161.2 & 86.8 & 252.9 & 0.0223\\
LPP-HS+ ($\sigma=0.9$) & 91.1 & 8.9 & 152.9 & 81.5 & 238.2 & 0.0215\\
\bottomrule
\end{tabular}
\end{table}
\section{Conclusion}\label{sec:conclusions}
This paper studied Wolfe-type non-linear conjugate gradient methods for uncertain multiobjective
optimization with a finite uncertainty set. The objective-wise worst-case formulation may be
non-smooth even when each underlying objective is smooth. We used an affine-gap model and a robust
steepest-descent direction to construct the search directions, established the existence of
standard and strong Wolfe steps, and developed a Zoutendijk-type convergence analysis for the
classical conjugate gradient families. In the numerical experiments, we compared the proposed
methods with the vector non-linear conjugate gradient methods of Lucambio P\'erez and Prudente~[36]
applied directly to the robust counterpart, on 33 problems with uncertainty sets of up to 500
elements. The proposed methods with standard Wolfe searches converged more often (about 98\% of the
runs against 88\%--92\%), required far fewer function evaluations and less CPU time, and gave
fronts with better purity, $\Gamma$ and hypervolume; the PRP and HS parameters were the most
efficient. A Pareto-front comparison for each conjugate gradient variant on the problems with large
uncertainty sets and on three-objective problems showed that the proposed variants, with standard and with
strong Wolfe searches, approximate the front at least as well as the corresponding existing variants
and are more reliable in almost all cases. The strong
Wolfe variants were more expensive but were still more reliable and needed fewer function
evaluations than the LPP methods, although they used more individual scenario gradients. The
differences are largest on problems whose robust critical points are non-smooth points of the
worst-case objectives, where the strong Wolfe search of~[36] often finds no acceptable step, and
they remain when LPP uses the same curvature constant as the proposed methods. This shows that the
explicit treatment of the worst-case structure through the affine-gap model is important in
practice and not only in the theory. Future work may consider continuous or infinite uncertainty
sets and ways to reduce the cost of the curvature tests, for example by evaluating only the
gradients of nearly active scenarios.

\section*{Declarations}

\noindent\textbf{Conflict of interest.} The authors declare no conflict of interest.

% {\sloppy \noindent\textbf{Data and Code Availability.} 

\section*{Appendix A}\label{appendix}
\small
 \setlength{\jot}{1.5pt}
 \paragraph{Test Problems with Large Uncertainty Sets (SP1--SP5).}
 These problems were constructed for this paper to test the methods on uncertainty sets with
 200--500 elements. In all of them, the worst-case scenario changes with $x$, so the robust
 objectives are non-smooth.

 \begin{itemize}
 \item \textbf{SP1 (Convex, $p=200$):} $\mathcal U=\{(a,b)\}$ with $a\in\{-1,-1+\tfrac{2}{19},\dots,1\}$
 (20 values) and $b\in\{-0.5,-0.5+\tfrac19,\dots,0.5\}$ (10 values). For $\xi=(a,b)$:
 \[
 f_1(x,\xi)=(x_1-a)^2+(x_2-b)^2,\qquad f_2(x,\xi)=(x_1-3-a)^2+(x_2-2+b)^2 .
 \]
 \item \textbf{SP2 (Nonconvex, $p=250$):} $\mathcal U=\{(c,w)\}$ with $c\in\{0.8,\dots,1.2\}$ (25 equally
 spaced values) and $w\in\{-0.1,\dots,0.1\}$ (10 equally spaced values). With $\hat c=c/\sqrt2$:
 \[
 f_1(x,\xi)=1-e^{-(x_1-\hat c)^2-(x_2-\hat c)^2}+w(x_1-x_2),\qquad
 f_2(x,\xi)=1-e^{-(x_1+\hat c)^2-(x_2+\hat c)^2}+w(x_2-x_1).
 \]
 \item \textbf{SP3 (Nonconvex, $p=300$):} $\mathcal U=\{s_i=(i-1)/300:\ i=1,\dots,300\}$.
 \[
 f_1(x,s)=x_1^2+x_2^2+0.3\sin(2\pi s+x_1),\qquad
 f_2(x,s)=(x_1-2)^2+(x_2-1)^2+0.3\cos(2\pi s-2x_2).
 \]
 \item \textbf{SP4 (Convex, $n=5$, $p=400$):} $\mathcal U=\{\xi_1,\dots,\xi_{400}\}\subset[-0.5,0.5]^5$,
 where the $\xi_i$ are drawn uniformly with the NumPy generator \texttt{default\_rng(37)}
 (the values are listed in the supplementary code). With $e=(1,\dots,1)^\top\in\mathbb R^5$:
 \[
 f_1(x,\xi)=\tfrac15\|x-\xi\|^2,\qquad f_2(x,\xi)=\tfrac15\|x-2e-\xi\|^2 .
 \]
 \item \textbf{SP5 (Nonconvex, $p=500$):} $\mathcal U=\{t_i=2\pi(i-1)/500:\ i=1,\dots,500\}$.
 \[
 f_1(x,t)=x_1^2+x_2^2+0.5(x_1\cos t+x_2\sin t),\qquad
 f_2(x,t)=(x_1-2)^2+(x_2-1)^2+0.4\sin(x_1+t)\cos(x_2-t).
 \]
 \end{itemize}
\end{document}